\documentclass[11pt]{amsart}
\usepackage{a4wide} 
\usepackage{graphicx}
\usepackage[colorlinks=true, urlcolor=blue, linkcolor=blue, citecolor=green]{hyperref} \usepackage{amsmath,amssymb,amsfonts,euscript,enumerate}
\usepackage{amsthm}  
\usepackage{color,wrapfig}
\usepackage{verbatim}
\usepackage{latexsym}
\usepackage{kotex}
\usepackage{mathrsfs} 
\usepackage{bbm}
\usepackage{mathtools}
\usepackage{mathscinet}
\usepackage[nameinlink]{cleveref}
\usepackage[dvipsnames]{xcolor}    %Margin 색
\usepackage[normalem]{ulem}
\usepackage{cancel}

\theoremstyle{plain}
\newtheorem{theorem}{Theorem}[section]
\newtheorem{lemma}[theorem]{Lemma}
\newtheorem{proposition}[theorem]{Proposition}
\newtheorem{corollary}[theorem]{Corollary}

\theoremstyle{definition}

\newtheorem{condition}[theorem]{Condition}

\theoremstyle{remark}
\newtheorem{remark}[theorem]{Remark}

\numberwithin{equation}{section}

\title[Second blow-ups in the Alt--Phillips problem]{Second blow-ups and regularity of the singular set \\ in the Alt--Phillips problem}

\author{Kyeongsu Choi}
\address{School of Mathematics, Korea Institute for Advanced Study, Seoul 02455, Republic of Korea}
\email{choiks@kias.re.kr}

\author{Takwon Kim}
\address{School of Mathematics, Statistics and Data Science, Sungshin Women’s University, Seoul 02844, Republic of Korea}
\email{takwon@sungshin.ac.kr}

\author{Se-Chan Lee}
\address{School of Mathematics, Korea Institute for Advanced Study, Seoul 02455, Republic of Korea}
\email{sechan@kias.re.kr}

\subjclass[2020]{Primary 35R35; Secondary 35B40, 35J61} 
\keywords{Alt--Phillips problem, free boundary, singular set, blow-ups, convergence rates}

\thanks{
Kyeongsu Choi has been supported by the KIAS Individual Grant (No. MG078902), an Asian Young Scientist Fellowship, and the National Research Foundation (NRF) grant funded by the Korea government (MSIT) (No. RS-2023-00219980). Takwon Kim has been supported by the National Research Foundation of Korea (NRF) grant funded by the Korea government (MSIT) (No. RS-2024-00351151). Se-Chan Lee has been supported by the KIAS Individual Grant (No. MG099001) at the Korea Institute for Advanced Study.
}

\begin{document} 

\begin{abstract}
    We prove the uniqueness of the second blow-ups for several classes of singular minimizing cones in the Alt--Phillips problem with $1<\gamma<2$. In particular, the uniqueness holds at every singular point in dimensions $2 \leq d\leq 4$. We also determine the precise decay rate of the rescaled error, which is either of power type or of logarithmic type.

    We use these results to study the regularity of the corresponding singular strata. The maximal stratum is locally contained in a $C^{2, \delta}$ hypersurface, and each intermediate stratum is covered by countably many $C^{1, \alpha}$ manifolds, even when the decay rate is only logarithmic.
\end{abstract}

\maketitle

\tableofcontents

\section{Introduction}\label{sec-introduction}
We study the asymptotic expansion of nonnegative local minimizers $u \in H^1(B_1)$ of the Alt--Phillips functional~\cite{AP86, Phi83}
\begin{equation*}
    \mathcal{J}_{\gamma}(u) \coloneqq \int_{B_1} (|\nabla u|^2+u^{\gamma})\,dx \quad \text{for $1<\gamma<2$},
\end{equation*}
where $B_1$ is the unit ball in $\mathbb R^d$ and $d \geq 2$. Every such minimizer is a weak solution of 
\begin{equation*}
    \Delta u=f(u)\coloneqq (\gamma/2)u^{\gamma-1} \quad \text{in $B_1$}.
\end{equation*}
At a free boundary point $x_0 \in \partial \{u>0\} \cap B_1$, we set 
\begin{equation*}
    u_r(x) \coloneqq r^{-\beta}u(x_0+rx) \quad \text{with $\beta \coloneqq 2/(2-\gamma)$},
\end{equation*}
so that each rescaling $u_r$ satisfies the same equation as $u$. We call any locally uniform limit of $u_{r_j}$ along a sequence $r_j \to 0$ a \emph{blow-up} at $x_0$. By the compactness result in \cite{AP86}, every sequence $r_j\to0$ admits a subsequence along which $u_{r_j}$ converges locally uniformly to a global minimizer. By the Weiss monotonicity formula \cite{Wei98}, every such limit is $\beta$-homogeneous. We call $x_0$ \emph{regular} if one of its blow-ups is the half-space solution $\beta^{-\beta}(x_d)_+^{\beta}$ up to rotation, and \emph{singular} otherwise. 

Suppose that $b$ is a blow-up of $u$ at a singular point $x_0$ and that $b$ is a positive cone, the one-dimensional cone, or a translational cylindrical cone, as defined in Condition~\ref{condition}. For these three classes, Carducci--Tortone~\cite{CT26} proved that the blow-up $b$ is unique and established an upper bound for $\|u_r-b\|_{L^{\infty}(B_1)}$. Our goal is to determine the next nonzero term after $r^{\beta}b(\theta)$ in the asymptotic expansion of $u(x_0+r\theta)$. In particular, unless $u(x_0+\cdot)$ agrees with $b$ near the origin, we ask whether the second blow-up at $x_0$ is unique, in the sense that the normalized error
\begin{equation}\label{eq-second-blow-up}
    \frac{u_r-b}{\|u_r-b\|_{L^2(\mathbb S^{d-1})}}
\end{equation}
converges in $L^2(\mathbb S^{d-1})$ as $r \to 0$. To the best of our knowledge, this question was open in this generality. In this paper, we answer this question affirmatively and determine the precise decay rate of $u_r-b$.

The first blow-up describes the leading-order behavior of $u$ near a singular point, while the second blow-up captures the angular profile of the first nonzero correction to the limiting cone. Together with the decay rate of the error, this profile provides information on the location of nearby singular points and the variation of the corresponding tangent spaces. In the classical obstacle problem ($\gamma=1$), blow-ups at singular points are nonnegative homogeneous quadratic polynomials~\cite{Caf77}. Caffarelli~\cite{Caf98} later proved that the blow-up at each singular point is unique and that the singular points at which the zero set of the blow-up has dimension $\ell$ are locally contained in an $\ell$-dimensional $C^1$ manifold. By studying the decay of the error and the structure of second blow-ups, Figalli--Serra~\cite{FS19} improved the regularity of the covering manifolds to $C^{1,1}$ outside a lower-dimensional set of anomalous points. Figalli, Ros-Oton and Serra~\cite{FROS20} subsequently used higher-order expansions at singular points to prove generic regularity of the free boundary.

For the Alt--Phillips problem, we use our analysis of second blow-ups to study the regularity of the singular set. In particular, the asymptotic expansion at the one-dimensional cone allows us to show that the maximal stratum is locally contained in a $C^{2,\delta}$ hypersurface. Each intermediate stratum can be covered by countably many $C^{1,\alpha}$ manifolds, even when convergence to the first blow-up is only logarithmic. Moreover, when the error decays at a power rate, we establish an explicit relation between the decay exponent and the regularity of the covering manifolds. See Theorem~\ref{thm-strata} and Corollary~\ref{cor-strata} for details.

\subsection{Main results} 
Let $\mathcal{B}$ denote the set of singular minimizing cones. For $0 \leq \ell \leq d-1$, we write
\begin{equation*}
    \mathcal{B}_{\ell} \coloneqq \left\{ b \in \mathcal{B} : b(y, z)=B(y), \, B>0 \text{ in } \mathbb{R}^{d-\ell}\setminus\{0\} \right\},
\end{equation*}
where, after a rotation, $(y, z) \in \mathbb{R}^{d-\ell} \times \mathbb{R}^{\ell}$. We call $B$ the base cone and write $n=d-\ell$ for its dimension, so that $\{b=0\}=\{y=0\}$ is an $\ell$-dimensional subspace of $\mathbb R^d$. In our main theorem, we impose the following condition on the blow-up $b$.

\begin{condition}\label{condition}
   The cone $b$ belongs to one of the following classes.
    \begin{enumerate}[(i)]
        \item \emph{Positive cones.} $b \in \mathcal{B}_0$, namely $b>0$ in $\mathbb{R}^d \setminus \{0\}$.

        \item \emph{The one-dimensional cone.} $b \in \mathcal{B}_{d-1}$, namely $b$ is a rotation of the one-dimensional cone
        \begin{equation*}
            b_{\rm one}(x) \coloneqq c_{\rm one}|x_d|^{\beta}, \quad \text{where $c_{\rm one}=\beta^{-\beta}$}.
        \end{equation*}

        \item \emph{Translational cylindrical cones.} $b \in \mathcal{B}_{\ell}$ for some $\ell=1, \ldots, d-2$ and the base cone $B$ is translational. This means that every $(\beta-1)$-homogeneous solution of $(-\Delta_y+f'(B))\varphi=0$ in $\mathbb R^n \setminus \{0\}$ is a linear combination of $\partial_{y_1}B, \ldots, \partial_{y_n}B$.
    \end{enumerate}
\end{condition}

For $1<\gamma<2$, Bonorino~\cite[Theorem~3.9 and Remark~3.10]{Bon01} showed that $\mathcal B=\bigcup_{\ell=0}^{d-1}\mathcal B_{\ell}$. Thus, the only additional restriction is the translationality of the base cone in the intermediate cylindrical case; we refer to Simon~\cite[p.~4]{Sim94} for a related condition in the minimal surface setting. Under Condition~\ref{condition}, Carducci--Tortone~\cite[Theorems~1.1 and 1.4]{CT26} proved that
\begin{equation*}
    \|u_r-b\|_{L^{\infty}(B_1)} \leq C|\log r|^{-\alpha}
    \quad \text{for some $\alpha>0$ and all sufficiently small $r$}.
\end{equation*}
At the one-dimensional cone, they obtained the stronger bound $Cr^{\alpha}$. For the radial cone and its cylindrical extensions with $n \geq 2$, they also constructed solutions for which the logarithmic rate is sharp at certain values of $\gamma$~\cite[Theorem~1.4 (iii), Lemma~3.9 and Remark~8.13]{CT26}. 

For each of the three classes of cones in Condition~\ref{condition}, our main theorem identifies both the angular profile and the precise power of $r$ or $|\log r|$ in the first nonzero term of $u_r-b$. To state the theorem, we write $m \coloneqq 2\beta+d-2$ and $\lambda_d(\sigma) \coloneqq \sigma(\sigma+d-2)$. The angular operators associated with the linearization at $b$ are formally given by
\begin{equation}\label{eq-angular-operators}
    H_b \coloneqq -\Delta_{\theta}+f'(b) \quad \text{and} \quad L_b \coloneqq H_b-\lambda_d(\beta).
\end{equation}
Since the potential $f'(b)$ is singular where $b$ vanishes, we use the Friedrichs realization of $H_b$, as specified in Section~\ref{sec-prelim}. We write
\begin{equation*}
    E_b^{\sigma} \coloneqq \mathrm{ker}(H_b-\lambda_d(\sigma))\quad \text{and} \quad  K_b \coloneqq \mathrm{ker}L_b=E_b^{\beta}.
\end{equation*}
Equivalently, $E_b^{\sigma}$ consists of the traces whose $\sigma$-homogeneous extensions are solutions of the linearized equation $-\Delta w+f'(b)w=0$. We denote by $G$ the reduced spherical energy on the space of Jacobi fields of the positive cone or, in the cylindrical case, of the base cone (see Lemmas~\ref{lem-profiles1} and~\ref{lem-profiles3} for the Lyapunov--Schmidt reduction). We write $\mathcal{Z}(G/(2m))$ for the set of characteristic pairs of $G/(2m)$ and recall its definition in Section~\ref{sec-prelim}.

We are now ready to state our main theorem.
\begin{theorem}\label{thm-main}
    Let $d \geq 2$, $1<\gamma <2$, and let $u \in H^1(B_1)$ be a nonnegative local minimizer of $\mathcal{J}_{\gamma}$. Suppose that $b$ is a blow-up of $u$ at the origin and satisfies Condition~\ref{condition}. Then one of the following alternatives holds.
    \begin{enumerate}[(i)]
        \item (Exact cone) $u=b$ in a neighborhood of the origin.

        \item (Fast regime) There exist $\nu>0$ and a nonzero $\Psi \in E_b^{\beta+\nu}$ such that
        \begin{equation*}
            u_r-b=r^\nu\Psi+o(r^\nu) \quad \text{in $L^2(\mathbb S^{d-1})$}.
        \end{equation*}

        \item (Slow regime) The cone $b$ satisfies Condition~\ref{condition} (i) or (iii). There exist a characteristic pair $(p_{\ast}, \alpha_0) \in \mathcal{Z}(G/(2m))$ and an $L^2$-normalized Jacobi field $\Phi \in K_b$ such that
        \begin{equation*}
            u_r-b=[\alpha_0p_{\ast}(p_{\ast}-2)|\log r|]^{-1/(p_{\ast}-2)}\Phi+o(|\log r|^{-1/(p_{\ast}-2)}) \quad \text{in $L^2(\mathbb S^{d-1})$}.
        \end{equation*}
        Here $\mathcal{Z}(G/(2m))$ is finite, $p_{\ast} \in \mathbb{Q}$, $p_{\ast} \geq 3$, and $\alpha_0>0$. For a cylindrical cone, the $\beta$-homogeneous extension of $\Phi$ depends only on $y$.
    \end{enumerate}
    The pair $(\nu, \Psi)$ in (ii) and the triple $(p_{\ast}, \alpha_0, \Phi)$ in (iii) are unique. In particular, \eqref{eq-second-blow-up} converges to $\Psi/\|\Psi\|_{L^2}$ in (ii) and to $\Phi$ in (iii). For the one-dimensional cone, only (i) and (ii) occur, and in (ii) the exponent $\nu$ is a positive integer.
\end{theorem}

The next two corollaries show that Condition~\ref{condition} can be omitted in certain situations. For the range of $d$ and $\gamma$ specified below, this condition holds automatically.

\begin{corollary}\label{cor-every-point}
    Let $u \in H^1(B_1)$ be a nonnegative local minimizer of $\mathcal J_{\gamma}$, where
    \begin{equation}\label{eq-range}
        2\le d\le 4 \text{ and }1< \gamma < 2, \quad \text{or}\quad d\ge 5 \text{ and }1< \gamma < \frac{3}{2} + \frac{1}{2(d - 1)}.
    \end{equation}
    Then the conclusions of Theorem~\ref{thm-main} hold at every singular free boundary point of $u$.
\end{corollary}

In arbitrary dimension, Condition~\ref{condition} can instead be replaced by a power convergence assumption.

\begin{corollary}\label{cor-every-point2}
    Let $d \geq 2$, $1<\gamma<2$, and let $u \in H^1(B_1)$ be a nonnegative local minimizer of $\mathcal J_{\gamma}$. Suppose that $b \in \mathcal B$ is a blow-up of $u$ at the origin and that
    \begin{equation*}
        \|u_r-b\|_{L^{\infty}(\mathbb S^{d-1})}=O(r^{\alpha}) \quad \text{as $r \to 0$}
    \end{equation*}
    for some $\alpha>0$. Then either (i) or (ii) of Theorem~\ref{thm-main} holds.
\end{corollary}

We now turn to the regularity of the singular set $\mathrm{Sing}(u)$. For $0\leq\ell\leq d-1$, let $\Sigma_\ell(u)$ denote the set of points $x \in \mathrm{Sing}(u)$ at which $u$ admits a blow-up $b_x\in\mathcal B_\ell$ satisfying Condition~\ref{condition}. Such a blow-up is unique by \cite[Theorem~1.1]{CT26}, and its zero set $L_x\coloneqq\{b_x=0\}$ is an $\ell$-dimensional subspace of $\mathbb R^d$. In the range \eqref{eq-range}, Condition~\ref{condition} holds automatically, and hence
\begin{equation*}
    \mathrm{Sing}(u)=\bigcup_{\ell=0}^{d-1}\Sigma_\ell(u).
\end{equation*}

\begin{theorem}\label{thm-strata}
Let $d \geq 2$, $1<\gamma<2$, and let $u \in H^1(B_1)$ be a nonnegative local minimizer of $\mathcal J_{\gamma}$. Then the strata $\Sigma_\ell(u)$ have the following properties.
\begin{enumerate}[(i)]
	\item The maximal stratum $\Sigma_{d-1}(u)$ is locally contained in a $C^{2, \delta}$ hypersurface, where $\delta = \delta(d, \gamma)>0$.
    
	\item Each intermediate stratum $\Sigma_\ell(u)$, $1\le \ell\le d - 2$, is contained in a countable union of $\ell$-dimensional $C^{1, \alpha}$ manifolds, where $\alpha>0$ may depend on the manifold. 
    
    \item Every point of $\Sigma_0(u)$ is an isolated point of $\{u = 0\}$.
\end{enumerate}
\end{theorem}

For $1<\gamma<2$, Bonorino~\cite[Theorem~4.11 (i)]{Bon01} showed that the singular set is locally contained in a Lipschitz hypersurface. In the range \eqref{eq-range}, Carducci--Tortone~\cite[Corollary~1.2]{CT26} obtained local $C^{1,\alpha}$ coverings of the maximal stratum and local $C^{1,\log}$ coverings of the intermediate strata. Theorem~\ref{thm-strata} (i) improves the regularity of the covering hypersurface to $C^{2,\delta}$. For the intermediate strata, part (ii) gives a countable covering by $C^{1,\alpha}$ manifolds, where $\alpha$ may depend on the manifold.

In the fast regime, we quantify the regularity of the covering manifolds in terms of the decay exponent.

\begin{corollary}\label{cor-strata}
    Let $d \geq 2$, $1<\gamma<2$, and let $u \in H^1(B_1)$ be a nonnegative local minimizer of $\mathcal J_{\gamma}$. Fix $1\leq\ell\leq d-1$ and $\kappa>0$, and write $1+\kappa=k+\alpha$, where $k$ is a positive integer and $0<\alpha\leq1$. Then the set
\begin{equation*}
\{x\in\Sigma_\ell(u) : \text{(ii) of Theorem~\ref{thm-main} holds at $x$ with $\nu\geq\kappa$}\}
\end{equation*}
is contained in a countable union of $\ell$-dimensional $C^{k,\alpha}$ manifolds.
\end{corollary}

\subsection{Strategy of the proof}
After translating $x_0$ to the origin, we write the equation for the error $u_r-b$ in logarithmic radial coordinates. Setting $t=-\log r $ and $v(t, \theta)=u_{e^{-t}}(\theta)-b(\theta)$, we have $u(r\theta)=r^{\beta}[b(\theta)+v(t, \theta)]$ and 
\begin{equation}\label{eq-v}
    v_{tt}-mv_t+\Delta_{\theta}v+\lambda_d(\beta)v=f(b+v)-f(b).
\end{equation}
To separate the linear term $f'(b)v$ on the right-hand side, we define the nonlinear remainder on $\{b>0\}$ by
\begin{equation}\label{eq-nonlinear-remainder}
    \mathcal N(w) \coloneqq f(b)+f'(b)w-f(b+w) \quad \text{for $b+w \geq 0$}.
\end{equation}
Then away from $\{b=0\}$ we may write \eqref{eq-v} as
\begin{equation}\label{eq-linearized-error}
    \mathcal Pv \coloneqq (\partial_{tt}-m\partial_t-L_b)v=-\mathcal N(v),
\end{equation}
where $\mathcal P$ is the linearization of the rescaled equation at $b$. 

To see why the eigenspaces in Theorem~\ref{thm-main} appear, let us observe that $e^{-\nu t}\Psi(\theta)$ solves the homogeneous equation $\mathcal Pv=0$ precisely when $L_b\Psi=\nu(m+\nu)\Psi$, or equivalently $\Psi \in E_b^{\beta+\nu}$. For $\nu>0$, this gives a term of order $r^{\nu}$ in the rescaled error, while for $\nu=0$, the corresponding mode is independent of $t$ and belongs to $K_b$. To determine how the $K_b$-component of $v$ decays, we need to study the nonlinear term $\mathcal N(v)$ in \eqref{eq-linearized-error}.

\medskip

\emph{(i) Positive cones.} If $b$ is a positive cone, then $\min_{\mathbb S^{d-1}}b>0$, and so the associated spherical energy is analytic in a neighborhood of $b$. In this case, \eqref{eq-v} belongs to the class of equations studied by Simon~\cite{Sim83} and Choi--Hung~\cite{CH24}. In the slow regime, the Lyapunov--Schmidt reduction provides an analytic reduced energy $G$ on the finite-dimensional kernel $K_b$ by solving the $K_b^{\perp}$-component of the stationary equation $\Delta_{\theta}q+\lambda_d(\beta)q=f(q)$ near $b$. We apply \cite[Theorems~2.6 and 2.8]{CH24} to determine the decay rate and the limiting direction of $v$ in the slow and fast regimes, respectively.

In the remaining two cases, $b$ vanishes on the sphere, and the singularity of $f'$ at zero prevents us from applying the analytic argument in (i) directly. Near $\{b=0\}$, even when $\|v\|_{L^{\infty}}$ is small, $|v|$ may be comparable to or larger than $b$. Thus, Taylor's theorem does not yield a uniform quadratic bound for $\mathcal N(v)$; we instead derive a superlinear estimate for $\mathcal N(v)$ in a negative Sobolev space associated with $H_b$.

\medskip

\emph{(ii) The one-dimensional cone.} For $b=b_{\rm one}$, the main difficulty is to control $\mathcal N(v)$ near the equator $\{\theta_d=0\}$, where $f'(b)$ is singular and $v$ need not vanish. Using a Hardy inequality for $H_b$, we obtain the superlinear estimate in Lemma~\ref{lem-remainder}, namely
\begin{equation*}
    \|\mathcal N(v)\|_{\mathcal H^{-s}} \leq C\|v\|_{L^{\infty}(\mathbb S^{d-1})}^{1+\varepsilon}
\end{equation*}
for suitable $0<s<2$ and $\varepsilon>0$ (see Section~\ref{sec-prelim} for the definition of $\mathcal H^{-s}$). We also verify that \eqref{eq-linearized-error} holds across the equator in the sense of distributions in $t$ with values in $\mathcal H^{-2}$. 

The power decay estimate in \cite[Theorem~1.4 (i)]{CT26} implies that $\|v(t)\|_{L^{\infty}}$ decays exponentially. Combining this decay with the superlinear estimate above, we apply the inverse of $\mathcal P$ to the same right-hand side at two different exponential weights. By Lemma~\ref{lem-kernel-representation}, the difference of the two solutions is a finite sum of homogeneous modes whose decay rates lie between the two weights. If one of these modes is nonzero, the nonzero mode with the slowest decay rate serves as the leading term, and the spectrum of $H_b$ on the two hemispheres identifies $\nu=N-1$ for some integer $N \geq 2$. Otherwise, the error belongs to the space with the larger weight. A local estimate then provides the corresponding $L^{\infty}$ decay, so we can repeat this procedure.

If all the modes obtained in this way vanish, then $v$ decays faster than every exponential. Choosing the weight in terms of $D_T \coloneqq \sup_{t \geq T}\|v(t)\|_{L^{\infty}}$, we use a quantitative bound for the inverse to obtain $D_{T'} \leq D_T/2$ for some $T'>T$. Iterating this estimate, we show that the successive time increments are summable, and so $v$ vanishes for all sufficiently large $t$ (see Proposition~\ref{prop-rigidity}).

\medskip

\emph{(iii) Cylindrical cones.} For a cylindrical cone $b(y,z)=B(y)$, we again use a Hardy inequality to obtain a superlinear estimate for $\mathcal N(v)$. In the fast regime, we follow the argument in (ii) with a suitable choice of exponential weights.

In the proof of the asymptotic expansion, we use the translationality of $B$ only in the slow regime. Under this assumption, $K_b$ is the orthogonal sum of two spaces of Jacobi fields, one coming from the base cone $B$ and the other generated by rotations of the axis $\{y=0\}$. To separate these two components, we use the profiles $b_{\mu}$ given by the partial Lyapunov--Schmidt reduction of \cite[Proposition~8.7]{CT26} and write
\begin{equation*}
    u_{e^{-t}}=R_{\xi(t)}(b_{\mu(t)}+\eta(t)) \quad \text{on $\mathbb S^{d-1}$},
\end{equation*}
where we choose the base parameter $\mu$ and the rotation parameter $\xi$ so that the remainder $\eta$ is orthogonal to the base Jacobi fields and to the rotation directions at $b_{\mu}$ (see Lemma~\ref{lem-modulation3}).

Our goal is to determine the leading term of $v$ by investigating a finite-dimensional gradient flow for the base parameter $\mu$. Testing the equation against the base Jacobi fields and the rotation directions, we obtain second-order equations for $\mu$ and $\xi$. These equations, together with estimates for the remainder, allow us to control $\eta$, $\mu'$ and $\xi'$ in terms of $|\nabla G(\mu)|$, up to exponentially decaying terms (see Lemma~\ref{lem-cyl-combined}). Integrating the equation for $\mu$ from $t$ to infinity, we show that $\mu$ satisfies a perturbation of the gradient flow
\begin{equation*}
    \mu'=-\frac{1}{2m}\nabla G(\mu).
\end{equation*}
We then apply \cite[Theorem~7.1]{CH24} to determine the decay rate of $|\mu|$ and the limit of $\mu/|\mu|$.

It remains to show that both the rotation parameter $\xi$ and the remainder $\eta$ are of lower order than $\mu$. By the rotation invariance of the spherical energy, we obtain a quadratic estimate for $\xi'$ (see Lemma~\ref{lem-cyl-axis-velocity}). Integrating this estimate from $t$ to infinity and using the decay of $G(\mu)$ together with the estimate for $\eta$, we find that
\begin{equation*}
    |\xi(t)|+\|\eta(t)\|_{L^2}=o(|\mu(t)|) \quad \text{as $t \to \infty$}.
\end{equation*}
Thus, the limit of $\mu/|\mu|$ determines the leading Jacobi field of $v$ in the original coordinates. For related results on the decay of rotational modes and on fast or slow convergence in ancient cylindrical mean curvature flows, see Choi--Haslhofer--Hershkovits~\cite[Theorem~4.28]{CHH22} and Choi--Haslhofer~\cite[Theorem~1.3]{CH26}, respectively.

 \medskip

\emph{(iv) Regularity of the singular strata.} To cover $\Sigma_\ell(u)$ by $\ell$-dimensional manifolds as in \cite{CT26,CSV20,FS19}, we verify the Whitney conditions by estimating how close the stratum is to $x+L_x$ near each $x\in\Sigma_\ell(u)$ and how much $L_x$ changes with $x$. Both estimates depend on how fast the rescalings $u_{x,r}(X)=r^{-\beta}u(x+rX)$ converge to the blow-up $b_x$ as $r\to0$.

On the maximal stratum, the convergence rate is always a power of $r$ by Theorem~\ref{thm-main}. Using the epiperimetric inequality~\cite[Proposition~6.1]{CT26} and the Weiss monotonicity formula~\cite[Theorem~3.1]{Wei98}, we show that a power rate of convergence holds uniformly for $x$ near each point. Repeating the argument of Section~\ref{sec-case2}, we then obtain a uniform expansion of $u_{x,r}$ to the next order, and comparing the expansions at nearby points yields the $C^{2,\delta}$ Whitney conditions. 

On the intermediate strata, the rate can be only logarithmic, so we cannot verify the $C^{1,\alpha}$ Whitney conditions directly from this rate. However, since the homogeneous extension of the leading logarithmic term is constant along $L_x$ by Theorem~\ref{thm-main} (iii), we expect the derivatives of $u_{x,r}$ along $L_x$ to decay faster. Indeed, we show that they decay at a power rate (Lemma~\ref{apps-axial-derivatives}). The difficulty is that the limiting equation for these derivatives has nontrivial stationary solutions, spanned by the derivatives of $b_x$ normal to $L_x$. We remove this part by subtracting the projection onto the normal derivatives of $u_{x,r}$, and a Green-type identity shows that the projection coefficients change much less than the remainder. Since the remainder tends to zero, we deduce from Lemma~\ref{apps-limiting-three-interval} that it decays at a power rate, and the same decay follows for the coefficients.

\subsection{Related work}
Early work on the Alt--Phillips problem established the optimal interior regularity of minimizers~\cite{Phi83} and the $C^{1,\alpha}$ regularity of sufficiently flat free boundaries~\cite{AP86}. De Silva--Savin~\cite{DSS21} later obtained a similar result for viscosity solutions of a more general class of degenerate one-phase problems. Near every regular point, the free boundary is in fact smooth, as shown by Restrepo--Ros-Oton~\cite{RRO25} for $0<\gamma<2$ and Carducci--Tortone~\cite{CT25} for $-2<\gamma<0$. For $1<\gamma<2$, the analyticity result of Fotouhi--Koch~\cite{FK24} for $u^{1/\beta}$ implies uniqueness of second blow-ups at regular points. In dimension two and for $1<\gamma<2$, Bonorino--Brietzke--Lukaszczyk--Taschetto~\cite{BBLT05} classified the possible first blow-ups at singular points. We also refer to \cite{FR26, KSP26, SY25, SY26} for recent results on the structure and classification of singular Alt--Phillips cones in different ranges of $\gamma$.

A basic question at both regular and singular points is whether the blow-up is unique and, if so, how fast the rescalings converge to it. One approach to this question is to combine the Weiss monotonicity formula with an epiperimetric inequality. For the classical obstacle problem ($\gamma=1$), Weiss~\cite{Wei99} obtained a power rate of convergence at regular points, and Colombo--Spolaor--Velichkov~\cite{CSV18} obtained a logarithmic rate at singular points. For the Alt--Caffarelli problem ($\gamma=0$), Engelstein--Spolaor--Velichkov~\cite{ESV20} proved uniqueness of blow-ups at points where a blow-up has an isolated singularity. More recently, Carducci--Tortone~\cite{CT26} proved uniqueness of blow-ups and obtained convergence rates with the aid of epiperimetric inequalities for the three classes of Alt--Phillips cones in Condition~\ref{condition}. Related epiperimetric inequalities are known for the thin obstacle problem~\cite{CSV20, FS16, GPS16}, the two-dimensional one-phase problem~\cite{SV19}, a class of elliptic systems~\cite{FSW21}, and almost area-minimizing currents~\cite{ESV19}. For general background on the obstacle and one-phase problems, see the monographs~\cite{PSU12} and \cite{CS05, Vel23}, respectively.

As noted at the beginning of this section, the asymptotic expansion of $u$ beyond the first blow-up provides information on the local geometry of the singular set. For the classical obstacle problem, Figalli--Serra~\cite[Theorem~4.7]{FS19} used third-order expansions to obtain countable $C^2$ coverings of the singular strata up to lower-dimensional sets. In particular, at the singular points considered in \cite[Proposition~4.5]{FS19}, they obtained the expansion
\begin{equation*}
    u_r-p_{x_0}=rq_{x_0}+o(r),
\end{equation*}
where $p_{x_0}$ is the quadratic blow-up and $q_{x_0}$ is a homogeneous harmonic polynomial of degree three. Thus, whenever $q_{x_0}\neq0$, the normalized error in \eqref{eq-second-blow-up} converges to $q_{x_0}/\|q_{x_0}\|_{L^2(\mathbb S^{d-1})}$. For further results on higher-order expansions at singular points, see \cite{FROS20, FZ25} for the classical obstacle problem, \cite{FRJ21} for the thin obstacle problem, and \cite{FROS24} for the Stefan problem.

The existence of a limiting direction for $u_r-b$ is closely related to Thom's gradient conjecture. Consider the gradient flow $\dot{x}=-\nabla F(x)$ of a real analytic function $F$ on $\mathbb R^d$. Kurdyka--Mostowski--Parusi\'nski~\cite{KMP00} proved that every nonconstant trajectory converging to a critical point has a limiting direction. This conclusion may fail without analyticity, even for convex functions satisfying the \L{}ojasiewicz gradient inequality~\cite{DHL22}. For a class of nonlinear evolution equations, Simon~\cite{Sim83} proved convergence to a single stationary solution via the \L{}ojasiewicz--Simon gradient inequality (see also \cite{AS88}). More recently, Choi--Hung~\cite{CH24} studied the direction of convergence and established an infinite-dimensional analogue of Thom's gradient conjecture. They used a variant of the Merle--Zaag ODE lemma~\cite[Lemma~A.1]{MZ98} to show that the kernel component dominates in the slow regime. See also \cite{FK92, Vel93} for related results on blow-up in the semilinear heat equation. We apply the results of Choi--Hung directly in the case of positive cones and adapt their approach to the slow regime for cylindrical cones.

\subsection*{Organization of the paper}
In Section~\ref{sec-prelim}, we recall the Lyapunov--Schmidt reduction of the spherical energy and introduce the function spaces associated with $H_b$. Sections~\ref{sec-case1}, \ref{sec-case2} and \ref{sec-case3} establish uniqueness of second blow-ups for each class of cones in Condition~\ref{condition}. Finally, in Section~\ref{sec-application}, we prove Theorem~\ref{thm-strata} and Corollary~\ref{cor-strata} on the regularity of the singular strata.

%%%%%%%%%%%%%%%%%%%%%%%%%%%%%%%%%%%%%%%%%%%%%%%%
%%%%%%%%%%%%%%%%%%%%%%%%%%%%%%%%%%%%%%%%%%%%%%%%
%%%%%%%%%%%%%%%%%%%%%%%%%%%%%%%%%%%%%%%%%%%%%%%%

\section{Preliminaries}\label{sec-prelim}
%%%%%%%%%%%%%%%%%%%%%%%%%%%%%%%%%%%%%%%%%%%%%%%%
To study the rescaled solution as $r \to 0$, recall $t = -\log r$ and set
\begin{equation*}
    q(t, \theta) = u_{e^{-t}}(\theta) = b(\theta) + v(t, \theta).
\end{equation*}
Since $\Delta_{\theta}b+\lambda_d(\beta)b=f(b)$, the equation \eqref{eq-v} gives
\begin{equation}\label{eq-q}
    q_{tt} - mq_t + \mathcal{M}(q) = 0, \quad \text{where $\mathcal{M}(q) \coloneqq \Delta_\theta q + \lambda_d (\beta) q - f(q)$}.
\end{equation}
For $q\geq 0$, the associated spherical energy is given by
\begin{equation}\label{eq-energy}
    \mathcal{F}(q) \coloneqq \int_{\mathbb{S}^{d - 1}}(|\nabla_\theta q|^2 - \lambda_d(\beta) q^2 + q^\gamma)\, d \theta.
\end{equation}
It is immediate to check that $\mathcal{M} = -\frac{1}{2} \nabla_{L^2}\mathcal{F}$ and $\mathcal M(b)=0$.
Throughout the paper, inner products $\langle \cdot, \cdot \rangle$ and orthogonal projections on the sphere are taken in $L^2(\mathbb{S}^{d-1})$ unless otherwise specified. For functions on $\mathbb{S}^{d-1}$, we write $L^2$ and $L^\infty$ for $L^2(\mathbb{S}^{d - 1})$ and $L^\infty(\mathbb{S}^{d - 1})$, respectively. We use the same brackets for the duality between $\mathcal H^{-s}$ and $\mathcal H^s$ when the first entry is a functional.

For a positive cone $b\in\mathcal{B}_0$, we recall the Lyapunov--Schmidt reduction of the spherical energy. We also use this construction on $\mathbb S^{n-1}$ for the base cone $B$ of a cylindrical cone in Lemma~\ref{lem-profiles3}. Fix $\alpha\in(0,1)$ and choose an $L^2$-orthonormal basis $\Phi_1, \ldots, \Phi_N$ of $K_b$, where $N=\dim K_b$.
\begin{lemma}\label{lem-profiles1}
    There is an analytic map $Y : U \to C^{2,\alpha}(\mathbb{S}^{d-1})\cap K_b^\perp$, defined on a neighborhood $U$ of $0$ in $K_b$, with the following properties.
    \begin{enumerate}[(i)]
        \item We have $Y(0)=DY(0)=0$, and for every $\phi \in U$,
        \begin{equation*}
            \langle \mathcal{M}(b+\phi+Y(\phi)), \psi\rangle_{L^2}=0 \quad \text{for every $\psi \in K_b^\perp$}.
        \end{equation*}
        For each $\phi$, this condition uniquely determines $Y(\phi)$ among sufficiently small elements of $C^{2,\alpha}(\mathbb{S}^{d-1})\cap K_b^\perp$.

        \item For $\Phi_\mu=\sum_{i=1}^N\mu_i\Phi_i \in U$, set
        \begin{equation*}
            b_\mu=b+\Phi_\mu+Y(\Phi_\mu) \quad \text{and} \quad G(\mu)=\mathcal{F}(b_\mu)-\mathcal{F}(b).
        \end{equation*}
        The reduced energy $G$ is analytic near $0$ and satisfies
        \begin{equation*}
            \langle \mathcal{M}(b_\mu), \Phi_i\rangle_{L^2}=-\frac{1}{2}\partial_iG(\mu) \quad \text{for $i=1, \ldots, N$},
        \end{equation*}
        with $G(0)=DG(0)=D^2G(0)=0$.
    \end{enumerate}
\end{lemma}

\begin{proof}
    For $w$ in a sufficiently small neighborhood of $0$ in $C^{2,\alpha}(\mathbb{S}^{d-1})$, we have $b+w>0$, and the maps $w\mapsto\mathcal{M}(b+w)\in C^\alpha$ and $w\mapsto\mathcal{F}(b+w)\in\mathbb{R}$ are analytic since $f$ is analytic on $(0,\infty)$. We apply \cite[Proposition~2.1]{CH24} with
    \begin{equation*}
        \Sigma=\mathbb{S}^{d-1}, \quad \mathcal{F}_\Sigma(w)=\frac{1}{2}\big(\mathcal{F}(b+w)-\mathcal{F}(b)\big), \quad\text{and}\quad \mathcal{M}_\Sigma(w)=\mathcal{M}(b+w).
    \end{equation*}
    Since $\mathcal{L}_\Sigma=D\mathcal{M}(b)=-L_b$, we have $\ker\mathcal{L}_\Sigma=K_b$. Under the identification $\mu\mapsto\Phi_\mu$, the proposition gives the map $Y$, the orthogonality in (i), and the gradient identity in (ii). By the implicit function theorem, $Y(\phi)$ is the unique small solution in (i), since $L_b$ is invertible from $C^{2,\alpha}\cap K_b^\perp$ onto $C^\alpha\cap K_b^\perp$. The identities $G(0)=DG(0)=D^2G(0)=0$ follow from $b$ being stationary, $DY(0)=0$, and $K_b=\ker L_b$.
\end{proof}

To describe the slow regime, let $g$ be a real analytic function near $0\in\mathbb{R}^N$ with $g(0) = Dg(0) = D^2g(0) = 0$. For $g \not\equiv 0$, let $L(g) \subset \mathbb Q_{>0}$ denote the finite set of characteristic exponents of $g$, as in \cite[Section~7]{CH24}. We also define the set $\mathcal Z(g)$ of characteristic pairs by
\begin{equation*}
    \mathcal{Z}(g) = \left\{ (p_*, \alpha) :
    \begin{array}{l}
    p_* \in L(g), \quad p_* \ge 3, \quad \alpha>0,\\
    \alpha \text{ is an asymptotic critical value of } g(x)/|x|^{p_*} \text{ at } 0
    \end{array}
    \right\}.
\end{equation*}
Here the last condition means that along some sequence $x_i \neq 0$ tending to $0$, we have
\begin{equation*}
    \frac{g(x_i)}{|x_i|^{p_{\ast}}} \to \alpha \quad \text{and} \quad |x_i| \left| \nabla \left(\frac{g}{|\cdot|^{p_{\ast}}} \right)(x_i)\right| \to 0.
\end{equation*}
The set $\mathcal Z(g)$ is finite by \cite[Section~7.3]{CH24} and invariant under orthogonal changes of coordinates. We set $\mathcal Z(0)=\varnothing$.

To control the derivatives of $v$ in Sections~\ref{sec-case1} and \ref{sec-case3}, we first show that $u_r \to b$ in $C^2_{\rm loc}(\mathbb R^d)$ whenever $b$ is a blow-up satisfying Condition~\ref{condition}. By \cite[Theorem~1.1]{CT26} and scaling, we have $u_r \to b$ uniformly on every fixed ball. Since $\Delta u_r=f(u_r)$, interior $W^{2, p}$ estimates with $p>d$ yield uniform local Lipschitz bounds for $u_r$. Since $f$ is $(\gamma-1)$-H\"older continuous on $[0, \infty)$, interior Schauder estimates then imply uniform local $C^{2, \gamma-1}$ bounds of $u_r$, and the claimed convergence follows by compactness. 

For $|h| \leq 1$, it follows from homogeneity of $b$ that $v(t+h, \theta)=e^{\beta h}(u_{e^{-t}}-b)(e^{-h}\theta)$. Applying the $C^2$ convergence on the annulus $\{e^{-1} \leq |x| \leq e\}$, we obtain
\begin{equation}\label{eq-C2-convergence}
    \|v\|_{C^2([t-1, t+1] \times \mathbb S^{d-1})} \to 0 \quad \text{as $t \to \infty$}.
\end{equation}
In particular, since $q=b+v$ and $b$ is independent of $t$, both $q_t$ and $q_{tt}$ tend to zero uniformly on the sphere, and
\begin{equation*}
    \|v\|_{C^1(t)} \coloneqq \|v(t, \cdot)\|_{C^1(\mathbb S^{d-1})}+\|v_t(t, \cdot)\|_{L^{\infty}} \to 0.
\end{equation*}
If $b$ is a positive cone, then $q=b+v \geq \tfrac{1}{2}\min_{\mathbb S^{d-1}}b>0$ for all sufficiently large $t$. Since $f$ is smooth on $(0, \infty)$, an application of standard regularity theory to \eqref{eq-q} guarantees the smoothness of $q$ and $v$.

Finally, when $b\in\mathcal B_\ell$ with $\ell\geq1$, the potential $f'(b)$ in \eqref{eq-angular-operators} is singular. To specify the operator used in Sections~\ref{sec-case2} and \ref{sec-case3}, we take $H_b$ to be the Friedrichs extension of $-\Delta_{\theta}+f'(b)$ initially defined on $C_c^{\infty}(\{b>0\})$. Its quadratic form $Q_b$ is obtained by closing 
\begin{equation*}
    \phi \mapsto \int_{\mathbb S^{d-1}}(|\nabla_{\theta}\phi|^2+f'(b)|\phi|^2)\,d\theta
\end{equation*}
in the form norm $(\|\phi\|_{L^2}^2+Q_b(\phi))^{1/2}$.  

For $s \geq 0$, let
\begin{equation}\label{eq-functions-spaces}
    \mathcal H^s \coloneqq D((1+H_b)^{s/2}) \quad \text{and} \quad \|\phi\|_{\mathcal H^s} \coloneqq \|(1+H_b)^{s/2}\phi\|_{L^2}.
\end{equation}
In particular, $\mathcal H^0=L^2(\mathbb S^{d-1})$ and $\mathcal H^1=D(Q_b)$ with the form norm. For $s>0$, let $\mathcal H^{-s}=(\mathcal H^{s})^{\ast}$ with respect to the $L^2$ pairing. In Sections~\ref{sec-case2} and \ref{sec-case3}, we estimate the nonlinear remainder $\mathcal N$ in these dual spaces, with $s$ chosen according to the behavior of $b$ near its zero set.

%%%%%%%%%%%%%%%%%%%%%%%%%%%%%%%%%%%%%%%%%%%%%%%%
%%%%%%%%%%%%%%%%%%%%%%%%%%%%%%%%%%%%%%%%%%%%%%%%
%%%%%%%%%%%%%%%%%%%%%%%%%%%%%%%%%%%%%%%%%%%%%%%%

\section{Positive cones}\label{sec-case1}
Throughout this section, suppose that $u \in H^1(B_1)$ is a nonnegative local minimizer of $\mathcal J_{\gamma}$ with a blow-up $b \in \mathcal B_0$ at the origin. By \cite[Theorem~1.1]{CT26}, the error $v(t, \theta)=u_{e^{-t}}(\theta)-b(\theta)$ satisfies
\begin{equation*}
    \|v(t)\|_{L^{\infty}(\mathbb S^{d-1})} \leq Ct^{-\alpha} \quad \text{for some $\alpha>0$ and all sufficiently large $t$.}
\end{equation*}
Since $\min_{\mathbb S^{d-1}}b>0$, the spherical energy $\mathcal F$ is analytic near $b$. Let $G$ be the reduced energy of Lemma~\ref{lem-profiles1}, with $G \equiv 0$ if $K_b=\{0\}$. We use the set $\mathcal Z(G/(2m))$ of characteristic pairs defined in Section~\ref{sec-prelim}. 

The following theorem determines the decay rate and the leading profile of the error, and so the normalized second blow-up. It follows from \cite[Theorems~2.6 and 2.8]{CH24}, whose assumptions we verify in the proof.

\begin{theorem}\label{main-case1}
     Let $d \geq 2$, $1<\gamma<2$, and let $u \in H^1(B_1)$ be a nonnegative local minimizer of $\mathcal{J}_{\gamma}$. Suppose that a positive cone $b \in \mathcal{B}_0$ is a blow-up of $u$ at the origin. Then one of the following alternatives holds.
    \begin{enumerate}[(i)]
        \item (Exact cone) $u=b$ in a neighborhood of the origin.

        \item (Fast regime) There exist $\nu >0$ and a nonzero $\Psi \in E_b^{\beta+\nu}$ such that, for every integer $j \ge 0$,
        \begin{equation*}
            u_r-b=r^{\nu}\Psi+o(r^{\nu}) \quad \text{in }C^j(\mathbb S^{d-1}).
        \end{equation*}

        \item (Slow regime) There exist $(p_{\ast}, \alpha_0) \in \mathcal{Z}(G/(2m))$ and an $L^2$-normalized Jacobi field $\Phi \in K_b$ such that, for every integer $j \ge 0$,
          \begin{equation*}
            u_r-b= [\alpha_0 p_\ast (p_\ast - 2)|\log r|]^{-1/(p_\ast - 2)}\Phi + o(|\log r|^{-1/(p_\ast - 2)})\quad \text{in }C^j(\mathbb{S}^{d - 1}).
        \end{equation*}
    \end{enumerate}
    In (iii), $G$ is the reduced energy of Lemma~\ref{lem-profiles1} and $G \not\equiv 0$ near the origin. The pair $(\nu, \Psi)$ in (ii) and the triple $(p_{\ast}, \alpha_0, \Phi)$ in (iii) are unique. In particular, \eqref{eq-second-blow-up} converges to $\Psi/\|\Psi\|_{L^2}$ in (ii) and to $\Phi$ in (iii).
\end{theorem}

%%%%%%%%%%%%%%%%%%%%%%%%%%%%%%%%%%%%%%%%%%%%%%%%
\begin{proof}
With $v = q- b$, equation \eqref{eq-v} has the form given in \cite[(1.2)]{CH24} with $m>0$ and $\mathcal{M}_\Sigma(v) = \mathcal{M}(b + v)$ as in the proof of Lemma~\ref{lem-profiles1}. The additional nonlinear term $N_1$ there is zero.

By \eqref{eq-C2-convergence} and the regularity for positive cones in Section~\ref{sec-prelim}, after a time translation, $v$ is smooth for $t \geq 0$ and $\|v\|_{C^1(t)} \to 0$ as $t \to \infty$. If $v$ vanishes for all sufficiently large $t$, then (i) holds. We may therefore assume otherwise.

We consider the fast regime. If $\|v\|_{C^1(t)} = O(e^{-\varepsilon t})$ for some $\varepsilon >0$, then only alternative (1) of \cite[Theorem 2.8]{CH24} can occur, since $m>0$. Let $-\nu<0$ be the decay exponent given by alternative (1), and let $\psi$ be the corresponding $L^2$-normalized eigenfunction of $\mathcal{L}_\Sigma$ with eigenvalue $\lambda$. The characteristic equation gives $\nu^2 + m\nu + \lambda = 0$. Since $\mathcal{L}_\Sigma = -L_b$, we obtain
\begin{equation*}
    L_b \psi =\nu(m + \nu)\psi = [\lambda_d(\beta + \nu) - \lambda_d(\beta)]\psi,
\end{equation*}
so $\psi \in E^{\beta + \nu}_b$. Moreover, for some $A>0$,
\begin{equation*}
    e^{\nu t}\|v(t)\|_{L^2} \to A \quad \text{and}\quad \frac{v(t)}{\|v(t)\|_{L^2}} \to \psi \quad\text{in every }C^j.
\end{equation*}
Multiplying the two limits and setting $\Psi = A\psi$ gives $e^{\nu t}v(t) \to \Psi$ in every $C^j$. Thus, $\Psi \in E^{\beta + \nu}_b$ is nonzero, and the expansion for $v$ in (ii) follows.

It remains to consider the slow regime. If $\|v\|_{C^1(t)}$ does not decay exponentially, then $G \not \equiv 0$ near the origin, since $G\equiv 0$ would imply exponential decay by \cite[Section 2]{CH24}. With $g = G/(2m)$ and $\ker \mathcal{L}_\Sigma = K_b$, \cite[Theorem 2.6]{CH24} gives a pair $(p_*, \alpha_0) \in \mathcal{Z}(g)$ and an $L^2$-normalized Jacobi field $\Phi \in  K_b$ such that
\begin{equation*}
    t^{1/(p_* - 2)}\|v(t)\|_{L^2}\to [\alpha_0 p_*(p_* - 2)]^{-1/(p_* - 2)} \quad \text{and}\quad \frac{v(t)}{\|v(t)\|_{L^2}} \to \Phi \quad \text{in every }C^j.
\end{equation*}
Multiplying these limits gives the expansion for $v$ in (iii).

The distinct rates and nonzero scaled limits give uniqueness of the decay parameters and leading profiles. Substituting $t = -\log r$ gives the expansions for $u_r-b$.
\end{proof}

%%%%%%%%%%%%%%%%%%%%%%%%%%%%%%%%%%%%%%%%%%%%%%%%
%%%%%%%%%%%%%%%%%%%%%%%%%%%%%%%%%%%%%%%%%%%%%%%%
%%%%%%%%%%%%%%%%%%%%%%%%%%%%%%%%%%%%%%%%%%%%%%%%

\section{The one-dimensional cone}\label{sec-case2}
Throughout this section, suppose that $u \in H^1(B_1)$ is a nonnegative local minimizer of $\mathcal J_{\gamma}$ with a blow-up $b=b_{\rm one}$ at the origin. By \cite[Theorems~1.1 and 1.4 (i)]{CT26}, there exist $C>0$ and $\alpha, r_0 \in (0,1)$ such that
\begin{equation*}
    \|u_r-b\|_{L^{\infty}(B_1)} \leq Cr^{\alpha} \quad \text{for every $r \in (0, r_0)$}.
\end{equation*}
Recalling that $v(t, \theta)=u_{e^{-t}}(\theta)-b(\theta)$, we obtain
\begin{equation}\label{eq-cond-delta}
    \|v(t)\|_{L^{\infty}(\mathbb S^{d-1})} \leq Ce^{-\alpha t} \quad \text{for all sufficiently large $t$.}
\end{equation}
We also recall from the interior estimates in Section~\ref{sec-prelim} that $u \in C^{2, \gamma-1}_{\rm loc}(B_1)$.

The following theorem determines the decay rate and the leading profile of the error, and so the normalized second blow-up. We use the eigenspaces $E_b^{\sigma}$ introduced in Section~\ref{sec-introduction}.

\begin{theorem}\label{main-case2}
     Let $d \geq 2$, $1<\gamma<2$, and let $u \in H^1(B_1)$ be a nonnegative local minimizer of $\mathcal{J}_{\gamma}$. Suppose that $b=b_{\rm one}$ is a blow-up of $u$ at the origin. Then one of the following alternatives holds.
    \begin{enumerate}[(i)]
        \item (Exact cone) $u=b$ in a neighborhood of the origin.

        \item (Fast regime) There exist an integer $N \geq 2$ and a nonzero $\Psi_N \in E_b^{\beta+N-1}$ such that
          \begin{equation*}
            u_r-b=r^{N-1}\Psi_N+o(r^{N-1}) \quad \text{in $L^2(\mathbb S^{d-1})$}.
        \end{equation*}
    \end{enumerate}
    In (ii), the pair $(N, \Psi_N)$ is unique, and \eqref{eq-second-blow-up} converges to $\Psi_N/\|\Psi_N\|_{L^2}$ in $L^2(\mathbb S^{d-1})$.
\end{theorem}

\subsection{Spectrum and remainder estimates} 
For $b=b_{\rm one}$, the potential $f'(b)=(\beta-1)(\beta-2)|\theta_d|^{-2}$ is singular at the equator $\{\theta_d=0\}$. Let
\begin{equation*}
    \Sigma_{\pm} \coloneqq \{\theta \in \mathbb{S}^{d-1} : \pm \theta_d>0\} \quad \text{and} \quad \Gamma \coloneqq \{\theta \in \mathbb{S}^{d-1} : \theta_d=0\}.
\end{equation*}
We recall the definitions of $H_b$ and $Q_b$ in Section~\ref{sec-prelim}. By the boundary Hardy inequality on each hemisphere, the form norm of $Q_b$ is equivalent to the $H^1$ norm on $C_c^{\infty}(\mathbb S^{d-1} \setminus \Gamma)$. Taking the closure as in Section~\ref{sec-prelim}, we obtain
\begin{equation*}
    D(Q_b) = H_0^1(\Sigma_+) \oplus H_0^1(\Sigma_-).
\end{equation*}
Therefore, functions in $D(Q_b)$ have zero trace on $\Gamma$, while the error $v$ need not vanish there.

Let us first describe the spectrum of $H_b$.
\begin{lemma}\label{lem-spectrum}
    The eigenvalues of $H_b$ are
    \begin{equation*}
        \lambda_d(\beta+N-1) \quad \text{for $N=0,1, \ldots$},
    \end{equation*}
    and the corresponding eigenspace $E_b^{\beta+N-1}|_{\Sigma_{\pm}}$ consists of functions of the form
    \begin{equation*}
        |\theta_d|^{\beta-1}P_N(\theta),
    \end{equation*}
    where $P_N$ is a homogeneous polynomial of degree $N$, even in $x_d$, and satisfies 
    \begin{equation*}
        \Delta_{\beta}P_N \coloneqq \Delta P_N+\frac{2(\beta-1)}{x_d}\partial_{x_d}P_N=0.
    \end{equation*}
    The polynomials on the two hemispheres may be chosen independently. Moreover, the set of finite linear combinations of these eigenfunctions is dense in $L^2(\mathbb S^{d-1})$.
\end{lemma}

\begin{proof}
    We first prove a polynomial decomposition that will be used to construct the eigenfunctions and establish completeness. We claim that every homogeneous polynomial $p_M$ of degree $M$, even in $x_d$, can be written as
    \begin{equation}\label{eq-decomposition}
        p_M=\sum_{j=0}^{\lfloor M/2 \rfloor}|x|^{2j}P_{M-2j},
    \end{equation}
    where each $P_{M-2j}$ is homogeneous of degree $M-2j$, even in $x_d$, and satisfies $\Delta_{\beta}P_{M-2j}=0$. We argue by induction on $M$. The cases $M=0, 1$ are immediate. For $M \geq 2$, evenness in $x_d$ ensures that $\Delta_{\beta}p_M$ is a homogeneous polynomial of degree $M-2$, still even in $x_d$. By the induction hypothesis, we can write
    \begin{equation*}
        \Delta_{\beta}p_M=\sum_{j=1}^{\lfloor M/2 \rfloor}|x|^{2j-2}\widetilde P_{M-2j},
    \end{equation*}
     where each $\widetilde P_{M-2j}$ is homogeneous of degree $M-2j$, even in $x_d$, and satisfies $\Delta_{\beta}\widetilde P_{M-2j}=0$. By observing that for any homogeneous polynomial $P_N$ of degree $N$ satisfying $\Delta_{\beta}P_N=0$, 
     \begin{equation*}
         \Delta_{\beta}(|x|^{2j}P_{N})=2j(2N+2j+d+2\beta-4)|x|^{2j-2}P_{N}, \quad j \geq 1,
     \end{equation*}
     we may set
     \begin{equation*}  
        \begin{aligned}
            P_{M-2j} &\coloneqq \frac{\widetilde P_{M-2j}}{2j(2M-2j+d+2\beta-4)} \quad \text{for $j \geq 1$},\\
             P_M &\coloneqq p_M-\sum_{j=1}^{\lfloor M/2 \rfloor}|x|^{2j} P_{M-2j}.
        \end{aligned}
     \end{equation*}
    By the preceding identity, we have $\Delta_{\beta}P_M=0$, which gives the desired decomposition of $p_M$. 

    We next construct the eigenfunctions. Since $D(Q_b)=H_0^1(\Sigma_+) \oplus H_0^1(\Sigma_-)$ and $Q_b$ splits into the integrals over the two hemispheres, we may consider the eigenvalue problem on each hemisphere separately. Indeed, a direct calculation gives
     \begin{equation*}
         \left(-\Delta+{(\beta-1)(\beta-2)}{x_d^{-2}}\right)(x_d^{\beta-1}P)=-x_d^{\beta-1}\Delta_{\beta}P \quad \text{in $\{x_d>0\}$}.
     \end{equation*}
     If $P_N$ is nonzero and satisfies the conditions in the statement, then $x_d^{\beta-1}P_N$ solves the half-space equation and is homogeneous of degree $\beta+N-1$. Restricting it to $\Sigma_+$ and using the polar coordinate formula for the Laplacian, we obtain
     \begin{equation*}
         (-\Delta_{\theta}+(\beta-1)(\beta-2)\theta_d^{-2})\phi_N=\lambda_d(\beta+N-1)\phi_N \quad \text{for $\phi_N(\theta) \coloneqq \theta_d^{\beta-1}P_N(\theta)$}.
     \end{equation*}
     Since $\beta>2$ and $\phi_N=0$ on $\Gamma$, we have $\phi_N \in H_0^1(\Sigma_+)$. Thus, by the definition of $H_b$, its extension by zero to $\Sigma_-$ is an eigenfunction of $H_b$ with eigenvalue $\lambda_d(\beta+N-1)$. To see that each $\lambda_d(\beta+N-1)$ is an eigenvalue for every $N \geq 0$, it remains to find a nonzero $P_N$ satisfying the conditions in the statement. If we apply the decomposition \eqref{eq-decomposition} to $p_N=x_1^N$, then the corresponding $P_N$ must be nonzero, since otherwise $|x|^2$ would divide $x_1^N$, which is impossible.

     To prove completeness, suppose that $f \in L^2(\Sigma_+)$ is orthogonal to every function $\theta_d^{\beta-1}P_N(\theta)$ in the statement. For a homogeneous polynomial $p_M$ of degree $M$, even in $x_d$, we apply the decomposition \eqref{eq-decomposition} and multiply both sides by $\theta_d^{\beta-1}$ to find 
     \begin{equation*}
        \theta_d^{\beta-1}p_M(\theta)=\sum_{j=0}^{\lfloor M/2 \rfloor}\theta_d^{\beta-1}P_{M-2j}(\theta).
    \end{equation*}
     Therefore, the orthogonality assumption shows that
     \begin{equation*}
         \int_{\Sigma_+}f(\theta) \theta_d^{\beta-1}p_M(\theta)\,d\theta=0.
     \end{equation*}
     In particular, the same identity holds for every polynomial $p(\theta')$ with $\theta'=(\theta_1, \ldots, \theta_{d-1})$, in place of $p_M(\theta)$. Since $\theta_d=\sqrt{1-|\theta'|^2}$ in $\Sigma_+$, these polynomials  $p(\theta')$ are dense in $L^2(\Sigma_+)$. Recalling that $\theta_d^{\beta-1}f \in L^2(\Sigma_+)$, we conclude that $\theta_d^{\beta-1}f=0$ and so $f \equiv 0$, which proves completeness.

Finally, for each $N \geq 0$, the functions $\theta_d^{\beta-1}P_N(\theta)$ in the statement form a finite-dimensional subspace of $E_b^{\beta+N-1}|_{\Sigma_+}$. By the self-adjointness of $H_b$, an eigenfunction corresponding to an eigenvalue not listed above would be orthogonal to all these subspaces and hence vanish by completeness. Moreover, the same argument shows that each of these subspaces coincides with the corresponding eigenspace. Reflection gives the same conclusion on $\Sigma_-$, which proves the lemma.
\end{proof} 

We now prove a Hardy inequality for the spaces defined in \eqref{eq-functions-spaces}. The following estimate near $\Gamma$ will allow us to control the nonlinear remainder in $\mathcal H^{-s}$ by duality.

\begin{lemma}\label{lem-Hardy}
    Let $s$ satisfy 
    \begin{equation}\label{eq-cond-s}
        \frac{3}{2} < s< \min\left\{2, \beta-\frac{1}{2} \right\}.
    \end{equation}
    Then there exists a constant $C>0$, depending only on $d$, $\beta$ and $s$, such that
    \begin{equation*}
        \| |\theta_d|^{-s}\phi\|_{L^2(\mathbb S^{d-1})} \leq C\|\phi\|_{\mathcal H^s} \quad \text{for every $\phi \in \mathcal H^s$}.
    \end{equation*}
\end{lemma}

\begin{proof}
    We first recall a Hardy inequality on the half-space and then transfer it to the sphere. As in the definition of $H_b$, let $A$ be the Friedrichs extension of the Hardy operator
    \begin{equation*}
        -\Delta+(\beta-1)(\beta-2)x_d^{-2} \quad \text{on $\mathbb{R}^d_+=\{x_d>0\}$}.
    \end{equation*}
    By \cite[Theorem~1.8]{BM26}, we have
    \begin{equation*}
        \|x_d^{-s}A^{-s/2}f\|_{L^2(\mathbb{R}^d_+)} \leq C\|f\|_{L^2(\mathbb{R}^d_+)} \quad \text{for all $f \in L^2(\mathbb R^d_+)$}.
    \end{equation*}
    Here we take $\alpha=2$, $p=2$, $\lambda=(\beta-1)(\beta-2)$ and $\sigma=\beta-1$ in that theorem; its assumptions follow from $d \geq 2$, $\beta>2$ and \eqref{eq-cond-s}. Moreover, since ${\rm ker} A=0$, we have
    \begin{equation}\label{eq-hardy1}
        \|x_d^{-s}g\|_{L^2(\mathbb{R}^d_+)} \leq C\|A^{s/2}g\|_{L^2(\mathbb{R}^d_+)} \quad \text{for all $g \in D(A^{s/2})$}.
    \end{equation}

    We next consider $\Sigma_+$: we identify functions on $\Sigma_+$ with their extensions by zero to $\Sigma_-$. Fix a cut-off function $\zeta \in C_c^{\infty}(1/2, 2)$ such that $\zeta=1$ on $[3/4, 5/4]$, and define
    \begin{equation*}
        (E\phi)(r\theta) \coloneqq \zeta(r) \phi(\theta) \quad \text{for $r>0$ and $\theta \in \Sigma_+$}.
    \end{equation*}
    Then it is immediate to check that
    \begin{equation*}
        \|E\phi\|_{L^2(\mathbb R^d_+)}=\left(\int_{1/2}^2|\zeta(r)|^2r^{d-1}\,dr\right)^{1/2}\|\phi\|_{L^2(\Sigma_+)} \leq C\|\phi\|_{L^2(\Sigma_+)}.
    \end{equation*}
    Moreover, by recalling that $A=-\partial_{rr}-\frac{d-1}{r}\partial_r+r^{-2}H_b$, we have for $\phi \in \mathcal H^2$ with $\mathrm{supp}\,\phi \subset \overline{\Sigma_+}$,
    \begin{equation*}
        A(E\phi)=\left(-\zeta''-\frac{d-1}{r}\zeta'\right)\phi+r^{-2}\zeta H_b\phi \in L^2(\mathbb R^d_+),
    \end{equation*}
    and so
    \begin{equation*}
        \|A(E\phi)\|_{L^2(\mathbb R^d_+)} \leq C\|(1+H_b)\phi\|_{L^2(\Sigma_+)}=C\|\phi\|_{\mathcal H^2}.
    \end{equation*}
    Therefore, interpolation with the $L^2$ bound gives, for $s \in (0,2)$, 
    \begin{equation}\label{eq-hardy2}
        \|A^{s/2}(E\phi)\|_{L^2(\mathbb R^d_+)} \leq C\|\phi\|_{\mathcal H^s}
    \end{equation}
    for every $\phi \in \mathcal H^s$ with $\mathrm{supp}\,\phi \subset \overline{\Sigma_+}$. On the other hand, since $x_d=r\theta_d$, we observe that
    \begin{equation}\label{eq-hardy3}
        \|x_d^{-s}E\phi\|^2_{L^2(\mathbb R^d_+)}=\left(\int_{1/2}^2|\zeta(r)|^2r^{d-1-2s}\,dr\right)\|\theta_d^{-s}\phi\|^2_{L^2(\Sigma_+)}.
    \end{equation}
    A combination of \eqref{eq-hardy1}, \eqref{eq-hardy2} and \eqref{eq-hardy3} implies the desired estimate on $\Sigma_+$. Reflection gives the same estimate on $\Sigma_-$.
\end{proof}

We next use the Hardy inequality to estimate the nonlinear remainder $\mathcal N(w)=f(b)+f'(b)w-f(b+w)$ defined in \eqref{eq-nonlinear-remainder}. For $w \in L^{\infty}(\mathbb S^{d-1})$ with $b+w \geq 0$, the concavity of $f$ gives $\mathcal N(w) \geq 0$ away from $\Gamma$. Since $\mathcal N(w)$ may not be locally integrable across $\Gamma$, the following lemma interprets it as a functional on $\mathcal H^s$ with a superlinear estimate.

\begin{lemma}\label{lem-remainder}
    Let $s$ satisfy \eqref{eq-cond-s}. Then there exists a constant $C>0$, depending only on $d$, $\beta$ and $s$, such that if $w \in L^{\infty}(\mathbb S^{d-1})$ satisfies
    \begin{equation*}
        b+w \geq 0 \quad \text{and} \quad  \|w\|_{L^{\infty}(\mathbb S^{d-1})} <\min\{1, c_{\rm one}/2^{\beta+1} \},
    \end{equation*}
    then $\mathcal N(w) \in \mathcal H^{-s}$ and
    \begin{equation*}
        \|\mathcal N(w)\|_{\mathcal H^{-s}} \leq C\|w\|_{L^{\infty}(\mathbb S^{d-1})}^{1+\varepsilon} \quad \text{for $\varepsilon=(s-3/2)/\beta>0$}.
    \end{equation*}
\end{lemma}

\begin{proof}
    For simplicity, we set $\delta \coloneqq \|w\|_{L^{\infty}(\mathbb S^{d-1})}$.
    Suppose that $\delta>0$, and set $h \coloneqq (2\delta/c_{\rm one})^{1/\beta} \in (0, 1/2)$. Since $b=c_{\rm one}|\theta_d|^{\beta}$, the choice of $h$ ensures that $b \geq 2\delta$ on $\{|\theta_d| \geq h\}$.

    In $\{0<|\theta_d|<h\}$, we observe that
    \begin{equation*}
        0 \leq \mathcal N(w)=f(b)+f'(b)w-f(b+w)\leq C|\theta_d|^{\beta-2}+C\delta|\theta_d|^{-2} \leq C\delta|\theta_d|^{-2},
    \end{equation*}
    where the last inequality follows from $|\theta_d|^{\beta} \leq h^{\beta}=2\delta/c_{\rm one}$. On $\{|\theta_d| \geq h\}$, we have $|w| \leq \delta \leq b/2$ and so Taylor's theorem gives
    \begin{equation*}
        0 \leq \mathcal N(w) \leq C\delta^2b^{\gamma-3}=C\delta^2|\theta_d|^{-\beta-2}.
    \end{equation*}

    We next estimate $|\theta_d|^s\mathcal N (w)$ in $L^2$ as follows.
    \begin{equation*}
        \begin{aligned}
            \||\theta_d|^s\mathcal N (w) \|_{L^2(\mathbb S^{d-1})}^2 &\leq C\delta^2\int_0^h\tau^{2s-4}\,d\tau+C\delta^4\int_h^{1/2}\tau^{2s-2\beta-4}\,d\tau+C\delta^4\\
            &\leq C\delta^2h^{2s-3}+C\delta^4h^{2s-2\beta-3}+C\delta^4\\
            &\leq C\delta^{2+(2s-3)/\beta}=C\delta^{2+2\varepsilon}.
        \end{aligned}
    \end{equation*}

    Finally, for $\phi \in \mathcal H^s$, we apply the Cauchy--Schwarz inequality and Lemma~\ref{lem-Hardy} to find that
    \begin{equation*}
        \int_{\mathbb S^{d-1}}|\mathcal N (w)\phi| \,d\theta \leq \| |\theta_d|^s \mathcal N (w)\|_{L^2}\||\theta_d|^{-s}\phi\|_{L^2} \leq C\delta^{1+\varepsilon} \|\phi\|_{\mathcal H^s}.
    \end{equation*}
    Thus, the integral
    \begin{equation*}
        \langle \mathcal N (w), \phi \rangle \coloneqq \int_{\mathbb S^{d-1}}\mathcal N (w)\phi\,d\theta
    \end{equation*}
    defines a bounded linear functional on $\mathcal H^s$, with the desired estimate.
\end{proof}

The equation \eqref{eq-linearized-error} already holds away from the equator. The following lemma extends it across $\Gamma$ as an equation with values in $\mathcal H^{-2}$. 

\begin{lemma}\label{lem-equation-H2}
    There exists $T_0>0$ such that the error $v$ satisfies
    \begin{equation*}
        \mathcal Pv =(\partial_{tt}-m\partial_t-L_b)v=-\mathcal N (v) \quad \text{for $t>T_0$},
    \end{equation*}
    in the sense of distributions in $t$ with values in $\mathcal H^{-2}$, i.e.,
    \begin{equation}\label{eq-distribution}
            \int_{T_0}^{\infty}(\chi''+m\chi')\langle v, \phi\rangle_{L^2}\,dt-\int_{T_0}^{\infty} \chi \langle v, L_b\phi \rangle_{L^2}\,dt=-\int_{T_0}^{\infty} \chi \langle \mathcal N (v), \phi \rangle\,dt
    \end{equation}
    for every $\chi \in C_c^{\infty}(T_0, \infty)$ and $\phi \in \mathcal H^2$.
\end{lemma}

\begin{proof}
    Choose $T_0$ sufficiently large so that 
    \begin{equation*}
        \|v(t)\|_{L^{\infty}} < \min\left\{1, \frac{c_{\rm one}}{2^{\beta+1}} \right\} \quad \text{for $t>T_0$}.
    \end{equation*}
    Since $b+v \geq 0$, we apply Lemma~\ref{lem-remainder} to obtain that $\mathcal N(v(t)) \in \mathcal H^{-s} \subset \mathcal H^{-2}$ for $t>T_0$.

    Fix $\chi \in C_c^{\infty}(T_0, \infty)$. We first prove the identity \eqref{eq-distribution} when $\phi$ is an eigenfunction of $H_b$ supported on $\overline{\Sigma_+}$. In view of Lemma~\ref{lem-spectrum}, we have $\phi(\theta)=\theta_d^{\beta-1}P_N(\theta)$ and so
    \begin{equation*}
        |\phi| \leq C\theta_d^{\beta-1}, \quad |\nabla_{\theta}\phi| \leq C\theta_d^{\beta-2} \quad \text{on $\Sigma_+$}.
    \end{equation*}
    For $\eta>0$, we test the equation $\mathcal P v=-\mathcal N (v)$ on $\{\theta_d>\eta\}$ against $\chi(t)\phi(\theta)$ and integrate by parts in $t$ and $\theta$:
    \begin{equation*}
        \begin{aligned}
            &\int_{T_0}^{\infty}(\chi''+m\chi') \int_{\{\theta_d>\eta\}} v\phi\,d\theta\,dt-\int_{T_0}^{\infty} \chi \int_{\{\theta_d>\eta\}} vL_b\phi\,d\theta\,dt\\
            &\qquad +\int_{T_0}^{\infty} \chi \int_{\{\theta_d=\eta\}} (\partial_{\nu}v\phi-v\partial_{\nu}\phi)\,dS\,dt =-\int_{T_0}^{\infty} \chi \int_{\{\theta_d>\eta\}} \mathcal N (v)\phi\,d\theta \,dt.
        \end{aligned}
    \end{equation*}
    Since $v$ and $Dv$ are bounded on $\mathrm{supp}\chi \times \mathbb{S}^{d-1}$, the boundary integral terms satisfy
    \begin{equation*}
        \left| \int_{\{\theta_d=\eta\}} (\partial_{\nu}v\phi-v\partial_{\nu}\phi)\,dS\right| \leq C(\eta^{\beta-1}+\eta^{\beta-2}) \to 0 \quad \text{as $\eta \to 0$}.
    \end{equation*}
    Moreover, the definitions of $f'(b)$ and $\mathcal N (v)$ show that
    \begin{equation*}
        |f'(b)v\phi|+|\mathcal N (v)\phi| \leq C\theta_d^{\beta-3} \in L^1(\Sigma_+).
    \end{equation*}
    Letting $\eta \to 0$ and applying the dominated convergence theorem, we obtain the identity \eqref{eq-distribution} for $\phi$. The same argument applies on $\Sigma_-$, and so the identity holds for every finite linear combination of the eigenfunctions.

    Finally, for $\phi \in \mathcal H^2$, we have
    \begin{equation*}
        \|L_b\phi\|_{L^2}+\|\phi\|_{\mathcal H^s} \leq C\|\phi\|_{\mathcal H^2}.
    \end{equation*}
    Recalling that $\mathcal N (v) \in \mathcal H^{-s}$, each term in \eqref{eq-distribution} is continuous in $\phi$ with respect to the $\mathcal H^2$ norm for fixed $\chi$. Since finite linear combinations of the eigenfunctions are dense in $\mathcal H^2$ by Lemma~\ref{lem-spectrum}, we arrive at the desired conclusion.
\end{proof}

\subsection{Weighted inverses}
We next introduce the weighted spaces used to construct an inverse for $\mathcal P$. For $\rho>0$, let $X_{\rho}$ be the space of measurable maps $w: \mathbb{R} \to L^2(\mathbb S^{d-1})$ such that
\begin{equation*}
    \|w\|_{X_{\rho}}^2 \coloneqq \int_{\mathbb R}e^{2\rho t}\|w(t)\|^2_{L^2(\mathbb S^{d-1})} \,dt <\infty.
\end{equation*}
Similarly, we let $Y_{\rho}$ be the space of measurable maps $F: \mathbb{R} \to \mathcal H^{-s}$ such that
\begin{equation*}
    \|F\|_{Y_{\rho}}^2 \coloneqq \int_{\mathbb R}e^{2\rho t}\|F(t)\|^2_{\mathcal H^{-s}} \,dt <\infty.
\end{equation*}

\begin{lemma}\label{lem-kernel-representation}
    Let $s$ satisfy \eqref{eq-cond-s}. For every $\rho>0$ with $\rho \notin \mathbb N$, the following hold.
    \begin{enumerate}[(i)]
        \item For every $F\in Y_{\rho}$, there exists a unique $w \in X_{\rho}$ satisfying $\mathcal Pw=F$ in the sense of distributions in $t$ with values in $\mathcal H^{-2}$. 

        \item The solution operator $\mathcal S_{\rho}:Y_{\rho} \to X_{\rho}$, defined by $\mathcal S_{\rho}F=w$, is linear and satisfies
        \begin{equation*}
            \|\mathcal S_{\rho}F\|_{X_{\rho}} \leq C_{\rho}\|F\|_{Y_{\rho}} \quad \text{for every $F\in Y_{\rho}$},
        \end{equation*}
        where 
        \begin{equation*}
            C_{\rho} \coloneqq \sup_{N \geq 0}\frac{(1+\lambda_d(\beta+N-1))^{s/2}}{|N-1-\rho|(m+N-1+\rho)}.
        \end{equation*}

        \item If $\rho \in \mathbb{N}+1/2$ and $\rho \geq 1$, then 
         \begin{equation*}
            C_{\rho} \leq C\rho^{s-1},
        \end{equation*}
        where $C$ depends only on $d$, $\beta$ and $s$.

        \item If $0<\rho_0<\rho_1$, $\rho_0, \rho_1 \notin \mathbb N$, and $F \in Y_{\rho_0}\cap Y_{\rho_1}$, then
        \begin{equation*}
            \mathcal S_{\rho_0}F-\mathcal S_{\rho_1}F=\sum_{\substack{N \geq 2\\ \rho_0<N-1<\rho_1}} e^{-(N-1)t}\Psi_N \quad \text{for some $\Psi_N \in E_b^{\beta+N-1}$}.
        \end{equation*}
    \end{enumerate}
\end{lemma}

\begin{proof}
    To prove (i) and (ii), write $F_N$ for the component of $F$ in the eigenspace $E_b^{\beta+N-1}$. Since $F(t)$ need not belong to $L^2$, we define $F_N$ by $\langle F_N(t), \phi\rangle_{L^2}=\langle F(t), \phi\rangle$ for every $\phi \in E_b^{\beta+N-1}$, where the right-hand side is the pairing between $\mathcal H^{-s}$ and $\mathcal H^s$. We first assume that $F$ is smooth, compactly supported in time, and has only finitely many nonzero components $F_N$. The general case will follow by approximation in $Y_{\rho}$.
    
    On each $E_b^{\beta+N-1}$, we have
    \begin{equation*}
       \mathcal{P}=\partial_{tt}-m\partial_t-(N-1)(m+N-1)=(\partial_t+N-1)(\partial_t-m-N+1).
    \end{equation*}
    We therefore solve the equation $\mathcal P w_N=F_N$. Using the homogeneous solutions $e^{-(N-1)t}$ and $e^{(m+N-1)t}$, we define the kernel
    \begin{equation*}
        K_{\rho, N}(t) \coloneqq -\frac{1}{m+2N-2}
        \begin{cases}
            e^{-(N-1)t}\mathbf{1}_{\{t \geq 0\}}+e^{(m+N-1)t}\mathbf{1}_{\{t < 0\}} & \text{if $N-1>\rho$},\\
            (e^{(m+N-1)t}-e^{-(N-1)t})\mathbf{1}_{\{t < 0\}} & \text{if $N-1<\rho$}.
        \end{cases}
    \end{equation*}
    It is immediate to check that $K_{\rho, N}$ solves the homogeneous equation away from $t=0$, is continuous at $t=0$, and satisfies $K'_{\rho, N}(0+)-K'_{\rho, N}(0-)=1$. Hence, we have
    \begin{equation*}
        (\partial_{tt}-m\partial_t-(N-1)(m+N-1))K_{\rho, N}=\delta_0 \quad \text{in $\mathcal D'(\mathbb{R})$}.
    \end{equation*}
    We now define 
    \begin{equation*}
        w_N(t) \coloneqq \int_{\mathbb R} K_{\rho, N}(t-\tau)F_N(\tau) \,d\tau \quad \text{and} \quad w \coloneqq \sum_{N \geq 0}w_N.
    \end{equation*}
    By the kernel identity and the assumptions on $F$, we have
    \begin{equation*}
        \mathcal P w=\sum_{N \geq 0}\mathcal P (K_{\rho, N}\ast F_N)=\sum_{N \geq 0}\delta_{0} \ast F_N=F.
    \end{equation*}
    
    We next show that $w \in X_{\rho}$ and establish the estimate in (ii). We observe the following.
    \begin{itemize}
        \item A direct computation gives
    \begin{equation*}
        \|e^{\rho t}K_{\rho, N}\|_{L^1(\mathbb R)}=\frac{1}{|N-1-\rho|(m+N-1+\rho)};
    \end{equation*}
    in fact, the two cases in the definition of $K_{\rho, N}$ ensure that $e^{\rho t}K_{\rho, N}$ is integrable.

    \item Multiplying the formula for $w_N$ by $e^{\rho t}$, we obtain
    \begin{equation*}
        e^{\rho t}w_N(t)=\int_{\mathbb R}e^{\rho(t-\tau)} K_{\rho, N}(t-\tau) \cdot  e^{\rho\tau}F_N(\tau) \,d\tau.
    \end{equation*}

    \item It follows from the definition of the dual space $\mathcal H^{-s}$ that 
    \begin{equation}\label{eq-duality-F}
        \|F(t)\|_{\mathcal H^{-s}}^2=\sum_{N \geq 0}(1+\lambda_d(\beta+N-1))^{-s}\|F_N(t)\|_{L^2}^2.
    \end{equation}

    \item Since $1+\lambda_d(\beta+N-1)$ is comparable to $(N+1)^2$, the quotient defining $C_{\rho}$ is $O(N^{s-2})$ as $N \to \infty$. Since $s<2$ and $\rho \notin \mathbb N$, the constant $C_{\rho}$ in (ii) is finite.
    \end{itemize}
    Therefore, a combination of these observations together with Young's convolution inequality yields that
    \begin{equation}\label{eq-est-w}
        \begin{aligned}
           \|w_N\|_{X_{\rho}}&=\|e^{\rho t}w_N\|_{L^2(\mathbb R; L^2)}\\
            &\leq \|e^{\rho t}K_{\rho, N}\|_{L^1(\mathbb R)}\|e^{\rho t}F_N\|_{L^2(\mathbb R; L^2)}\\
            &\leq C_{\rho}(1+\lambda_d(\beta+N-1))^{-s/2}\|e^{\rho t}F_N\|_{L^2(\mathbb R; L^2)}
        \end{aligned}
    \end{equation}
    and so
    \begin{equation*}
        \begin{aligned}
            \|w\|_{X_{\rho}}^2&=\sum_{N \geq 0} \|w_N\|_{X_{\rho}}^2 \\
            &\leq C_{\rho}^2\sum_{N \geq 0}(1+\lambda_d(\beta+N-1))^{-s} \int_{\mathbb R} e^{2\rho t}\|F_N(t)\|_{L^2}^2\,dt\\
            &=C_{\rho}^2\|F\|_{Y_{\rho}}^2.
        \end{aligned}
    \end{equation*}

    For general $F \in Y_{\rho}$, choose $F^{(j)} \to F$ in $Y_{\rho}$, where each $F^{(j)}$ is smooth and compactly supported in time and has only finitely many nonzero spectral components. Let $w^{(j)}$ be the corresponding solutions constructed above. Then the preceding estimate shows that $w^{(j)}$ converges in $X_{\rho}$ to a limit $w$, with $\|w\|_{X_{\rho}} \leq C_{\rho}\|F\|_{Y_{\rho}}$. Passing to the limit in the convolution formulas using  \eqref{eq-est-w}, we also obtain $w_N=K_{\rho, N} \ast F_N$ for every $N$.

    Furthermore, the convergences in $X_{\rho}$ and $Y_{\rho}$ imply that $w^{(j)} \to w$ in $L^2_{\rm loc}(\mathbb R; L^2)$ and $F^{(j)} \to F$ in $L^2_{\rm loc}(\mathbb R; \mathcal H^{-s})$. Since $L_b\phi \in L^2$ and $\phi \in \mathcal H^s$ for every $\phi \in \mathcal H^2$, we may pass to the limit in the weak equation $\mathcal Pw^{(j)}=F^{(j)}$ and obtain $\mathcal Pw=F$ in the desired sense. 

    For uniqueness, let $w, \widetilde w \in X_{\rho}$ be two solutions. Since their difference satisfies the homogeneous equation on each eigenspace, we have
    \begin{equation*}
        e^{\rho t}(w-\widetilde w)_N(t)=e^{(\rho-N+1)t}A_N+e^{(\rho+m+N-1)t}B_N
    \end{equation*}
    for some $A_N, B_N \in E_b^{\beta+N-1}$. The second exponent is positive and strictly larger than the first, so the square integrability of $e^{\rho t}(w-\widetilde w)_N(t)$ as $t \to \infty$ implies $B_N=0$. Moreover, since $\rho-N+1 \neq 0$, the remaining term is not square integrable on $\mathbb R$ unless $A_N=0$. Hence, every component of $w-\widetilde w$ must vanish, and completeness gives $w=\widetilde w$. Finally, the construction of $w$ is linear in $F$, which finishes the proof of (i) and (ii).

    \medskip

    We next estimate $C_{\rho}$ to prove (iii). If $\rho \in \mathbb N+1/2$ and $\rho \geq 1$, then $|N-1-\rho| \geq 1/2$ for every $N \geq 0$. In particular, we have
    \begin{equation*}
        \frac{(1+\lambda_d(\beta+N-1))^{s/2}}{|N-1-\rho|(m+N-1+\rho)} \leq C 
        \begin{cases}
            \rho^{s-1} & \text{if $N-1 \leq 2\rho$},\\
             (N-1)^{s-2} & \text{if $N-1 > 2\rho$}.
        \end{cases}
    \end{equation*}
    Since $s<2$ and $\rho \geq 1$, both bounds are at most $C\rho^{s-1}$. 
    
    \medskip

    Finally, we prove (iv). Let $0<\rho_0<\rho_1$ be nonintegers and $F \in Y_{\rho_0} \cap Y_{\rho_1}$. The kernels $K_{\rho_0, N}$ and $K_{\rho_1, N}$ coincide unless $\rho_0<N-1<\rho_1$. For such an $N$, we have
    \begin{equation*}
        K_{\rho_0, N}(t)-K_{\rho_1, N}(t)=-\frac{e^{-(N-1)t}}{m+2N-2},
    \end{equation*}
    and define
    \begin{equation*}
        \Psi_N \coloneqq -\frac{1}{m+2N-2}\int_{\mathbb R}e^{(N-1)\tau}F_N(\tau)\,d\tau.
    \end{equation*}
    To see that $\Psi_N$ is well defined, we use \eqref{eq-duality-F} and the Cauchy--Schwarz inequality on $(-\infty, 0)$ and $(0, \infty)$, with weights $\rho_0$ and $\rho_1$, respectively, to obtain
    \begin{equation*}
            \int_{\mathbb R} e^{(N-1)\tau}\|F_N(\tau)\|_{L^2}\,d\tau \leq (1+\lambda_d(\beta+N-1))^{s/2}\left(\frac{\|F\|_{Y_{\rho_0}}}{\sqrt{2(N-1-\rho_0)}}+\frac{\|F\|_{Y_{\rho_1}}}{\sqrt{2(\rho_1-N+1)}}\right).
    \end{equation*}
    The right-hand side is finite since $\rho_0<N-1<\rho_1$.

    We now use the convolution formula to find that
    \begin{equation*}
        (\mathcal S_{\rho_0}F-\mathcal S_{\rho_1}F)_N=
        \begin{cases}
            e^{-(N-1)t}\Psi_N & \text{if $\rho_0<N-1<\rho_1$},\\
            0 & \text{otherwise},
        \end{cases}
    \end{equation*}
    which finishes the proof of (iv).
\end{proof}

\begin{lemma}\label{lem-decomp-F}
    Let $s$ satisfy \eqref{eq-cond-s}, let $\rho>0$ with $\rho \notin \mathbb N$, and let $F \in Y_{\rho}$. Suppose that $F=F_{\mathrm c}+F_{\mathrm r}$, where $F_{\mathrm c} \in L^2(\mathbb R; L^2(\mathbb S^{d-1}))$ has compact support in $t$ and 
    \begin{equation*}
        M \coloneqq \sup_{t \in \mathbb{R}}e^{\rho t}\|F_{\mathrm r}(t)\|_{\mathcal H^{-s}} <\infty.
    \end{equation*}
    Then we have
    \begin{equation*}
        \|(\mathcal S_{\rho}F)(t)\|_{L^2} \leq C_F e^{-\rho t}
    \end{equation*}
    for all sufficiently large $t$.
\end{lemma}

\begin{proof}
    Write $w=\mathcal S_{\rho}F$. From the proof of Lemma~\ref{lem-kernel-representation}, we have the representation formula for each component: $w_N=K_{\rho, N} \ast F_N$. For $h \neq 0$, we define
    \begin{equation*}
        \alpha_{\rho}(h) \coloneqq \sup_{N \geq 0} (1+\lambda_d(\beta+N-1))^{s/2}e^{\rho h}|K_{\rho, N}(h)|.
    \end{equation*}
Then for each $L \geq 0$, the orthogonality of $\{w_N\}$, $\{F_N\}$, Minkowski's inequality, and the definition of $\mathcal H^{-s}$ show that
    \begin{equation}\label{eq-convolution-F}
        \begin{aligned}
            e^{\rho t}\left(\sum_{N=0}^L\|w_N(t)\|_{L^2}^2 \right)^{1/2} &\leq \int_{\mathbb{R}} e^{\rho t}\left(\sum_{N=0}^L|K_{\rho, N}(t-\tau)|^2\|F_N(\tau)\|_{L^2}^2 \right)^{1/2} \,d\tau\\
            &\leq \int_{\mathbb{R}}\alpha_{\rho}(t-\tau)e^{\rho\tau}\left(\sum_{N=0}^L(1+\lambda_d(\beta+N-1))^{-s}\|F_N(\tau)\|_{L^2}^2 \right)^{1/2}\,d\tau\\
            &\leq \int_{\mathbb{R}}\alpha_{\rho}(t-\tau)e^{\rho\tau}\|F(\tau)\|_{\mathcal H^{-s}}\,d\tau.
        \end{aligned}
    \end{equation}
    Whenever the last integral is finite, letting $L \to \infty$ together with the orthogonality implies the desired bound for $e^{\rho t}\|(\mathcal S_{\rho}F)(t)\|_{L^2}$.

    To verify the boundedness of the last integral, we first claim that
    \begin{equation}\label{eq-claim-alpha}
        \alpha_{\rho} \in L^1(\mathbb R) \quad \text{and} \quad \sup_{|h| \geq 1}\alpha_{\rho}(h) <\infty.
    \end{equation}
    Indeed, we choose an integer $N_{\ast}>2(\rho+1)$ and set
     \begin{equation*}
     \begin{aligned}
          \alpha_{\rho, {\rm low}}(h) &\coloneqq \sup_{0 \leq N <N_{\ast}} (1+\lambda_d(\beta+N-1))^{s/2}e^{\rho h}|K_{\rho, N}(h)|,\\
          \alpha_{\rho, {\rm high}}(h) &\coloneqq \sup_{N \geq N_{\ast}} (1+\lambda_d(\beta+N-1))^{s/2}e^{\rho h}|K_{\rho, N}(h)|.
     \end{aligned}
    \end{equation*}
    It follows from the definition of $K_{\rho, N}$ in Lemma~\ref{lem-kernel-representation} that $\alpha_{\rho, {\rm low}}(h) \in L^1(\mathbb R) \cap L^{\infty}(\mathbb R)$. For $N \geq N_{\ast}$, we obtain that
    \begin{equation*}
        e^{\rho h}|K_{\rho, N}(h)|=\frac{1}{m+2N-2}
        \begin{cases}
            e^{-(N-1-\rho)h} & \text{if $h>0$},\\
            e^{-(m+N-1+\rho)|h|} &\text{if $h<0$}.
        \end{cases}
    \end{equation*}
    Since $1+\lambda_d(\beta+N-1)$ is comparable to $N^2$, we have
    \begin{equation*}
        \alpha_{\rho, {\rm high}}(h) \leq C\sup_{N \geq N_{\ast}}N^{s-1}e^{-cN|h|}.
    \end{equation*}
    When $|h| \leq 1$, we have
        \begin{equation*}
            N^{s-1}e^{-cN|h|}=|h|^{1-s}(N|h|)^{s-1}e^{-cN|h|} \leq C|h|^{1-s};
        \end{equation*}
    while when $|h|>1$, we have
    \begin{equation*}
        N^{s-1}e^{-cN|h|}=N^{s-1}e^{-cN|h|/2}e^{-cN|h|/2}\leq Ce^{-c|h|/2}.
    \end{equation*}
    A combination of all these estimates finishes the proof of \eqref{eq-claim-alpha}.

    We now estimate the last integral in \eqref{eq-convolution-F}. For $F_{\mathrm r}$, the assumption on $F_{\mathrm r}$ and \eqref{eq-claim-alpha} show that
    \begin{equation*}
        \int_{\mathbb R} \alpha_{\rho}(t-\tau)e^{\rho \tau}\|F_{\mathrm r}(\tau)\|_{\mathcal H^{-s}}\,d\tau \leq  M \|\alpha_{\rho}\|_{L^1} <\infty.
    \end{equation*}
    For $F_{\mathrm c}$, suppose that $\mathrm{supp}_tF_{\mathrm c} \subset [-T, T]$ for some $T>0$. For $t \geq T+1$, we use \eqref{eq-claim-alpha} and the Cauchy--Schwarz inequality to find that 
\begin{equation*}
    \int_{\mathbb R} \alpha_\rho(t-\tau)e^{\rho\tau}
    \|F_{\mathrm c}(\tau)\|_{\mathcal H^{-s}}\,d\tau
    \leq \sup_{|h|\geq1}\alpha_\rho(h)
    \sqrt{2T}\|F_{\mathrm c}\|_{Y_\rho}<\infty.
\end{equation*}
This finishes the proof.
\end{proof}

\subsection{Proof of Theorem~\ref{main-case2}}
 Throughout this subsection, fix $s$ satisfying \eqref{eq-cond-s} and set $\varepsilon=(s-3/2)/\beta>0$. Moreover, we take $T_0>1$ sufficiently large so that $\|v(t)\|_{L^{\infty}(\mathbb S^{d-1})} < \min\{1, c_{\rm one}/2^{\beta+1}\}$ for $t \geq T_0$.

The following lemma is obtained from the mean value inequality and the Caccioppoli inequality by passing to logarithmic radial coordinates.
\begin{lemma}\label{lem-Caccio}
    There exists a constant $C>0$, depending only on $d$ and $\beta$, such that
    \begin{equation*}
        \|v(T)\|_{L^{\infty}}^2 \leq Ch^{-d} \int_{T-h}^{T+h}\|v(\tau)\|_{L^2}^2 \,d\tau
    \end{equation*} 
    and
    \begin{equation*}
    \int_{T+h}^{T+2h}\|v_t(\tau)\|_{L^2}^2 \,d\tau \leq Ch^{-2}\int_{T}^{T+3h}\|v(\tau)\|_{L^2}^2 \,d\tau
    \end{equation*}
     for every $T \geq T_0$ and $h \in (0, 1]$. 
\end{lemma}

\begin{proof}
    Fix $T \geq T_0$, $h \in (0, 1]$, $\theta \in \mathbb S^{d-1}$, and set $r=e^{-T}$. 
    It is easy to check that
    \begin{equation*}
        v(T, \theta)=e^{\beta T}(u-b)(e^{-T}\theta)=r^{-\beta}(u-b)(r\theta)
    \end{equation*}
    and
    \begin{equation*}
        B_{rh/4}(r\theta) \subset B_{re^{h}} \setminus B_{re^{-h}} \subset B_1.
    \end{equation*}
    Since $\Delta u=f(u)$, $\Delta b=f(b)$, and $f$ is increasing, we have
    \begin{equation*}
        \Delta ((u-b)^2)=2|\nabla (u-b)|^2+2(u-b)(f(u)-f(b)) \geq 0.
    \end{equation*}
    Thus, applying the mean value inequality for $(u-b)^2$ in $B_{rh/4}(r\theta)$ and using the change of variables, we obtain
    \begin{equation*}
        \begin{aligned}
            |v(T, \theta)|^2 &\leq Ch^{-d}r^{-2\beta-d} \int_{B_{rh/4}(r\theta)}|(u-b)(x)|^2\,dx\\
            &\leq Ch^{-d}\int_{T-h}^{T+h}e^{(2\beta+d)(T-\tau)}\|v(\tau)\|_{L^2}^2\,d\tau\\
            &\leq Ch^{-d}\int_{T-h}^{T+h}\|v(\tau)\|_{L^2}^2\,d\tau.
        \end{aligned}
    \end{equation*}
    Taking the supremum over $\theta$ proves the first inequality.
    
    For the second inequality, we test the equation $\Delta (u-b)=f(u)-f(b)$ against $\eta^2(u-b)$ and apply Young's inequality to find
    \begin{equation}\label{eq-Caccio}
        \int_{B_1}\eta^2|\nabla (u-b)|^2 \leq 4\int_{B_1}|\nabla \eta|^2 (u-b)^2 \quad \text{for every $\eta \in C_c^{\infty}(B_1)$}.
    \end{equation}
    Choose a cut-off function $\chi \in C_c^{\infty}(T, T+3h)$ such that $0 \leq \chi \leq 1$, $\chi=1$ on $[T+h, T+2h]$, and $|\chi'|\leq C/h$. If we set $\eta(x)=\chi(-\log|x|)$, then we have $|\nabla \eta(x)| \leq C(h|x|)^{-1}$. By observing that
    \begin{equation*}
        |\nabla (u-b)| \geq |\partial_r(u-b)(r\theta)|=r^{\beta-1}|(\beta v-v_t)(-\log r, \theta)|,
    \end{equation*}
    we use \eqref{eq-Caccio} and the change of variables to arrive at
    \begin{equation*}
        \int_{T+h}^{T+2h}e^{-m\tau}\|\beta v(\tau)-v_t(\tau)\|_{L^2}^2 \,d\tau \leq Ch^{-2}\int_{T}^{T+3h}e^{-m\tau}\|v(\tau)\|_{L^2}^2 \,d\tau.
    \end{equation*}
    Here the weight $e^{-m\tau}$ is comparable to $e^{-mT}$ since $0 \leq \tau-T  \leq 3$. Therefore, the inequality
    \begin{equation*}
        \|v_t\|_{L^2}^2 \leq 2\|\beta v-v_t\|_{L^2}^2+2\beta^2\|v\|_{L^2}^2
    \end{equation*}
    finishes the proof.
\end{proof}

We are now ready to prove the first part of Theorem~\ref{main-case2}: either $v$ has a nonzero leading eigenfunction or $v$ decays at every exponential rate.
\begin{proposition}\label{prop-alternative}
    One of the following alternatives holds. 
    \begin{enumerate}[(i)]
        \item There exist an integer $N \geq 2$ and a nonzero $\Psi_N \in E_b^{\beta+N-1}$ such that
        \begin{equation*}
            v(t)=e^{-(N-1)t}\Psi_N+o(e^{-(N-1)t}) \quad \text{in $L^2(\mathbb S^{d-1})$}.
        \end{equation*}

        \item For every $M>0$, there exist $C_M>0$ and $T_M \geq T_0$ such that
        \begin{equation*}
            \|v(t)\|_{L^{\infty}(\mathbb S^{d-1})} \leq C_M e^{-Mt} \quad \text{for $t \geq T_M$}.
        \end{equation*}
    \end{enumerate}
\end{proposition}

\begin{proof}
    Choose a cut-off function $\chi \in C^{\infty}(\mathbb R)$ such that $0 \leq \chi \leq 1$, $\chi=0$ on $(-\infty, T_0]$, and $\chi=1$ on $[T_0+1, \infty)$. For $w \coloneqq \chi v$, Lemma~\ref{lem-equation-H2} shows that
    \begin{equation*}
        \mathcal P w=[2\chi'v_t+(\chi''-m\chi')v]+[-\chi \mathcal N (v)] \eqqcolon F_{\mathrm c}+F_{\mathrm r}
    \end{equation*}
    in the sense of distributions on $\mathbb R$ with values in $\mathcal H^{-2}$. Since $v$ is $C^1$ on bounded time intervals, we have $F_{\mathrm c} \in L^2(\mathbb R; L^2(\mathbb S^{d-1}))$ and $\mathrm{supp}_tF_{\mathrm c} \subset [T_0, T_0+1]$.

    Choose $\rho_0 \in (0, \alpha)$, where $\alpha \in (0,1)$ is the constant in \eqref{eq-cond-delta}, so that $w \in X_{\rho_0}$. Suppose now that $w \in X_{\rho}$ for some $\rho>0$ with $\rho \notin \mathbb N$, and choose $\rho' \notin \mathbb N$ such that $(1+\varepsilon/3)\rho<\rho'<(1+2\varepsilon/3)\rho$. Since $F_{\mathrm c} \in L^2(\mathbb R; L^2)$ has compact support in $t$, we have $F_{\mathrm c} \in Y_{\rho} \cap Y_{\rho'}$. Moreover, applying the first estimate in Lemma~\ref{lem-Caccio} with $T=t \geq T_0+2$, $h=1$, and using that $w=v$ on $[T_0+1, \infty)$, we obtain
    \begin{equation*}
        \|v(t)\|_{L^{\infty}} \leq C\left(\int_{t-1}^{t+1} \|w(\tau)\|_{L^2}^2\,d\tau\right)^{1/2} \leq Ce^{-\rho (t-1)}\|w\|_{X_{\rho}} \quad \text{for $t \geq T_0+2$}.
    \end{equation*}
    Then Lemma~\ref{lem-remainder} gives that
    \begin{equation*}
        \|\mathcal N(v(t))\|_{\mathcal H^{-s}} \leq C\|v(t)\|_{L^{\infty}(\mathbb S^{d-1})}^{1+\varepsilon}=O(e^{-(1+\varepsilon)\rho t}).
    \end{equation*}
    This remainder estimate implies
    \begin{equation*}
        \sup_{t\in\mathbb R}e^{\rho't}\|F_{\mathrm r}(t)\|_{\mathcal H^{-s}} <\infty 
    \end{equation*}
    and
    \begin{equation*}
        \|F_{\mathrm r}\|_{Y_{\rho'}}^2 = \int_{\mathbb R}e^{2\rho't}\|\chi \mathcal N(v(t))\|_{\mathcal H^{-s}}^2\,dt \leq C+C\int_{T_0+2}^{\infty} e^{-2((1+\varepsilon)\rho-\rho')t}\,dt<\infty.
    \end{equation*}
    Therefore, Lemma~\ref{lem-kernel-representation} (i) and (iv) give that $w=\mathcal S_{\rho}F$ and
    \begin{equation}\label{eq-weighted-decomposition}
        w(t)-(\mathcal S_{\rho'}F)(t)=\sum_{\substack{N \geq 2\\ \rho<N-1<\rho'}} e^{-(N-1)t}\Psi_N \quad \text{for some $\Psi_N \in E_b^{\beta+N-1}$},
    \end{equation}
    while Lemma~\ref{lem-decomp-F} gives that $\|(\mathcal S_{\rho'}F)(t)\|_{L^2}=O(e^{-\rho't})$.
    
    If some $\Psi_N$ in the decomposition \eqref{eq-weighted-decomposition} is nonzero, let $N_0$ be the smallest such index. Since $\rho'>N_0-1$ and all the remaining terms decay faster than $e^{-(N_0-1)t}$, we obtain 
    \begin{equation*}
        e^{(N_0-1)t}v(t) \to \Psi_{N_0} \quad \text{in $L^2(\mathbb S^{d-1})$},
    \end{equation*}
    which proves the first alternative. Otherwise, we have $w=\mathcal S_{\rho'}F \in X_{\rho'}$, and we repeat the argument with $\rho'$ in place of $\rho$. If no nonzero $\Psi_N$ appears at any step, we obtain a sequence of weights $\rho_j$ such that $w \in X_{\rho_j}$ and $\rho_{j+1} >(1+\varepsilon/3)\rho_j$. Since $\rho_j \to \infty$, we arrive at the second alternative in this case.    
\end{proof}

It remains to show that the second alternative implies that $v$ vanishes for all sufficiently large $t$. We use the bound in Lemma~\ref{lem-kernel-representation} (iii), by choosing the weight in terms of the size of $v$.

\begin{proposition}\label{prop-rigidity}
    If the second alternative in Proposition~\ref{prop-alternative} holds, then $u=b$ in a neighborhood of the origin.
\end{proposition}

\begin{proof}
    For $T \geq T_0$, let $D_T \coloneqq \sup_{t \geq T}\|v(t)\|_{L^{\infty}}$. If $D_T=0$, then the conclusion follows, so we may assume that $0<D_T \leq 1$.

    For fixed $\rho \in \mathbb N+1/2$, choose a cut-off function $\chi \in C^{\infty}(\mathbb R)$ such that $0 \leq \chi \leq 1$, $\chi=0$ on $(-\infty, T+1/\rho]$, $\chi=1$ on $[T+2/\rho, \infty)$, and $|\chi'| \leq C\rho$, $|\chi''|\leq C\rho^2$. For $w \coloneqq \chi v$, we again have
    \begin{equation*}
        \mathcal P w=[2\chi'v_t+(\chi''-m\chi')v]+[-\chi \mathcal N (v)] \eqqcolon F_{\mathrm c}+F_{\mathrm r}
    \end{equation*}
    in the sense of distributions on $\mathbb R$ with values in $\mathcal H^{-2}$. We note that $w \in X_{\rho}$ due to the decay assumption on $v$.

    We first estimate $\|F_{\mathrm c}\|_{Y_{\rho}}$ and $\|F_{\mathrm r}\|_{Y_{\rho}}$. By applying the second estimate in Lemma~\ref{lem-Caccio} with $h=1/\rho$, we have
    \begin{equation*}
    \int_{T+1/\rho}^{T+2/\rho}\|v_t(\tau)\|_{L^2}^2 \,d\tau \leq C\rho^{2}\int_{T}^{T+3/\rho}\|v(\tau)\|_{L^2}^2 \,d\tau \leq C\rho D_T^2.
    \end{equation*}
    Since $\mathrm{supp}_tF_{\mathrm c} \subset [T+1/\rho, T+2/\rho]$, we obtain
    \begin{equation*}
            \|F_{\mathrm c}\|_{Y_{\rho}}^2 \leq Ce^{2\rho T}\int_{T+1/\rho}^{T+2/\rho} \|F_{\mathrm c}\|_{L^2}^2 \,dt \leq Ce^{2\rho T} \rho^3D_T^2.
    \end{equation*}
    For $F_{\mathrm r}$, we consider two intervals $[T, T+3/\rho]$ and $[T+3/\rho, \infty)$. In $[T, T+3/\rho]$, Lemma~\ref{lem-remainder} gives
    \begin{equation*}
        \|\mathbf{1}_{[T, T+3/\rho]} F_{\mathrm r}\|_{Y_{\rho}}^2 \leq C e^{2\rho T} \rho^{-1}D_T^{2(1+\varepsilon)}.
    \end{equation*}
    When $t \geq T+3/\rho$, we have $w=v$ on $[t-1/\rho, t+1/\rho]$. Then a combination of Lemma~\ref{lem-remainder} and the first estimate in Lemma~\ref{lem-Caccio} implies that
    \begin{equation*}
        \|\mathcal N(v(t))\|_{\mathcal H^{-s}}^2 \leq CD_T^{2\varepsilon}\|v(t)\|_{L^{\infty}}^2 \leq CD_T^{2\varepsilon}\rho^d \int_{t-1/\rho}^{t+1/\rho} \|w(\tau)\|_{L^2}^2 \,d\tau.
    \end{equation*}
   We employ this estimate and change the order of integration to find that
    \begin{equation*}
        \begin{aligned}
            \|\mathbf{1}_{[T+3/\rho, \infty)} F_{\mathrm r}\|_{Y_{\rho}}^2 &\leq CD_T^{2\varepsilon}\rho^d \int_{\mathbb R} e^{2\rho \tau} \|w(\tau)\|_{L^2}^2 \left(\int_{\tau-1/\rho}^{\tau+1/\rho}\,dt\right) \,d\tau\\
            &\leq CD_T^{2\varepsilon}\rho^{d-1} \|w\|_{X_{\rho}}^2.
        \end{aligned}
    \end{equation*}
    Combining these estimates, we arrive at
    \begin{equation*}
        \|F_{\mathrm r}\|_{Y_{\rho}}^2 \leq  C e^{2\rho T} \rho^{-1}D_T^{2(1+\varepsilon)}+ CD_T^{2\varepsilon}\rho^{d-1} \|w\|_{X_{\rho}}^2.
    \end{equation*}
     In particular, an application of Lemma~\ref{lem-kernel-representation} (i)--(iii) yields that $w=\mathcal S_{\rho}(F_{\mathrm c}+F_{\mathrm r})$ with the estimate
     \begin{equation*}
         \|w\|_{X_{\rho}} \leq C\rho^{s-1}\|F_{\mathrm c}+F_{\mathrm r}\|_{Y_{\rho}} \leq Ce^{\rho T}\rho^{s+1/2}D_T+ C\rho^{s+(d-3)/2}D_T^{\varepsilon}\|w\|_{X_{\rho}}.
     \end{equation*}
    Thus, if 
    \begin{equation}\label{eq-DT-half1}
        C \rho^{s+(d-3)/2}D_T^{\varepsilon} \leq 1/2,
    \end{equation}
    we can absorb the second term on the right-hand side to have
    \begin{equation*}
        \|w\|_{X_{\rho}} \leq Ce^{\rho T}\rho^{s+1/2}D_T,
    \end{equation*}
    and so 
    \begin{equation}\label{eq-DT-half2}
        D_t \leq C\rho^{d/2}e^{-\rho t}\|w\|_{X_{\rho}} \leq C\rho^{s+(d+1)/2}e^{-\rho(t-T)}D_T \quad \text{for $t \geq T+3/\rho$},
    \end{equation}
    where we argued as in the proof of Proposition~\ref{prop-alternative}. 

    We now employ an iteration argument by choosing $\rho$ in terms of $D_T$. Fix $0<\kappa<\varepsilon/(s+(d-3)/2)$. For sufficiently large $T$, we can choose $\rho_T \in \mathbb N+1/2$ such that
    \begin{equation*}
        D_T^{-\kappa} \leq \rho_T \leq 2D_T^{-\kappa},
    \end{equation*}
    which is possible since $D_T \to 0$ as $T \to \infty$. Then we have
    \begin{equation*}
        C \rho_T^{s+(d-3)/2}D_T^{\varepsilon} \leq CD_T^{\varepsilon-\kappa(s+(d-3)/2)} \to 0 \quad \text{as $T \to \infty$}.
    \end{equation*}
    Thus, for sufficiently large $T$, the absorption condition \eqref{eq-DT-half1} holds, and \eqref{eq-DT-half2} applies.

    Moreover, for such a pair $(T, \rho_T)$, we observe that
    \begin{equation*}
        C\rho_T^{s+(d+1)/2}e^{-\rho_T(t-T)}  \leq C\rho_T^{s+(d+1)/2}e^{-\rho_T(T'-T)} = Ce^{-A_{\ast}}\rho_T^{s+(d+1)/2-A_{\ast}} 
    \end{equation*}
    for every $A_{\ast} \geq 3$ and $t \geq T'$, where
     \begin{equation*}
        T'=T+\frac{A_{\ast}(1+\log \rho_T)}{\rho_T}.
    \end{equation*}
    Thus, we can choose $A_{\ast}$ large enough so that $C\rho_T^{s+(d+1)/2}e^{-\rho_T(t-T)} \leq 1/2$ for $t \geq T'$, where $C$ is the constant in \eqref{eq-DT-half2}. In summary, we have
    \begin{equation*}
        D_{T'} \leq \frac{1}{2}D_T \quad \text{and} \quad T'-T \leq CD_T^{\kappa}(1+|\log D_T|).
    \end{equation*}
    Finally, take $T_1$ sufficiently large to guarantee the existence of $\rho_{T_1}$, and apply this construction repeatedly to obtain $T_{j+1}$ from $T_j$. If $D_{T_j}=0$ at some step, the desired conclusion follows. Otherwise, we have $D_{T_j} \leq 2^{1-j}D_{T_1}$ and
    \begin{equation*}
        \sum_{j=1}^{\infty}(T_{j+1}-T_j) \leq CD_{T_1}^{\kappa} \sum_{j=0}^{\infty} 2^{-\kappa j} (1+|\log D_{T_1}|+j\log2)<\infty.
    \end{equation*}
    Hence, $T_j$ converges to a finite time $T_{\ast}$ and $D_t=0$ for every $t>T_{\ast}$.    
\end{proof}

\begin{proof}[Proof of Theorem~\ref{main-case2}]
    It immediately follows from Propositions~\ref{prop-alternative} and~\ref{prop-rigidity}.
\end{proof}

\section{Cylindrical cones}\label{sec-case3}
Throughout this section, suppose that $u \in H^1(B_1)$ is a nonnegative local minimizer of $\mathcal J_{\gamma}$ with a blow-up $b \in \mathcal B_{\ell}$ at the origin for some $1\leq \ell \leq d-2$. After a rotation, we write
\begin{equation*}
    b(y, z)=B(y), \quad (y, z) \in \mathbb R^n \times \mathbb R^{\ell}, \quad n=d-\ell \geq 2,
\end{equation*}
where $B$ is a positive cone. If $B$ is translational, then by \cite[Theorem~1.1]{CT26}, there exist $C>0$ and $\alpha, r_0>0$ such that
\begin{equation*}
    \|u_r-b\|_{L^{\infty}(B_1)} \leq C|\log r|^{-\alpha} \quad \text{for every $r \in (0, r_0)$}.
\end{equation*}
Recalling that $v(t, \theta)=u_{e^{-t}}(\theta)-b(\theta)$, we obtain
\begin{equation*}
    \|v(t)\|_{L^{\infty} (\mathbb S^{d-1})} \leq Ct^{-\alpha} \quad \text{for all sufficiently large $t$.}
\end{equation*}

The following theorem determines the decay rate and the leading profile of the error, and so the normalized second blow-up. We use the eigenspaces $E_b^{\sigma}$ and the kernel $K_b$ introduced in Section~\ref{sec-introduction}.
\begin{theorem}\label{main-case3}
    Let $d \geq 3$, $1<\gamma<2$, and let $u \in H^1(B_1)$ be a nonnegative local minimizer of $\mathcal{J}_{\gamma}$. Suppose that $b \in \mathcal B_{\ell}$ is a blow-up of $u$ at the origin for some $1 \leq \ell \leq d-2$, and that its base cone $B$ is translational. Then one of the following alternatives holds.
    \begin{enumerate}[(i)]
        \item (Exact cone) $u=b$ in a neighborhood of the origin.

        \item (Fast regime) There exist $\nu >0$ and a nonzero $\Psi \in E_b^{\beta+\nu}$ such that
          \begin{equation*}
            u_r-b =r^\nu\Psi+ o(r^\nu) \quad \text{in }L^2(\mathbb{S}^{d - 1}).
        \end{equation*}

        \item (Slow regime) There exist $(p_{\ast}, \alpha_0) \in \mathcal{Z}(G/(2m))$ and an $L^2$-normalized Jacobi field $\Phi \in K_b$ such that
          \begin{equation*}
            u_r-b=[\alpha_0 p_\ast (p_\ast - 2)|\log r|]^{-1/(p_\ast - 2)}\Phi + o(|\log r|^{-1/(p_\ast - 2)}) \quad \text{in }L^2(\mathbb{S}^{d - 1}).
        \end{equation*}
        The $\beta$-homogeneous extension of $\Phi$ depends only on $y$.
    \end{enumerate}
    In (iii), $G$ is the reduced energy of Lemma~\ref{lem-profiles3} and $G \not\equiv 0$ near the origin. The pair $(\nu, \Psi)$ in (ii) and the triple $(p_{\ast}, \alpha_0, \Phi)$ in (iii) are unique. In particular, \eqref{eq-second-blow-up} converges to $\Psi/\|\Psi\|_{L^2}$ in (ii) and to $\Phi$ in (iii). 
\end{theorem}

We first treat the fast regime as in Section~\ref{sec-case2}, without assuming that $B$ is translational. In the slow regime, we separate the base and rotation directions and reduce the problem to a perturbed finite-dimensional gradient flow.

\subsection{Spectrum and remainder estimates}
For $\theta=(y, z) \in \mathbb S^{d-1}$ with $y \neq 0$, we write $\omega=y/|y| \in \mathbb S^{n-1}$. Then
\begin{equation*}
    b(\theta)=|y|^{\beta}B(\omega) \quad \text{and} \quad f'(b(\theta))=|y|^{-2}f'(B(\omega)).
\end{equation*}
On the base sphere $\mathbb S^{n-1}$, let $H_B=-\Delta_{\omega}+f'(B)$. Since $\min_{\mathbb S^{n-1}}f'(B)>0$, all eigenvalues of $H_B$ are positive. Thus, we may write them as $\lambda_n(\sigma_j)$ for $j \geq 0$, with $\sigma_j>0$, counted with multiplicity and in nondecreasing order. We identify the $\beta$-homogeneous Jacobi fields of $B$ with the subspace
\begin{equation*}
    K_B \coloneqq \{|y|^{\beta}\psi(\omega) : \psi \in \mathrm{ker}(H_B-\lambda_n(\beta))\} \subset K_b.
\end{equation*}

We first describe the spectrum of $H_b$ and, when $B$ is
translational, the decomposition of $K_b$.
\begin{lemma}\label{lem-spectrum3}
     We have $\sigma_j \geq \sigma_0>\beta-2$ for every $j \geq 0$, and the eigenvalues of $H_b$ are
    \begin{equation*}
        \lambda_d(\sigma_j+a) \quad \text{for $j \geq 0$ and $a=0, 1, \ldots$}.
    \end{equation*}
    Moreover, if $B$ is translational, then
    \begin{equation*}
        K_b=K_B \oplus K_b^z \quad \text{for $K_b^z=\mathrm{span}\{z_h\partial_{y_i}B : 1 \leq i \leq n, 1\leq h\leq \ell$}\},
    \end{equation*}
    where the sum is orthogonal in $L^2$.
\end{lemma}

\begin{proof}
    By \cite[Lemma~7.2 and (7.3)]{CT26}, we have $\sigma_0>\beta-2$, and the nonzero functions $\phi$ constructed there belong to $C^{\infty}(\mathbb S^{d-1} \setminus \{y=0\})$ and satisfy
    \begin{equation*}
        (-\Delta_{\theta}+f'(b))\phi=\lambda_d(\sigma_j+q+2p)\phi \quad \text{on $\mathbb S^{d-1} \setminus \{y=0\}$}.
    \end{equation*}
    Here $q$ denotes the degree of a spherical harmonic in the $z$-variables and $p \in \mathbb N_0$ denotes the degree of a Jacobi polynomial. We then set $a=q+2p \in \mathbb N_0$.

    To identify each such $\phi$ as an eigenfunction of the Friedrichs realization $H_b$, it remains to verify that $\phi \in D(H_b)$. The explicit formula for $\phi$ gives $|\phi| \leq C|y|^{\sigma_j}$ and $|\nabla_{\theta}\phi| \leq C|y|^{\sigma_j-1}$ near the axis. Choose a smooth cut-off function $\chi_{\delta}$ such that $\chi_{\delta}=0$ on $\{|y| \leq \delta\}$ and $\chi_{\delta}=1$ on $\{|y| \geq 2\delta\}$, with $|\nabla_{\theta}\chi_{\delta}| \leq C\delta^{-1}$. Since $f'(b) \leq C|y|^{-2}$ and the spherical measure near the axis has a radial factor comparable to $\tau^{n-1}\,d\tau$ for $\tau=|y|$, we obtain
    \begin{equation*}
        \|(1-\chi_{\delta})\phi\|_{L^2}^2+Q_b((1-\chi_{\delta})\phi) \leq C\delta^{2\sigma_j+n-2} \to 0,
    \end{equation*}
    which implies $\phi \in D(Q_b)$. On the other hand, the weak eigenvalue equation $ H_b\phi=\lambda_d(\sigma_j+a)\phi$ extends by density to all test
    functions in $D(Q_b)$. Since $\phi\in L^2$, the definition of the associated operator gives $\phi\in D(H_b)$.

    If $B$ is translational, the kernel decomposition follows from \cite[Proposition 7.1 and Corollary 7.3]{CT26}. The sum is orthogonal because the functions in $K_B$ are even in $z$ and those in $K_b^z$ are odd.
\end{proof}

% In particular, the exponent $\nu$ in Theorem~\ref{main-case3} (ii) is of the form $\nu=\sigma_j+a-\beta>0$ for some $j \geq 0$ and $a \in \{0, 1, \ldots\}$.

We use the spaces $\mathcal H^s$ in \eqref{eq-functions-spaces} for this choice of $H_b$. The remainder estimate below requires $2s+n-4>0$. Thus, $s=1$ suffices when $n\geq3$, whereas for $n=2$ we need a fractional Hardy inequality with $s>1$.
    
    \begin{lemma}\label{lem-Hardy3}
        Let $s$ satisfy
        \begin{equation}\label{eq-cond-s3}
            s=1 \quad \text{if $n \geq 3$}, \quad 1<s<\min\{2, 1+\sigma_0\} \quad \text{if $n=2$}.
        \end{equation}
        Then there exists a constant $C>0$, depending only on $b$, $d$, $\beta$ and $s$, such that
        \begin{equation*}
            \| |y|^{-s}\phi\|_{L^2(\mathbb S^{d-1})} \leq C\|\phi\|_{\mathcal H^{s}} \quad \text{for every $\phi \in \mathcal H^s$}.
        \end{equation*}
    \end{lemma}

\begin{proof}
    Since $f'(b) \geq c|y|^{-2}$ for some $c>0$, we have
    \begin{equation*}
        c\| |y|^{-1}\phi\|^2_{L^2} \leq \int_{\mathbb S^{d-1}} f'(b)|\phi|^2 \leq Q_b(\phi)\leq \|\phi\|_{\mathcal H^{1}}^2,
    \end{equation*}
    which proves the assertion for $n \geq 3$.

    Suppose that $n=2$. As in the proof of Lemma~\ref{lem-Hardy}, we first prove a Hardy inequality in Euclidean space and then transfer it to the sphere. To this end, we write $x=(Y, Z) \in \mathbb R^2 \times \mathbb R^{\ell}$, and let $A$ be the Friedrichs extension of
    \begin{equation*}
        -\Delta_Y-\Delta_Z+|Y|^{-2}f'(B(Y/|Y|)) \quad \text{on $\mathbb R^d \setminus \{Y=0\}$}.
    \end{equation*}
    For $\tau=|Y|$ and $\omega=Y/|Y|$, choose an orthonormal eigenbasis $\{\psi_j\}$ of $H_B$ satisfying $H_B\psi_j=\lambda_2(\sigma_j)\psi_j=\sigma_j^2\psi_j$. For $g \in L^2(\mathbb R^d)$, we write
    \begin{equation*}
        g(\tau \omega, Z)=\sum_jh_j(\tau, Z)\psi_j(\omega).
    \end{equation*}
    For smooth compactly supported $h$, the polar coordinates for $\Delta_Y$ and $H_B\psi_j=\sigma_j^2\psi_j$ give
    \begin{equation*}
        A(h\psi_j)=(A_jh)\psi_j \quad \text{for $A_j = -\partial_{\tau\tau}-\tau^{-1}\partial_{\tau}-\Delta_Z+\sigma_j^2\tau^{-2}$}.
    \end{equation*}
    We now claim that there exists a constant $C>0$, independent of $j$, such that
    \begin{equation}\label{eq-claim-Hardy}
        \|\tau^{-s}h\|_{L^2(\tau\,d\tau\,dZ)} \leq C\|A_j^{s/2}h\|_{L^2(\tau\,d\tau\,dZ)} \quad \text{for $h \in D(A_j^{s/2})$}.
    \end{equation}
    To prove this inequality, we set $\widetilde h=\tau^{1/2}h$ and find that
    \begin{equation*}
        \widetilde A_j\widetilde h=\tau^{1/2}A_jh \quad \text{and} \quad \|\widetilde h\|_{L^2(d\tau\,dZ)}=\|h\|_{L^2(\tau\,d\tau\,dZ)},
    \end{equation*}
    where
    \begin{equation*}
        \widetilde A_j=-\partial_{\tau\tau}-\Delta_Z+(\sigma_j^2-1/4)\tau^{-2} \quad \text{on $\mathbb R_+^{\ell+1}=(0, \infty) \times \mathbb R^\ell$}.
    \end{equation*}
     Since $\sigma_j \geq \sigma_0$, positivity and comparison of the heat semigroups give
     \begin{equation*}
         |e^{-t\widetilde A_j}f| \leq e^{-t\widetilde A_j}|f| \leq e^{-t\widetilde A_0}|f| \quad \text{for $t>0$}.
     \end{equation*}
    Moreover, we recall from the spectral theorem that
    \begin{equation*}
        \widetilde A_j^{-s/2}f=\frac{1}{\Gamma(s/2)}\int_0^{\infty}t^{s/2-1}e^{-t\widetilde A_j}f\,dt,
    \end{equation*}
    and so
    \begin{equation*}
        |\widetilde A_j^{-s/2}f| \leq \frac{1}{\Gamma(s/2)}\int_0^{\infty}t^{s/2-1}e^{-t\widetilde A_0}|f|\,dt=\widetilde A_0^{-s/2}|f|.
    \end{equation*}
    On the other hand, it follows from \cite[Theorem~1.8]{BM26} that
    \begin{equation*}
        \|\tau^{-s}\widetilde A_0^{-s/2}f\|_{L^2(d\tau\,dZ)} \leq C\|f\|_{L^2(d\tau\,dZ)} \quad \text{for all $f \in L^2(\mathbb R_+^{\ell+1})$}.
    \end{equation*}
    Here we take $\alpha=2$, $p=2$, $\lambda=\sigma_0^2-1/4$ and $\sigma=\sigma_0+1/2$ in that theorem; its assumptions follow from $\ell+1 \geq 2$, $\sigma_0>0$ and \eqref{eq-cond-s3}. Therefore, we arrive at
    \begin{equation*}
             \|\tau^{-s}\widetilde A_j^{-s/2}f\|_{L^2(d\tau\,dZ)} \leq \|\tau^{-s}\widetilde A_0^{-s/2}|f|\|_{L^2(d\tau\,dZ)}\leq C\|f\|_{L^2(d\tau\,dZ)},
    \end{equation*}
    uniformly in $j$. Taking $f=\widetilde A_j^{s/2}\widetilde h$ and returning to $h$, we obtain
    \begin{equation*}
        \begin{aligned}
            \|\tau^{-s}h\|_{L^2(\tau\,d\tau\,dZ)}&=\|\tau^{-s}\widetilde h\|_{L^2(d\tau\,dZ)}\\
            &\leq C\|\widetilde A_j^{s/2}\widetilde h\|_{L^2(d\tau\,dZ)}=C\|A_j^{s/2} h\|_{L^2(\tau\,d\tau\,dZ)},
        \end{aligned}
    \end{equation*}
    which proves the claim \eqref{eq-claim-Hardy}.

    We next apply Parseval's identity and \eqref{eq-claim-Hardy} to find that for $g \in D(A^{s/2})$,
    \begin{equation*}
        \begin{aligned}
               \||Y|^{-s}g\|^2_{L^2(\mathbb R^d)}&=\sum_j \|\tau^{-s}h_j\|^2_{L^2(\tau\,d\tau\,dZ)} \\
               &\leq 
            C\sum_j \|A_j^{s/2}h_j\|^2_{L^2(\tau\,d\tau\,dZ)}=C\|A^{s/2}g\|^2_{L^2(\mathbb R^d)}.
        \end{aligned}
    \end{equation*}
    Finally, the desired Hardy inequality on $\mathbb S^{d-1}$ follows from the same radial cut-off function and interpolation argument as in Lemma~\ref{lem-Hardy}.
\end{proof}

We next estimate the remainder $\mathcal N (w)$ defined in \eqref{eq-nonlinear-remainder}. As in the one-dimensional case, the Hardy inequality allows us to regard $\mathcal N (w)$ as a bounded linear functional on $\mathcal H^s$.

\begin{lemma}\label{lem-remainder3}
    Let $s$ satisfy \eqref{eq-cond-s3} and set $c_B \coloneqq \min_{\mathbb S^{n-1}}B$.
    Then there exists a constant $C>0$, depending only on $b$, $d$, $\beta$ and $s$, such that if $w \in L^{\infty}(\mathbb S^{d-1})$ satisfies
    \begin{equation*}
        b+w \geq 0 \quad \text{and} \quad  \|w\|_{L^{\infty}(\mathbb S^{d-1})} <\min\{1, c_{B}/2^{\beta+1}\},
    \end{equation*}
    then $\mathcal N (w) \in \mathcal H^{-s}$ and
    \begin{equation*}
        \|\mathcal N (w)\|_{\mathcal H^{-s}} \leq C\|w\|_{L^{\infty}(\mathbb S^{d-1})}^{1+\varepsilon} \quad \text{for $\varepsilon=\frac{1}{2}\min\left\{1, \frac{s+n/2-2}{\beta}\right\}>0$}.
    \end{equation*}
\end{lemma}

\begin{proof}
    We essentially repeat the proof of Lemma~\ref{lem-remainder}. Put $\delta=\|w\|_{L^{\infty}(\mathbb S^{d-1})}$ and $h=(2\delta/c_B)^{1/\beta}<1/2$, and assume $\delta>0$. Then the same argument as in the proof of Lemma~\ref{lem-remainder} gives
    \begin{equation}\label{eq-remainder-pointwise3} 
        |\mathcal N (w)| \leq 
        \begin{cases}
            C\delta|y|^{-2} & \text{if }0<|y| < h,\\
            C\delta^2|y|^{-\beta-2} & \text{if }|y| \geq h,
        \end{cases}
    \end{equation}
    and so
    \begin{equation*}
        \begin{aligned}
            \||y|^s\mathcal N (w)\|_{L^2(\mathbb S^{d-1})}^2 &\leq C\delta^2\int_0^h \tau^{2s+n-5}\,d\tau+C\delta^4\int_h^{1/2}\tau^{2s+n-2\beta-5}\,d\tau+C\delta^4\\
            &\leq C\delta^{2+2\varepsilon}.
        \end{aligned}
    \end{equation*}
    Lemma~\ref{lem-Hardy3} and the duality argument as in Lemma~\ref{lem-remainder} now finish the proof.
\end{proof}

Fix $s$ satisfying \eqref{eq-cond-s3} and $\varepsilon$ as in Lemma~\ref{lem-remainder3}. If $u_r \to b$ locally uniformly, then the proof of Lemma~\ref{lem-equation-H2} gives, for all sufficiently large $T_0$, 
\begin{equation}\label{eq-distribution-v3}
        \mathcal Pv =(\partial_{tt}-m\partial_t-L_b)v=-\mathcal N (v) \quad \text{for $t>T_0$},
\end{equation}
 in the sense of distributions in $t$ with values in $\mathcal H^{-2}$. Indeed, Lemma~\ref{lem-remainder3} gives $\mathcal N (v) \in \mathcal H^{-s} \subset \mathcal H^{-2}$. Applying the same cut-off argument on $\{|y|>\eta\}$, the eigenfunction estimates in the proof of Lemma~\ref{lem-spectrum3} show that the boundary terms are $O(\eta^{\sigma_0+n-2})$, which tend to zero since $\sigma_0+n-2>0$, and the singular integrands are integrable. The same density argument then proves \eqref{eq-distribution-v3}.

\subsection{The fast regime}
    We again use the weighted spaces $X_{\rho}$ and $Y_{\rho}$ from Section~\ref{sec-case2}, with the present $\mathcal H^{-s}$:
    \begin{equation*}
        \|w\|_{X_{\rho}}=\|e^{\rho t}w\|_{L^2(\mathbb R; L^2)} \quad \text{and} \quad \|F\|_{Y_{\rho}}=\|e^{\rho t}F\|_{L^2(\mathbb R; \mathcal H^{-s})}.
    \end{equation*}
    Let $ \Lambda\coloneqq \{ \sigma_j+a-\beta : j \geq 0, \ a=0,1, \ldots\}$. By Lemma~\ref{lem-spectrum3}, every $\nu \in \Lambda$ satisfies $\nu>-2$, and only finitely many such $\nu$ lie below any fixed number.

\begin{lemma}\label{lem-kernel-representation3}
    For every $\rho>0$ with $\rho \notin \Lambda$, the following hold.
    \begin{enumerate}[(i)]
        \item For every $F\in Y_{\rho}$, there exists a unique $w \in X_{\rho}$ satisfying $\mathcal Pw=F$ in the sense of distributions in $t$ with values in $\mathcal H^{-2}$. 

        \item The solution operator $\mathcal S_{\rho}:Y_{\rho} \to X_{\rho}$, defined by $\mathcal S_{\rho}F=w$, is linear and satisfies
        \begin{equation*}
            \|\mathcal S_{\rho}F\|_{X_{\rho}} \leq C_{\rho}\|F\|_{Y_{\rho}} \quad \text{for every $F\in Y_{\rho}$},
        \end{equation*}
        where 
        \begin{equation*}
            C_{\rho} \coloneqq \sup_{\nu \in \Lambda} \frac{(1+\lambda_d(\beta+\nu))^{s/2}}{|\nu-\rho|(m+\nu+\rho)}.
        \end{equation*}

        \item For every sufficiently large integer $M$, there exists $\rho \in [M, M+1]$ such that
        \begin{equation*}
            \mathrm{dist}(\rho, \Lambda) \geq cM^{-(d-1)} \quad \text{and} \quad C_{\rho} \leq C\rho^{s+d-2},
        \end{equation*}
        where $c, C>0$ depend only on $b$, $d$, $\beta$ and $s$.

        \item If $0<\rho_0<\rho_1$, $\rho_0, \rho_1 \notin \Lambda$, and $F \in Y_{\rho_0}\cap Y_{\rho_1}$, then
        \begin{equation*}
            \mathcal S_{\rho_0}F-\mathcal S_{\rho_1}F=\sum_{\substack{\nu \in \Lambda\\ \rho_0<\nu<\rho_1}} e^{-\nu t}\Psi_\nu \quad \text{for some $\Psi_\nu \in E_b^{\beta+\nu}$}.
        \end{equation*}
    \end{enumerate}
\end{lemma}

\begin{proof}
     The proofs of (i), (ii) and (iv) are essentially the same as those of Lemma~\ref{lem-kernel-representation}, with $N-1$ replaced by $\nu \in \Lambda$. We denote the corresponding kernels by $K_{\rho, \nu}$.

    It only remains to prove (iii). We first estimate the number of elements of $\Lambda$ below a given number. Since $D(Q_b) \subset H^1(\mathbb S^{d-1})$ and $Q_b(\phi) \geq \|\nabla_{\theta}\phi\|_{L^2}^2$ for every $\phi \in D(Q_b)$, the min-max principle shows that 
    \begin{equation*}
        \# \{ \text{eigenvalues of $H_b$} \leq \lambda\} \leq \# \{ \text{eigenvalues of $-\Delta_{\theta}$} \leq \lambda\}  \quad \text{for every $\lambda \in \mathbb R$}
    \end{equation*}
    with both counted with multiplicity. By Lemma~\ref{lem-spectrum3}, distinct $\nu \in \Lambda$ with $\nu \leq K$ give distinct eigenvalues $\lambda_d(\beta+\nu) \leq \lambda_d(\beta+K)$ of $H_b$. Since the eigenvalues of $-\Delta_{\theta}$ are $\lambda_d(q)$, $q=0,1,\ldots$, with multiplicity at most $C(q+1)^{d-2}$, we obtain
    \begin{equation*}
        \begin{aligned}
             \#\{\nu \in \Lambda : \nu \leq K\} &\leq  \# \{ \text{eigenvalues of $H_b$} \leq \lambda_d(\beta+K)\}\\
             &\leq C\sum_{0 \leq q \leq \beta+K} (q+1)^{d-2}\\
             &\leq CK^{d-1} \quad \text{for $K \geq 1$}.
        \end{aligned}
    \end{equation*}
    We next use this bound to choose $\rho \in [M, M+1]$ away from $\Lambda$. For every sufficiently large $M$, the set $\Lambda \cap [M-1, M+2]$ contains at most $C_0M^{d-1}$ points. Fix $c \in (0,1)$ such that $2C_0c<1$, and remove the interval of radius $cM^{-(d-1)}$ around each point in $\Lambda \cap [M-1, M+2]$. Since the total length of these intervals is at most $2C_0c<1$, they cannot cover $[M, M+1]$. In particular, we can choose $\rho$ in the remaining set such that
    \begin{equation*}
        \mathrm{dist}(\rho, \Lambda) \geq cM^{-(d-1)}.
    \end{equation*}
    Finally, we estimate $C_{\rho}$ for this choice of $\rho$. By repeating the proof of Lemma~\ref{lem-kernel-representation}, we have
     \begin{equation*}
        \frac{(1+\lambda_d(\beta+\nu))^{s/2}}{|\nu-\rho|(m+\nu+\rho)} \leq C 
        \begin{cases}
            \rho^{s-1}\mathrm{dist}(\rho, \Lambda)^{-1} & \text{if $\nu \leq 2\rho$},\\
             \nu^{s-2} & \text{if $\nu > 2\rho$}.
        \end{cases}
    \end{equation*}
    Taking the supremum over $\nu \in \Lambda$, we conclude that $C_{\rho} \leq C\rho^{s+d-2}$ as desired.
\end{proof}

We next treat the fast regime by using the arguments in Propositions~\ref{prop-alternative} and~\ref{prop-rigidity}. We first note that the estimates in Lemmas~\ref{lem-decomp-F} and~\ref{lem-Caccio} also hold in the present setting. 

For $\rho>0$ with $\rho \notin \Lambda$, the proof of Lemma~\ref{lem-decomp-F} applies to $\mathcal S_{\rho}$ with $N-1$ replaced by $\nu \in \Lambda$. Indeed, there are finitely many low modes, and the high modes satisfy the same $|h|^{1-s}$ bound near zero, which is integrable since $s<2$. Moreover, the proof of Lemma~\ref{lem-Caccio} uses only $\Delta u=f(u)$, $\Delta b=f(b)$, the monotonicity of $f$, and the $\beta$-homogeneity of $b$, so it is valid here as well.

\begin{proposition}\label{prop-fast3}
    If $\|v(t)\|_{L^{\infty}(\mathbb S^{d-1})} \leq Ce^{-a t}$ for some $a>0$, then either (i) or (ii) of Theorem~\ref{main-case3} holds.
\end{proposition}

\begin{proof}
    We first follow the proof of Proposition~\ref{prop-alternative} with Lemmas~\ref{lem-remainder3} and \ref{lem-kernel-representation3}, using the extensions of Lemmas~\ref{lem-decomp-F} and \ref{lem-Caccio} noted above. It implies either
    \begin{equation*}
        v(t)=e^{-\nu t}\Psi_{\nu}+o(e^{-\nu t}) \quad \text{for some $\nu \in \Lambda \cap (0, \infty)$ and nonzero $\Psi_{\nu} \in E_b^{\beta+\nu}$},
    \end{equation*}
    or decay in $L^{\infty}$ at every exponential rate. The first case gives (ii).

    Suppose that the latter holds, and set $D_T=\sup_{t \geq T}\|v(t)\|_{L^{\infty}}$. If $D_T=0$ for some $T$, then (i) follows. Otherwise, take $T$ sufficiently large so that $0<D_T \leq 1$. 

    For a large weight $\rho$ chosen as in Lemma~\ref{lem-kernel-representation3} (iii), we take the cut-off function $\chi$ from the proof of Proposition~\ref{prop-rigidity} and set $w=\chi v$. The same estimates, with the inverse bound $C\rho^{s-1}$ replaced by $C\rho^{s+d-2}$, give
\begin{equation*}
         \|w\|_{X_{\rho}} \leq Ce^{\rho T}\rho^{s+d-1/2}D_T+ C\rho^{s+(3d-5)/2}D_T^{\varepsilon}\|w\|_{X_{\rho}}.
     \end{equation*}
    Thus, if $C \rho^{s+(3d-5)/2}D_T^{\varepsilon} \leq 1/2$, absorption and the first estimate in Lemma~\ref{lem-Caccio} give
    \begin{equation*}
        D_t \leq C\rho^{s+(3d-1)/2}e^{-\rho(t-T)}D_T \quad \text{for $t \geq T+3/\rho$}.
    \end{equation*}

   Fix $0<\kappa<\varepsilon/(s+(3d-5)/2)$. In view of Lemma~\ref{lem-kernel-representation3} (iii), we may choose $\rho_T$ comparable to $D_T^{-\kappa}$, so the absorption condition holds for large $T$. Moreover, as in Proposition~\ref{prop-rigidity}, we choose $A_{\ast}$ sufficiently large and set $T'=T+A_{\ast}(1+\log \rho_T)/\rho_T$ to have
    \begin{equation*}
        D_{T'} \leq \frac{1}{2}D_T \quad \text{and} \quad T'-T \leq CD_T^{\kappa}(1+|\log D_T|).
    \end{equation*}
    The same iteration as in Proposition~\ref{prop-rigidity} finishes the proof.
\end{proof}

\subsection{Base deformations and axis rotations}
We now assume that $B$ is translational and turn to the slow regime, where the error $v=q-b$ decays more slowly than any exponential in $t=-\log r$. By Lemma~\ref{lem-spectrum3}, we have the orthogonal decomposition
\begin{equation*}
    L^2(\mathbb S^{d-1})=K_B \oplus K_b^z \oplus K_b^{\perp}.
\end{equation*}
At the linearized level, these spaces correspond to deformations of the base cone $B$, rotations of the axis, and a remainder, respectively. For a related decomposition of the kernel of the linearized operator on a shrinking cylinder, see Colding--Minicozzi~\cite[(3.43)]{CM15}.

We first use the partial Lyapunov--Schmidt reduction to  construct an analytic family of profiles $b_{\mu}$, and then write
\begin{equation*}
    q=R_{\xi}(b_{\mu}+\eta) \quad \text{or, equivalently,} \quad v=(R_{\xi}b_{\mu}-b)+R_{\xi}\eta,
\end{equation*}
where $\mu$ describes the base deformation and $R_{\xi}$ is a rotation. We choose the parameters $\mu$ and $\xi$ so that the remainder $\eta$ is orthogonal to the base Jacobi fields and the rotation directions. 

To be precise, choose an $L^2$-orthonormal basis $\Phi_1, \ldots, \Phi_N$ of $K_B=\{|y|^{\beta} \psi (\omega) : \psi \in \mathrm{ker}(H_B-\lambda_n(\beta))\}$, where $N=\mathrm{dim} K_B$, and let
\begin{equation*}
    X_B \coloneqq \{|y|^{\beta} \psi (\omega) : \psi \in H^1(\mathbb S^{n-1})\} \quad \text{and} \quad N_B \coloneqq X_B \cap K_B^{\perp}.
\end{equation*}
In particular, $X_B=K_B \oplus N_B$ with orthogonality in $L^2$. 

We recall the partial Lyapunov--Schmidt reduction and establish the additional estimates in (iii) below.

\begin{lemma}\label{lem-profiles3}
    There is an analytic map $Y : U \to N_B$, defined on a neighborhood $U$ of $0$ in $K_B$, with the following properties.
    \begin{enumerate}[(i)]
        \item We have $Y(0)=DY(0)=0$, and for every $\phi \in U$, 
        \begin{equation*}
            \langle \mathcal M(b+\phi+Y(\phi)), \psi\rangle_{L^2}=0 \quad \text{for every $\psi \in N_B$}.
        \end{equation*}

        \item For $\Phi_\mu=\sum_{i=1}^N\mu_i\Phi_i$, set
        \begin{equation*}
            b_{\mu}=b+\Phi_{\mu}+Y(\Phi_{\mu}) \quad \text{and} \quad G(\mu)=\mathcal F(b_{\mu})-\mathcal F(b).
        \end{equation*}
        The reduced energy $G$ is analytic near $0$ and satisfies
        \begin{equation*}
            \langle \mathcal M(b_{\mu}), \Phi_i\rangle_{L^2}=-\frac{1}{2}\partial_iG(\mu) \quad \text{for $i=1, \ldots, N$},
        \end{equation*}
        with $G(0)=DG(0)=D^2G(0)=0$.

        \item For all sufficiently small $|\mu|$, we have $b_{\mu} \geq 0$ and 
    \begin{equation}\label{eq-LS3}
        \|\mathcal M(b_{\mu})\|_{L^{\infty}} \leq C|\nabla G(\mu)| \quad \text{and} \quad \left\|{b_{\mu}}/{b}-1 \right\|_{L^{\infty}(\{b>0\})} \leq C|\mu|,
    \end{equation}
    where $C$ is independent of $\mu$.
    \end{enumerate}
\end{lemma}

\begin{proof}
    The map $Y$, the orthogonality in (i), and the gradient identity in (ii) follow from \cite[Proposition~8.7]{CT26}. The identities $G(0)=DG(0)=D^2G(0)=0$ follow from $b$ being stationary, $DY(0)=0$, and $K_B \subset \mathrm{ker}L_b$.

    As explained in \cite[Remark~8.8]{CT26}, we obtain $b_{\mu}$ by applying the Lyapunov--Schmidt reduction to $B$ on $\mathbb S^{n-1}$ and extending the profiles $B_{\mu}$. Thus, $b_{\mu}=|y|^{\beta}B_{\mu}(\omega)$ with $\|B_{\mu}-B\|_{L^{\infty}} \leq C|\mu|$. Since $\min B>0$, this implies $b_{\mu} \geq 0$ for sufficiently small $|\mu|$ and the relative bound in \eqref{eq-LS3}.

    Moreover, the cylindrical form of $b_{\mu}$ gives $\mathcal M (b_{\mu})=|y|^{\beta-2}h_{\mu}(\omega)$. Applying (i) with $\psi=|y|^{\beta}\zeta(\omega)$, where $\zeta \in H^1(\mathbb S^{n-1})$ is orthogonal to $\mathrm{ker}(H_B-\lambda_n(\beta))$, we obtain $\langle h_{\mu}, \zeta\rangle_{L^2(\mathbb S^{n-1})}=0$, i.e., $h_{\mu} \in \mathrm{ker}(H_B-\lambda_n(\beta))$. Then for $\Phi_i=|y|^{\beta}\psi_i(\omega)$, we observe that
    \begin{equation*}
        -\frac{1}{2}\partial_iG(\mu)=\langle \mathcal M(b_{\mu}), \Phi_i\rangle_{L^2}=c\langle h_{\mu}, \psi_i \rangle_{L^2(\mathbb S^{n-1})}
    \end{equation*}
    for a constant $c>0$ independent of $\mu$. Since $\{\psi_i\}$ is a basis of $\mathrm{ker}(H_B-\lambda_n(\beta))$ and $h_{\mu} \in \mathrm{ker}(H_B-\lambda_n(\beta))$, we conclude that
    \begin{equation*}
        \|\mathcal M(b_{\mu})\|_{L^{\infty}} \leq C\|h_{\mu}\|_{L^2(\mathbb S^{n-1})} \leq C|\nabla G(\mu)|,
    \end{equation*}
    which finishes the proof.
\end{proof}

We now define the rotations $R_\xi$ in $q=R_\xi(b_\mu+\eta)$. For $1\leq i\leq n$ and $1\leq h\leq\ell$, let
\[
    X_{ih}=z_h\partial_{y_i}-y_i\partial_{z_h}
\]
be the infinitesimal rotation in the $(y_i,z_h)$-plane.
Since $b(y,z)=B(y)$, we have $X_{ih}b=z_h\partial_{y_i}B$ and so the functions $X_{ih}b$ form a basis of $K_b^z$ by Lemma~\ref{lem-spectrum3}.

Enumerate these generators as $X_1,\ldots,X_{n\ell}$.
Choose a smooth family of rotations $R_\xi$, defined for $\xi\in\mathbb R^{n\ell}$ near zero and acting on functions by pullback, such that $R_0=I$ and
\[
    \left.\partial_{\xi_j}(R_\xi w)\right|_{\xi=0}=X_jw
\]
for every smooth function $w$.

To choose $\mu$ and $\xi$, we require $\eta$ to be orthogonal to $\Phi_1,\ldots,\Phi_N$, as in \cite[equation~(2.11)]{CH24}, and also to the rotation directions $X_1b_\mu,\ldots,X_{n\ell}b_\mu$.
The next lemma shows that these conditions uniquely determine small $\mu$ and $\xi$.

\begin{lemma}\label{lem-modulation3}
For all sufficiently large $t$, $q(t)$ admits a unique decomposition with small parameters $\mu(t)$, $\xi(t)$ and remainder $\eta(t)$ satisfying
\begin{equation}\label{eq-modulation3}
    q=R_\xi(b_\mu+\eta),\qquad
    \langle\eta,\Phi_i\rangle_{L^2}=0,\qquad
    \langle\eta,X_jb_\mu\rangle_{L^2}=0.
\end{equation}
The parameters are $C^2$ in $t$, tend to zero together with their first two
derivatives, and satisfy
\[
    |\mu(t)|+|\xi(t)|\leq C\|v(t)\|_{L^2}.
\]
Moreover, with $\Pi$ the $L^2$-orthogonal projection onto $K_b^\perp$,
\begin{equation}\label{eq-modulation-projection3}
    \|\eta-\Pi\eta\|_{L^2}\leq C|\mu|\|\eta\|_{L^2},
    \qquad \|\eta\|_{L^2}\leq2\|\Pi\eta\|_{L^2}.
\end{equation}
\end{lemma}

\begin{proof}
    Let $U$ be a neighborhood of $(0, 0)$ in $\mathbb R^N \times \mathbb R^{n\ell}$ on which $b_{\mu}$ and $R_{\xi}$ are defined. Setting $\eta=R_\xi^{-1}q-b_\mu$, define $\mathfrak F: L^2(\mathbb S^{d-1}) \times U \to \mathbb R^N \times \mathbb R^{n\ell}$ by
\begin{equation*}
    \mathfrak F(q, \mu, \xi) \coloneqq ((\langle\eta,\Phi_i\rangle_{L^2})_{i=1}^N,   (\langle\eta,X_jb_\mu\rangle_{L^2})_{j=1}^{n\ell}).
\end{equation*}
We apply the implicit function theorem to $\mathfrak F(q, \mu, \xi)=0$ at $(b, 0,0)$ to determine $(\mu, \xi)$ as a $C^2$ function of $q$ near $b$ in $L^2$.

Indeed, since rotations preserve surface measure, we first observe that
    \begin{equation*}
    \begin{aligned}
        \langle \eta,\Phi_i\rangle_{L^2}
            &=\langle q,R_\xi\Phi_i\rangle_{L^2}
               -\langle b_\mu,\Phi_i\rangle_{L^2},\\
        \langle \eta,X_jb_\mu\rangle_{L^2}
            &=\langle q,R_\xi X_jb_\mu\rangle_{L^2}
               -\langle b_\mu,X_jb_\mu\rangle_{L^2}.
    \end{aligned}
\end{equation*}
Among the second derivatives of $\mathfrak F$, the most singular terms arise when we differentiate $R_\xi X_jb_\mu$ twice with respect to $\xi$. These terms involve $D_y^3b_\mu=O(|y|^{\beta-3})$, which is square integrable since $2(\beta-3)+n>0$. The analytic dependence of the base profiles and the continuity of rotations give continuity of these derivatives in $L^2$.

Moreover, we have $\mathfrak F(b, 0,0)=0$ and 
\begin{equation*}
    D_{(\mu,\xi)}\mathfrak F(b,0,0)
    =\begin{pmatrix}
        -I_N & 0\\
        0 & -H_0
    \end{pmatrix}
    \quad \text{for} \quad
    (H_0)_{jh}=\langle X_hb,X_jb\rangle_{L^2}.
\end{equation*}
The off-diagonal blocks vanish since $\Phi_i$ is even and $X_jb$ is odd under $z \mapsto -z$, and $H_0$ is positive definite since the functions $X_jb$ are linearly independent. Therefore, the implicit function theorem gives a unique small pair $(\mu, \xi)$ as a $C^2$ function of $q$, with $|\mu|+|\xi| \leq C\|q-b\|_{L^2}$.  Composing this $C^2$ map with $q(t)$ and using \eqref{eq-C2-convergence}, we obtain the desired $C^2$ regularity in $t$ and the convergence of $\mu(t)$, $\xi(t)$ and their first two derivatives. It also follows that $\eta=R_\xi^{-1}q-b_\mu$ satisfies $\|\eta\|_{C^2([t-1,t+1]\times\mathbb S^{d-1})}\to0$ as $t\to\infty$.

Finally, since $\eta\perp K_B$ by \eqref{eq-modulation3}, the kernel decomposition in Lemma~\ref{lem-spectrum3} gives $\eta-\Pi\eta\in K_b^z$. Since the functions $X_jb$ form a basis of $K_b^z$, it suffices to bound the inner products $\langle\eta-\Pi\eta,X_jb\rangle_{L^2}$.
By the second orthogonality condition in \eqref{eq-modulation3},
\[
    |\langle\eta - \Pi \eta,X_jb\rangle_{L^2}|= |\langle\eta,X_jb\rangle_{L^2}|
       =|\langle\eta,X_j(b-b_\mu)\rangle_{L^2}|
       \leq C|\mu|\|\eta\|_{L^2}.
\]
This proves the first inequality in \eqref{eq-modulation-projection3}, and the
second follows from the triangle inequality together with $C|\mu(t)|\leq 1/2$
for sufficiently large $t$.
\end{proof}

For small $|\mu|$, we define
\begin{equation*}
    V_{\mu}=f'(b_{\mu})-f'(b) \quad \text{and} \quad \mathcal N_{\mu}(\eta)=f(b_{\mu})+f'(b_{\mu})\eta-f(b_{\mu}+\eta).
\end{equation*}
Here $\mathcal N_\mu$ is the nonlinear remainder in
\eqref{eq-nonlinear-remainder} with $b$ replaced by $b_\mu$.
Expanding the nonlinear term in $\mathcal M(b_\mu+\eta)$ using
$\mathcal N_\mu$ gives
\begin{equation}\label{eq-anothor-form}
    \mathcal M(b_{\mu}+\eta)=\mathcal M(b_{\mu})-L_b\eta-V_{\mu}\eta+\mathcal N_{\mu}(\eta).
\end{equation}
As in \eqref{eq-distribution-v3}, this identity is understood in the sense
of distributions in $t$ with values in $\mathcal H^{-2}$.
We next estimate $V_\mu\eta$ and $\mathcal N_\mu(\eta)$ in $\mathcal H^{-s}$
and bound their pairings with the base and rotation directions.

\begin{lemma}\label{lem-basic-estimate}
    Let $s$ satisfy \eqref{eq-cond-s3}, and let $\varepsilon$ be as in
    Lemma~\ref{lem-remainder3}.
    Suppose that $|\mu|$ and $\|\eta\|_{L^{\infty}}$ are sufficiently small
    and that $b_{\mu}+\eta \geq 0$. Then
    \begin{align*}
        \textup{(i)}\quad &\|V_{\mu}\eta\|_{\mathcal H^{-s}}\leq C|\mu|\|\eta\|_{L^{\infty}},
        &&|\langle V_{\mu}\eta, \Phi_i\rangle|+|\langle V_{\mu}\eta, X_jb_{\mu}\rangle| \leq C|\mu|\|\eta\|_{L^2}, \\
        \textup{(ii)}\quad &\|\mathcal N_{\mu}(\eta)\|_{\mathcal H^{-s}}\leq C\|\eta\|_{L^{\infty}}^{1+\varepsilon},
        &&|\langle \mathcal N_{\mu}(\eta), \Phi_i\rangle|+|\langle \mathcal N_{\mu}(\eta), X_jb_{\mu}\rangle| \leq C\|\eta\|_{L^{\infty}}^{2-1/\beta}, \\
        \textup{(iii)}\quad &\|L_b(X_j(b_{\mu}-b))\|_{L^2} \leq C|\mu|.
    \end{align*}
\end{lemma}

\begin{proof}
We first prove (i).
From $f'(b_\mu)=f'(b)(b_\mu/b)^{\gamma-2}$ and $|f'(b)|\leq C|y|^{-2}$,
the mean value theorem and \eqref{eq-LS3} give
\[
    |V_\mu|\leq C|f'(b)|\,|b_\mu/b-1|\leq C|\mu|\,|y|^{-2}
    \qquad\text{for small }|\mu|.
\]
Since $2s+n-4>0$, we have $|y|^{s-2}\in L^2$ and hence
$\|\,|y|^s V_\mu\eta\|_{L^2}\leq C|\mu|\|\eta\|_{L^\infty}$.
Pairing $|y|^s V_\mu\eta$ with $|y|^{-s}\phi$ for $\phi\in\mathcal H^s$
and applying Lemma~\ref{lem-Hardy3} yields the $\mathcal H^{-s}$ bound by duality.
The bounds on $\langle V_\mu\eta,\Phi_i\rangle$ and $\langle V_\mu\eta,X_jb_\mu\rangle$
follow from the Cauchy--Schwarz inequality together with
$|\Phi_i|\leq C|y|^\beta$, $|X_jb_\mu|\leq C|y|^{\beta-1}$, and
$|y|^{\beta-2},|y|^{\beta-3}\in L^2$.

We next prove (ii).
By \eqref{eq-LS3}, the proof of Lemma~\ref{lem-remainder3} applies with $b$ replaced by $b_\mu$, yielding the $\mathcal H^{-s}$ bound uniformly for small $|\mu|$. To estimate the pairings, we set $r=|y|$ and  $\delta=\|\eta\|_{L^{\infty}}$. By \eqref{eq-LS3}, we have $b_{\mu} \geq (c_B/2)r^{\beta}$ for small $|\mu|$, and so we take $h=(4\delta/c_B)^{1/\beta}$ so that $b_{\mu} \geq 2\delta$ for $r \geq h$. Therefore, we may use the two bounds for $\mathcal N_{\mu}(\eta)$ in \eqref{eq-remainder-pointwise3} with $b_{\mu}$ in place of $b$. Since $r^{n-1}\leq r$ near the axis, the bounds on $\Phi_i$ and $X_jb_{\mu}$ in (i) imply
\begin{equation*}
    \begin{aligned}
    |\langle\mathcal N_\mu(\eta),\Phi_i\rangle|
    &\leq C\delta h^{\beta}+C\delta^2(1+|\log h|) \leq C\delta^2(1+|\log\delta|),\\
    |\langle\mathcal N_\mu(\eta),X_jb_\mu\rangle|
    &\leq C\delta h^{\beta-1}+C\delta^2h^{-1} \leq  C\delta^{2-1/\beta}.
    \end{aligned}
\end{equation*}
For $0<\delta<1$, the inequality $1+|\log\delta|\leq C\delta^{-1/\beta}$
implies the stated bound for the $\Phi_i$ pairing, which completes the proof
of (ii).

For (iii), Lemma~\ref{lem-spectrum3} gives $X_jb\in K_b^z\subset\ker L_b$,
so $L_b(X_jb)=0$. Since $X_j$ commutes with $\Delta_\theta$, differentiating
$\mathcal M(b_\mu)$ gives
\[
    L_b(X_j(b_\mu-b))=-X_j\mathcal M(b_\mu)-V_\mu X_jb_\mu
    \quad\text{for }y\ne0.
\]
By the proof of Lemma~\ref{lem-profiles3}, we have
$\mathcal M(b_\mu)=|y|^{\beta-2}h_\mu(\omega)$ with
$h_\mu\in\ker(H_B-\lambda_n(\beta))$.
Since this eigenspace is finite dimensional, the $L^2$ estimate from the
same proof implies
\[
    \|h_\mu\|_{C^1(\mathbb{S}^{n-1})}\leq C\|h_\mu\|_{L^2(\mathbb{S}^{n-1})}
    \leq C|\nabla G(\mu)|\leq C|\mu|^2.
\]
Differentiating $\mathcal M(b_\mu)$ and using the $C^1$ bound on $h_\mu$
together with the bounds on $V_\mu$ and $X_jb_\mu$, we bound
$-X_j\mathcal M(b_\mu)-V_\mu X_jb_\mu$ by
$C|\mu|\,|y|^{\beta-3}$, which is square integrable since $2\beta+n-6>0$.

It remains to verify that $X_j(b_\mu-b)\in D(H_b)$. By the proof of
Lemma~\ref{lem-profiles3}, $\mu\mapsto B_\mu$ is analytic with values in
$C^2$, so $\|B_\mu-B\|_{C^2}\leq C|\mu|$. Hence, $|\nabla_\theta^kX_j(b_\mu-b)|\leq C|\mu|\,|y|^{\beta-1-k}$ for $k=0,1$.
The cut-off argument in the proof of Lemma~\ref{lem-spectrum3} then implies
$X_j(b_\mu-b)\in D(Q_b)$, with $\beta-1$ in place of $\sigma_j$.
The identity for $L_b(X_j(b_\mu-b))$ extends by density to all test
functions in $D(Q_b)$. Since its right-hand side belongs to $L^2$, we have
$X_j(b_\mu-b)\in D(H_b)$, and the pointwise bound above yields (iii).
\end{proof}

\subsection{Estimates via the reduced gradient}
We rewrite \eqref{eq-q} in terms of $R_\xi^{-1}q=b_\mu+\eta$ and take its $L^2$ inner product with $\Phi_i$ and with $X_jb_\mu$. Since $\eta$ is orthogonal to these functions by \eqref{eq-modulation3}, this gives second-order equations in $t$ for $\mu$ and $\xi$.  In the slow regime, we will integrate the equation for $\mu$ from $t$ to infinity to estimate how closely $\mu$ follows the gradient flow of $G/(2m)$. The error $\mu'+(2m)^{-1}\nabla G(\mu)$ involves $\eta$, $\mu'$ and $\xi'$, so we first bound these quantities in terms of $|\nabla G(\mu)|$, up to exponentially decaying terms.

To do this, we measure $\eta$, $\mu'$ and $\xi'$ on unit time intervals.
We choose $T$ sufficiently large so that Lemmas~\ref{lem-modulation3}
and~\ref{lem-basic-estimate} apply for all $t\geq T$,
and set $I_j=[T+j,T+j+1]$ for $j\geq0$.
We define
\[
\begin{aligned}
    S_j={}&\|\eta\|_{L^\infty(I_j\times\mathbb S^{d-1})}
       +\|\eta\|_{H^1(I_j\times\mathbb S^{d-1})}
       +\|\mu'\|_{L^\infty(I_j)}+\|\xi'\|_{L^\infty(I_j)},\\
    g_j={}&\sup_{I_j}|\nabla G(\mu)|,\qquad
    M_j=\sup_{I_j}|\mu|.
\end{aligned}
\]
The convergence in the proof of Lemma~\ref{lem-modulation3} gives $S_j\to0$
as $j\to\infty$. For each sufficiently small $\varepsilon_0>0$, we increase
$T=T(\varepsilon_0)$ if necessary so that $S_j\le \varepsilon_0$ for all $j\ge 0$ and 
$|\xi(t)|+\|\eta(t)\|_{L^2}\leq\varepsilon_0$ for all $t\geq T$.
The constants in the estimates of this subsection are independent of
$\varepsilon_0$ and $T$.

We now rewrite \eqref{eq-q} in terms of
$\widetilde q=R^{-1}q=b_\mu+\eta$, where $R=R_{\xi(t)}$.
Differentiating $q=R\widetilde q$ in $t$ gives
\[
    R^{-1}q_t=\widetilde q_t+(R^{-1}R')\widetilde q
       =\widetilde q_t+\mathcal A\widetilde q,
\]
where
\[
    \mathcal A=R^{-1}R'=\sum_h\mathcal A_h(\xi)\xi_h',
    \qquad \mathcal A_h(\xi)=R_\xi^{-1}\partial_{\xi_h}R_\xi.
\]
Each $\mathcal A_h(\xi)$ is an infinitesimal rotation with
$\mathcal A_h(\xi)=X_h+O(|\xi|)$ as vector fields on $\mathbb S^{d-1}$.
Since $R_\xi$ preserves the $L^2$ inner product, differentiating in $\xi_h$
gives
\[
    \langle\mathcal A_h(\xi)\phi,\psi\rangle_{L^2}
       =-\langle\phi,\mathcal A_h(\xi)\psi\rangle_{L^2}
    \quad \text{for $\phi,\psi\in C^\infty(\mathbb S^{d-1})$}.
\]
Differentiating $q_t=R(\widetilde q_t+\mathcal A\widetilde q)$ in $t$ and
using the rotation invariance of $\mathcal M$, we obtain from \eqref{eq-q}
\begin{equation}\label{eq-tilde-q}
    \widetilde q_{tt}-m\widetilde q_t+\mathcal M(\widetilde q)
       =-2\mathcal A\widetilde q_t-(\mathcal A'-m\mathcal A)\widetilde q
         -\mathcal A^2\widetilde q.
\end{equation}
We write $b_i=\partial_{\mu_i}b_\mu$ and $b_{ih}=\partial_{\mu_i\mu_h}b_\mu$, and use the summation convention for repeated indices of $\mu$ and $\xi$. Taking the $L^2$ inner product of \eqref{eq-tilde-q} with
$\Phi_a$ $(1\leq a\leq N)$ and with $X_ab_\mu$ $(1\leq a\leq n\ell)$, we
obtain the equations for $\mu$ and $\xi$ with the following error bounds.

\begin{lemma}\label{lem-cyl-accelarations}
With $T$ chosen as above, for every $j\geq0$ we have
\begin{equation}\label{eq-acceleration-refined3}
    \|\mu''-m\mu'-\tfrac12\nabla G(\mu)\|_{L^2(I_j)}
       +\|\xi''-m\xi'\|_{L^2(I_j)}
       \leq C(M_jS_j+S_j^{2-1/\beta}).
\end{equation}
In particular, after increasing $T$ if necessary, we have 
\begin{equation}\label{eq-acceleration-small3}
    \|\mu''-m\mu'-\tfrac12\nabla G(\mu)\|_{L^2(I_j)}
       +\|\xi''-m\xi'\|_{L^2(I_j)}
       \leq C\varepsilon_0S_j.
\end{equation}
\end{lemma}

\begin{proof}
Since $\widetilde q=b_\mu+\eta$ and
$\mathcal A=\mathcal A_h(\xi)\xi_h'$, we have
\[
    \widetilde q_t=b_i\mu_i'+\eta_t,\qquad
    \widetilde q_{tt}=b_i\mu_i''+b_{ih}\mu_i'\mu_h'+\eta_{tt},
\]
\[
    \mathcal A'-m\mathcal A=\mathcal A_h(\xi)(\xi_h''-m\xi_h')
       +(\partial_{\xi_k}\mathcal A_h)(\xi)\xi_k'\xi_h'.
\]
We substitute these identities and the expansion \eqref{eq-anothor-form} into
\eqref{eq-tilde-q}, and collect the terms containing
$\mu_i''-m\mu_i'$, $\xi_h''-m\xi_h'$ and $\eta_{tt}-m\eta_t$ on the
left-hand side. This yields
\begin{equation}\label{eq-coordinate}
\begin{aligned}
    b_i(\mu_i''-m\mu_i')+(\mathcal A_h(\xi) \widetilde q)(\xi_h''-m\xi_h')
       &+\eta_{tt}-m\eta_t\\
       &=-\mathcal M(b_\mu)+L_b\eta+V_\mu\eta-\mathcal N_\mu(\eta)
         -\mathcal T,
\end{aligned}
\end{equation}
where
\begin{equation}\label{eq-T}
     \mathcal T=b_{ih}\mu_i'\mu_h'+2\mathcal A(b_i\mu_i'+\eta_t)
       +\big((\partial_{\xi_k}\mathcal A_h)(\xi)\xi_k'\xi_h'
             +\mathcal A^2\big)\widetilde q.
\end{equation}

By the regularity obtained in the proof of Lemma~\ref{lem-modulation3} and the
bounds in Lemma~\ref{lem-basic-estimate}, each term in
\eqref{eq-coordinate} is locally integrable in $t$ with values in
$\mathcal H^{-2}$. Hence, the distributional identity \eqref{eq-coordinate} holds
in $\mathcal H^{-2}$ for almost every $t$. By Lemma~\ref{lem-spectrum3},
$\Phi_a$ and $X_ab$ lie in $K_b\subset D(H_b)$, and by the proof of
Lemma~\ref{lem-basic-estimate}, $X_a(b_\mu-b)\in D(H_b)$. Thus,
$\Phi_a$ and $X_ab_\mu$ belong to $\mathcal H^2=D(H_b)$, and we may test
\eqref{eq-coordinate} against them for almost every $t$.

We first test \eqref{eq-coordinate} against $\Phi_a$.
Since $\Phi_a$ does not depend on $t$, differentiating
$\langle\eta,\Phi_a\rangle=0$ gives $\langle\eta_{tt}-m\eta_t,\Phi_a\rangle=0$.
Since $L_b\Phi_a=0$, we also have
$\langle L_b\eta,\Phi_a\rangle=\langle\eta,L_b\Phi_a\rangle=0$.
By the construction of $b_\mu$ in Lemma~\ref{lem-profiles3},
\[
    \langle b_i,\Phi_a\rangle=\delta_{ia},\qquad
    -\langle\mathcal M(b_\mu),\Phi_a\rangle=\tfrac12\partial_aG(\mu).
\]
Hence, moving the gradient term to the left-hand side, we obtain
\[
\begin{aligned}
    \mu_a''-m\mu_a'-\tfrac12\partial_aG(\mu)
       &+\langle\mathcal A_h(\xi)\widetilde q,\Phi_a\rangle(\xi_h''-m\xi_h')\\
       &=\langle V_\mu\eta,\Phi_a\rangle
         -\langle\mathcal N_\mu(\eta),\Phi_a\rangle
         -\langle\mathcal T,\Phi_a\rangle.
\end{aligned}
\]
The pairings on the right-hand side also appear in the equation obtained by testing \eqref{eq-coordinate} against $X_ab_\mu$, so we estimate them later for both test functions together. On the left-hand side, the coefficient of
$\xi_h''-m\xi_h'$ is $\langle\mathcal A_h(\xi)b_\mu,\Phi_a\rangle
+\langle\mathcal A_h(\xi)\eta,\Phi_a\rangle$. Since
$\mathcal A_h(\xi)=X_h+O(|\xi|)$ and $\langle X_hb_\mu,\Phi_a\rangle=0$
by parity in $z$, the first term is $O(|\xi|)$. By skew-symmetry of $\mathcal{A}_h(\xi)$, the
second term equals $-\langle\eta,\mathcal A_h(\xi)\Phi_a\rangle$ and is
therefore $O(\|\eta\|_{L^2})$. Since we chose $T$ so that
$|\xi|+\|\eta\|_{L^2}\leq\varepsilon_0$ for $t\geq T$, we obtain
$|\langle\mathcal A_h(\xi)\widetilde q,\Phi_a\rangle|\leq C\varepsilon_0$.

We next test \eqref{eq-coordinate} against $X_ab_\mu$.
By parity in $z$, both $\langle b_i, X_ab_\mu\rangle$ and $\langle\mathcal M(b_\mu), X_ab_\mu\rangle$ are zero. The time derivatives of the orthogonality condition $\langle\eta,X_ab_\mu\rangle=0$ give
\[
    \langle\eta_{tt}-m\eta_t,X_ab_\mu\rangle
       =-\langle\eta,X_ab_i\rangle(\mu_i''-m\mu_i')
         -2\langle\eta_t,X_ab_i\rangle\mu_i'
         -\langle\eta,X_ab_{ih}\rangle\mu_i'\mu_h'.
\]
Hence, we obtain
\[
\begin{aligned}
    \langle\mathcal A_h(\xi)\widetilde q,X_ab_\mu\rangle(\xi_h''-m\xi_h')
       &-\langle\eta,X_ab_i\rangle(\mu_i''-m\mu_i')\\
       &=\langle L_b\eta,X_ab_\mu\rangle+\langle V_\mu\eta,X_ab_\mu\rangle
         -\langle\mathcal N_\mu(\eta),X_ab_\mu\rangle
         -\langle\mathcal T,X_ab_\mu\rangle\\
       &\quad+2\langle\eta_t,X_ab_i\rangle\mu_i'
         +\langle\eta,X_ab_{ih}\rangle\mu_i'\mu_h'.
\end{aligned}
\]
Since $L_b(X_ab)=0$, duality gives
\[
    |\langle L_b\eta,X_ab_\mu\rangle|
       =|\langle\eta,L_b(X_a(b_\mu-b))\rangle|
       \leq C|\mu|\,\|\eta\|_{L^2},
    \]
    where the inequality follows from Lemma~\ref{lem-basic-estimate}.
    Since $\|\eta(t)\|_{L^2}\le CS_j$ for $t\in I_j$, this gives $\|\langle L_b\eta, X_ab_\mu\rangle\|_{L^2(I_j)} \le CM_jS_j$. The coefficients of $\xi_h''-m\xi_h'$ are $\langle\mathcal A_h(\xi)\widetilde q,X_ab_\mu\rangle$, which converge to the positive definite matrix $H_0=(\langle X_hb,X_ab\rangle)_{ah}$ in Lemma~\ref{lem-modulation3}. In particular, the coefficient matrix has a uniformly bounded inverse for large $T$. Moreover, the coefficient $\langle \eta, X_ab_i\rangle$ of $\mu_i''-m\mu_i'$ is $O(\|\eta\|_{L^2})$.

We next estimate the remaining terms in the two equations. For $\phi = \Phi_a$ or $\phi = X_ab_\mu$, Lemma~\ref{lem-basic-estimate} gives
\begin{equation*}
    \|\langle V_\mu \eta, \phi\rangle\|_{L^2(I_j)} \leq CM_jS_j \quad \text{and} \quad \|\langle \mathcal{N}_\mu(\eta), \phi \rangle\|_{L^2(I_j)} \leq CS_j^{2-1/\beta}.
\end{equation*}
To estimate $\mathcal T$, let $H^{-1}$ denote the dual of the usual $H^1$ space. For any fixed infinitesimal rotation $X$, skew-symmetry gives
\begin{equation*}
    |\langle Xw,\psi\rangle|
    =|\langle w,X\psi\rangle|
    \leq C\|w\|_{L^2}\|\psi\|_{H^1}
    \quad \text{for $w\in L^2$ and $\psi\in H^1$}.
\end{equation*}
Recalling that $\mathcal A=\mathcal A_h(\xi)\xi_h'$, we obtain
\begin{equation*}
        \|\mathcal A\eta_t\|_{H^{-1}}
        \leq C|\xi'|\|\eta_t\|_{L^2} \quad \text{and} \quad 
        \|\mathcal A^2\widetilde q\|_{H^{-1}}
        \leq C|\xi'|\|\mathcal A\widetilde q\|_{L^2}
        \leq C|\xi'|^2\|\widetilde q\|_{H^1}.
\end{equation*}
Using the uniform $H^1$ bound on $\widetilde q$ and the uniform
$C^2$ bounds on $b_\mu$, $b_i$ and $b_{ih}$ from the proof of
Lemma~\ref{lem-profiles3}, we obtain from \eqref{eq-T} that
\begin{equation*}
    \|\mathcal T(t)\|_{H^{-1}}
    \leq C\big(|\mu'|^2+|\xi'|^2+|\xi'|\|\eta_t\|_{L^2}\big).
\end{equation*}
Hence, by the definition of $S_j$, we have
\begin{equation}\label{eq-est-T}
    \|\mathcal T\|_{L^2(I_j;H^{-1})} \leq CS_j^2.
\end{equation}
Since $\|\phi\|_{H^1}\leq C$, the same bound holds for
$\|\langle\mathcal T,\phi\rangle\|_{L^2(I_j)}$.

It remains to bound the terms involving $\eta_t\mu_i'$
and $\eta\mu_i'\mu_h'$. Since $X_ab_i$ and $X_ab_{ih}$ are uniformly bounded in $L^2$,
\[
    |\langle\eta_t,X_ab_i\rangle\mu_i'|\leq C|\mu'|\,\|\eta_t\|_{L^2},
    \qquad
    |\langle\eta,X_ab_{ih}\rangle\mu_i'\mu_h'|
       \leq C|\mu'|^2\|\eta\|_{L^2}.
\]
Taking $\mu'$ in $L^\infty(I_j)$ and $\eta_t,\eta$ in $L^2(I_j;L^2)$,
we bound both terms in $L^2(I_j)$ by $CS_j^2$.

Taking the $L^2(I_j)$ norms in the two tested equations and using
$S_j^2\leq S_j^{2-1/\beta}$, we obtain
\[
\begin{aligned}
    \|\mu''-m\mu'-\tfrac12\nabla G(\mu)\|_{L^2(I_j)}
       &\leq C\varepsilon_0\|\xi''-m\xi'\|_{L^2(I_j)}
               +C(M_jS_j+S_j^{2-1/\beta}),\\
    \|\xi''-m\xi'\|_{L^2(I_j)}
       &\leq CS_j\|\mu''-m\mu'\|_{L^2(I_j)}
               +C(M_jS_j+S_j^{2-1/\beta}).
\end{aligned}
\]
In the second inequality, we bound $\|\mu''-m\mu'\|_{L^2(I_j)}$ by
$\|\mu''-m\mu'-\tfrac12\nabla G(\mu)\|_{L^2(I_j)}+\tfrac12 g_j$.
Since $DG(0)=D^2G(0)=0$, we have $g_j\leq CM_j^2$. The additional term
is therefore bounded by $CM_j^2S_j\leq CM_jS_j$.
Adding the inequalities and absorbing the terms with coefficients
$C\varepsilon_0$ and $CS_j$ gives \eqref{eq-acceleration-refined3}.
Finally, we increase $T$ so that $M_j+S_j^{1-1/\beta}\leq\varepsilon_0$
for all $j\geq0$. Then \eqref{eq-acceleration-refined3} implies
\eqref{eq-acceleration-small3}.
\end{proof}

We next estimate $\eta$ in $L^2$ by using the equation on the complement of $K_b$.
\begin{lemma}\label{lem-cyl-complement}
    For $T$ sufficiently large depending on $\varepsilon_0$, there exist $C, c>0$, independent of $T$ and $\varepsilon_0$, such that
    \begin{equation*}
        \|\eta\|_{L^2(I_j \times \mathbb S^{d-1})} \leq Ce^{-cj}+C\sum_{k \geq 0}e^{-c|j-k|}(g_k+\varepsilon_0S_k) \quad \text{for every $j \geq 2$.}
    \end{equation*}
\end{lemma}

\begin{proof}
    By Lemma~\ref{lem-modulation3}, we have $\|\eta\|_{L^2} \leq 2\|\Pi\eta\|_{L^2}$ for $t \geq T$, so it suffices to estimate $\Pi \eta$.
    
    \medskip

    (\emph{Step 1. Equation for $\Pi \eta$}) We first write \eqref{eq-coordinate} as
     \begin{equation*}
        \mathcal P\eta=-\mathcal M(b_{\mu})+V_{\mu}\eta-\mathcal N_{\mu}(\eta)-\mathcal T-b_i(\mu_i''-m\mu_i')-(\mathcal A_h\widetilde q)(\xi_h''-m\xi_h').
    \end{equation*}
    To apply $\Pi$ to this equation, we observe the following:
    \begin{itemize}
        \item Since $K_b=\mathrm{ker}L_b$, $\Pi$ commutes with $L_b$ and is independent of $t$. In particular, we have $\mathcal P(\Pi \eta)=\Pi (\mathcal P \eta)$.

        \item Recalling from Lemma~\ref{lem-profiles3} that $b_i=\Phi_i+DY(\Phi_{\mu})[\Phi_i]$, we have
    \begin{equation*}
        b_i(\mu_i''-m\mu_i')
        % &=\sum_i(\mu_i''-m\mu_i')\Phi_i+DY(\Phi_{\mu})\left[\sum_i(\mu_i''-m\mu_i')\Phi_i \right]\\
        =\underbrace{\Phi_{\mu''-m\mu'}}_{\in K_B \subset K_b}+DY(\Phi_{\mu})[\Phi_{\mu''-m\mu'}].
    \end{equation*}

    \item We note that $\mathcal A_h\widetilde q=\mathcal A_hb+\mathcal A_h(b_{\mu}-b)+\mathcal A_h\eta$ and $\Pi (\mathcal A_hb)=0$. Here we used that $\mathcal A_h(\xi)b$ is a rotational Jacobi field at $b$.
    \end{itemize}
   We combine these identities to obtain 
   \begin{equation*}
    \begin{aligned}
        \mathcal P(\Pi \eta)=\Pi (\mathcal P \eta)=F\coloneqq\Pi\Big[-\mathcal M(b_{\mu})&+V_{\mu}\eta-\mathcal N_{\mu}(\eta)-DY(\Phi_{\mu})[\Phi_{\mu''-m\mu'}]\\
        &\qquad-(\mathcal A_h(b_{\mu}-b)+\mathcal A_h\eta)(\xi_h''-m\xi_h')-\mathcal T\Big].
    \end{aligned}
   \end{equation*}

    (\emph{Step 2. Estimate for $F$}) We next claim that
   \begin{equation}\label{eq-claim-F}
       \|F\|_{L^2(I_j; \mathcal H^{-s})} \leq Cg_j+C\varepsilon_0S_j \quad \text{for $j \geq 0$}.
   \end{equation}
   Indeed, we apply Lemma~\ref{lem-profiles3} to find
   \begin{equation*}
       \|\mathcal M(b_{\mu})\|_{\mathcal H^{-s}} \leq \|\mathcal M(b_{\mu})\|_{L^2} \leq C\|\mathcal M(b_{\mu})\|_{L^{\infty}} \leq C|\nabla G(\mu)|
   \end{equation*}
   and so $\|\mathcal M(b_{\mu})\|_{L^2(I_j; \mathcal H^{-s})} \leq Cg_j$.
    Similarly, Lemma~\ref{lem-basic-estimate} gives
    \begin{equation*}
        \|V_{\mu}\eta\|_{L^2(I_j; \mathcal H^{-s})} \leq CM_jS_j \quad \text{and} \quad \|\mathcal N_{\mu}(\eta(t))\|_{L^2(I_j; \mathcal H^{-s})} \leq CS_j^{1+\varepsilon}.
    \end{equation*}
    Since $Y$ is analytic and $DY(0)=0$, we have
    \begin{equation*}
        \|DY(\Phi_{\mu})[\Phi_{\mu''-m\mu'}]\|_{L^2} \leq C\|\Phi_{\mu}\|_{L^2}\|\Phi_{\mu''-m\mu'}\|_{L^2} \leq C|\mu||\mu''-m\mu'|,
    \end{equation*}
    and so Lemma~\ref{lem-cyl-accelarations} implies
    \begin{equation*}
        \|DY(\Phi_{\mu})[\Phi_{\mu''-m\mu'}]\|_{L^2(I_j; \mathcal H^{-s})} \leq CM_j(\varepsilon_0S_j+g_j).
    \end{equation*}
    Since $s \geq 1$, we have $\mathcal H^s \hookrightarrow H^1$ and so $H^{-1} \hookrightarrow \mathcal H^{-s}$. Thus, the rotation estimate in the proof of Lemma~\ref{lem-cyl-accelarations} gives
    \begin{equation}\label{eq-rotation}
        \|Xw\|_{\mathcal H^{-s}} \leq C\|Xw\|_{H^{-1}} \leq C\|w\|_{L^2}.
    \end{equation}
    In particular, applying \eqref{eq-rotation} with $X=\mathcal A_h$ and using $\|b_{\mu}-b\|_{L^2}\leq C|\mu|$ by \eqref{eq-LS3}, we have
    \begin{equation*}
        \|\mathcal A_h(b_{\mu}-b)\|_{\mathcal H^{-s}}+\|\mathcal A_h\eta\|_{\mathcal H^{-s}} \leq C\|b_{\mu}-b\|_{L^2}+C\|\eta\|_{L^2} \leq C|\mu|+C\|\eta\|_{L^{\infty}}.
    \end{equation*}
    Since $\xi_h''-m\xi_h'$ depends only on the time variable $t$, Lemma~\ref{lem-cyl-accelarations} yields that
    \begin{equation*}
        \|(\mathcal A_h(b_{\mu}-b)+\mathcal A_h\eta)(\xi_h''-m\xi_h')\|_{L^2(I_j; \mathcal H^{-s})} \leq C\varepsilon_0S_j(M_j+S_j).
    \end{equation*}
    The bound \eqref{eq-est-T} on $\mathcal T$ implies $\|\mathcal T\|_{L^2(I_j;\mathcal H^{-s})} \leq C\|\mathcal T\|_{L^2(I_j; H^{-1})} \leq CS_j^2$. We now combine all these estimates to conclude that
    \begin{equation*}
        \|F\|_{L^2(I_j;\mathcal H^{-s})}  \leq C[g_j+M_jS_j+S_j^{1+\varepsilon}+M_j(\varepsilon_0S_j+g_j)+\varepsilon_0S_j(M_j+S_j)+S_j^2].
    \end{equation*}
    Taking $T$ sufficiently large so that $M_j+S_j+S_j^{\varepsilon} \leq \varepsilon_0$ for all $j \geq 0$, we finish the proof of \eqref{eq-claim-F}.

    \medskip

    (\emph{Step 3. Kernel representation of $\Pi \eta$}) As in the proof of Proposition~\ref{prop-alternative}, take a cut-off function $\chi \in C^{\infty}(\mathbb R)$ such that $0 \leq \chi \leq 1$, $\chi=0$ on $(-\infty, T]$ and $\chi=1$ on $[T+1, \infty)$. For $w \coloneqq \chi \Pi\eta$, we have
    \begin{equation*}
        \mathcal Pw=F_{\mathrm c}+\chi F \quad \text{for $F_{\mathrm c}=2\chi'\Pi \eta_t+(\chi''-m\chi')\Pi\eta$.}
    \end{equation*}
    In particular, $F_{\mathrm c}$ is supported in $I_0$ and $\|F_{\mathrm c}\|_{L^2(I_0 \times \mathbb S^{d-1})} \leq CS_0$.

    In view of Lemma~\ref{lem-spectrum3}, let $w_{\nu}(t, \cdot)$ be the orthogonal projection of $w(t, \cdot)$ onto the $H_b$-eigenspace $E_b^{\beta+\nu}$, where $\nu=\sigma_j+a-\beta \in \Lambda$. Since $w=\chi\Pi\eta$ is orthogonal to $E_b^{\beta}=K_b$, we have
    \begin{equation*}
        w(t, \cdot)=\sum_{\nu \in \Lambda \setminus \{0\}}w_{\nu}(t, \cdot) \quad \text{in $L^2(\mathbb S^{d-1})$}.
    \end{equation*}
    On each $E_b^{\beta+\nu}$, we have $\mathcal P=(\partial_t+\nu)(\partial_t-m-\nu)$ and so $\mathcal Pw_{\nu}=(\mathcal Pw)_{\nu}$. As in the proof of Lemma~\ref{lem-kernel-representation3}, we define the kernel
    \begin{equation*}
        K_{0, \nu}(t) \coloneqq -\frac{1}{m+2\nu}
        \begin{cases}
            e^{-\nu t}\mathbf{1}_{\{t \geq 0\}}+e^{(m+\nu)t}\mathbf{1}_{\{t < 0\}} & \text{if $\nu>0$},\\
            (e^{(m+\nu)t}-e^{-\nu t})\mathbf{1}_{\{t < 0\}} & \text{if $\nu<0$}.
        \end{cases}
    \end{equation*}
    Then $K_{0, \nu} \ast (\mathcal Pw)_{\nu}$ solves the same equation as $w_{\nu}$, which implies 
    \begin{equation}\label{eq-uniqueness-nu}
        w_{\nu}(t)-(K_{0, \nu} \ast (\mathcal Pw)_{\nu})(t)=A_{\nu}e^{-\nu t}+B_{\nu}e^{(m+\nu)t} \quad \text{for some $A_{\nu}, B_{\nu} \in E_b^{\beta+\nu}$.}
    \end{equation}
    To show that $A_{\nu}=B_{\nu}=0$, we estimate both terms on the left-hand side of \eqref{eq-uniqueness-nu} in $L^2$ on unit time intervals.
    
    Indeed, since $w=\chi \Pi\eta$ and $\sup_jS_j <\infty$, $w_{\nu}$ has uniformly bounded $L^2$ norms on unit time intervals.
    On the other hand, the spectral definition of $\mathcal H^{-s}$ shows that $\|F_{\nu}(t)\|_{L^2}^2 \leq C_{\nu}\|F(t)\|_{\mathcal H^{-s}}^2$, and so we use \eqref{eq-claim-F} to find that
    \begin{equation*}
        \|F_{\nu}\|_{L^2(I_j \times \mathbb S^{d-1})} \leq C_{\nu}\|F\|_{L^2(I_j; \mathcal H^{-s})} \leq C_{\nu}(g_j+\varepsilon_0S_j).
    \end{equation*}
    Since $\mathcal Pw=\chi F+F_{\mathrm c}$ and $\|F_{\mathrm c}\|_{L^2(I_0 \times \mathbb S^{d-1})} \leq CS_0$, we use Minkowski's inequality to obtain
    \begin{equation*}
            \sup_{|I|=1}\|K_{0,\nu}*(\mathcal Pw)_{\nu}\|_{L^2(I; L^2)} \leq \|K_{0,\nu}\|_{L^1(\mathbb R)}\cdot \sup_{|I|=1}\|(\mathcal Pw)_{\nu}\|_{L^2(I; L^2)}<\infty.
    \end{equation*}
    In particular, the difference $w_{\nu}-K_{0, \nu} \ast (\mathcal Pw)_{\nu}$ has uniformly bounded $L^2$ norms on unit time intervals. Therefore, by taking $t \to \pm \infty$ in \eqref{eq-uniqueness-nu}, we conclude that $A_{\nu}=B_{\nu}=0$, i.e., $w_{\nu}=K_{0, \nu} \ast (\mathcal Pw)_{\nu}$.

    \medskip

    \emph{(Step 4. The $L^2$ estimate for $\eta$)} We now sum the representations obtained in Step 3 to finish the proof. As in the proof of Lemma~\ref{lem-decomp-F}, we use the orthogonality of the modes and Minkowski's inequality, and then the spectral definition of $\mathcal H^{-s}$, to obtain
    \begin{equation*}
            \|w(t)\|_{L^2} \leq \int_{\mathbb R} \sup_{\nu \in \Lambda \setminus \{0\}}\Big((1+\lambda_d(\beta+\nu))^{s/2}|K_{0, \nu}(t-\tau)|\Big)\|(\mathcal Pw)(\tau)\|_{\mathcal H^{-s}}\,d\tau.
    \end{equation*}
    For $\nu \geq 1$ and $h \neq 0$, the kernel formula gives 
    \begin{equation*}
        (1+\lambda_d(\beta+\nu))^{s/2}|K_{0, \nu}(h)| \leq C\nu^s \cdot \frac{e^{-\nu|h|}}{\nu} \leq C|h|^{1-s}e^{-|h|/2}.
    \end{equation*}
    Since only finitely many $\nu \in \Lambda \setminus \{0\}$ satisfy $\nu<1$ by Lemma~\ref{lem-spectrum3} and each corresponding kernel decays exponentially, there exists a constant $c>0$ such that
    \begin{equation*}
        \sup_{\nu \in \Lambda \setminus \{0\}}(1+\lambda_d(\beta+\nu))^{s/2}|K_{0, \nu}(h)| \leq C(1+|h|^{1-s})e^{-c|h|}.
    \end{equation*}
    Substituting this bound into the integral and setting $\widetilde K(h)=(1+|h|^{1-s})e^{-c|h|}$, we obtain
    \begin{equation*}
             \|w(t)\|_{L^2} \leq C \sum_{k \geq 0}\int_{I_k} \widetilde K(t-\tau)\|(\mathcal Pw)(\tau)\|_{\mathcal H^{-s}}\,d\tau.
    \end{equation*}
    
    Fix $j \geq 2$. For $|j-k| \leq 1$, Young's inequality for convolutions gives
    \begin{equation*}
        \left\|\int_{I_k} \widetilde K(t-\tau)\|(\mathcal Pw)(\tau)\|_{\mathcal H^{-s}}\,d\tau\right\|_{L^2_t(I_j)}\leq \|\widetilde K\|_{L^1(\mathbb R)}\|\mathcal P w\|_{L^2(I_k; \mathcal H^{-s})},
    \end{equation*} 
    where $\|\widetilde K\|_{L^1(\mathbb R)} <\infty$ since $s<2$. On the other hand, for $|j-k| \geq 2$, we have
    \begin{equation*}
        \int_{I_k}\widetilde K(t-\tau)\|(\mathcal Pw)(\tau)\|_{\mathcal H^{-s}}\,d\tau \leq Ce^{-c|j-k|}\|\mathcal P w\|_{L^2(I_k; \mathcal H^{-s})} \quad \text{for $t \in I_j$}.
    \end{equation*}
    Thus, we conclude that
    \begin{equation*}
        \|w\|_{L^2(I_j \times \mathbb S^{d-1})} \leq C\sum_{k \geq 0} e^{-c|j-k|}\|\mathcal Pw\|_{L^2(I_k; \mathcal H^{-s})} \leq Ce^{-cj}+C\sum_{k \geq 0} e^{-c|j-k|}(g_k+\varepsilon_0S_k),
    \end{equation*}
    where we used the estimates for $F_{\mathrm c}$ and $F$ from Steps 2 and 3. Since $w=\Pi\eta$ on $I_j$ and $\|\eta\|_{L^2} \leq 2\|\Pi\eta\|_{L^2}$, this finishes the proof. 
\end{proof}

We next derive local $L^{\infty}$ and $H^1$ estimates for $\eta$ in terms of the local $L^2$ norms estimated in Lemma~\ref{lem-cyl-complement}. We essentially follow the proof of Lemma~\ref{lem-Caccio}, but here we need to consider a moving profile $P$ instead of the fixed cone $b$. 

\begin{lemma}\label{lem-cyl-complement2}
    For $T$ sufficiently large depending on $\varepsilon_0$, there exists $C>0$, independent of $T$ and $\varepsilon_0$, such that
    \begin{equation*}
        \begin{aligned}
             &\|\eta\|_{L^{\infty}(I_j \times \mathbb S^{d-1})}+ \|\eta\|_{H^1(I_j \times \mathbb S^{d-1})}  \\
             &\qquad \leq C\sum_{|k-j| \leq 2}(\|\eta\|_{L^2(I_k\times \mathbb S^{d-1})}+g_k+\varepsilon_0S_k) \quad \text{for every $j \geq 2$.}
        \end{aligned}
    \end{equation*}
\end{lemma}

\begin{proof}
    For $t=-\log r$ and $R=R_{\xi(t)}$, let
    \begin{equation*}
        P(r\theta) \coloneqq r^{\beta}(Rb_{\mu(t)})(\theta) \quad \text{and} \quad W(r\theta)\coloneqq r^{\beta}(R\eta)(\theta)=u-P.
    \end{equation*}
    Since
    \begin{equation*}
        \Delta W=f(u)-f(P)-F_P \quad \text{and} \quad F_P\coloneqq\Delta P-f(P),
    \end{equation*}
    we first estimate $F_P$. By the polar coordinate formula for $\Delta$ and $\mathcal M(Rb_\mu)=R\mathcal M(b_\mu)$, we have
    \begin{equation*}
    r^{2-\beta}R^{-1}F_P(r\,\cdot)=\mathcal M(b_\mu)+R^{-1}(\partial_{tt}-m\partial_t)(Rb_\mu).
    \end{equation*}
    Computing the time derivatives as in \eqref{eq-tilde-q} and \eqref{eq-coordinate}, we obtain
    \begin{equation*}
    \begin{aligned}
        r^{2-\beta}R^{-1}F_P(r\,\cdot)
        &=\mathcal M(b_\mu)+b_i(\mu_i''-m\mu_i')+(\mathcal A_h b_\mu)(\xi_h''-m\xi_h')\\
        &\quad+b_{ih}\mu_i'\mu_h'+2(\mathcal A b_i)\mu_i'+\bigl((\partial_{\xi_k}\mathcal A_h)(\xi)\xi_k'\xi_h'+\mathcal A^2\bigr)b_\mu.
    \end{aligned}
\end{equation*}
    We next estimate each term on the right-hand side. It follows from Lemma~\ref{lem-profiles3} that $\|\mathcal M(b_\mu)\|_{L^\infty}\leq C|\nabla G(\mu)|$, and from the proof of Lemma~\ref{lem-cyl-accelarations} that $\|b_i\|_{L^{\infty}}+\|\mathcal A_h b_\mu\|_{L^{\infty}} \leq C$. Moreover, the uniform $C^2$ bounds on $b_\mu$, $b_i$ and $b_{ih}$ imply that the last three terms are bounded in $L^\infty$ by $C(|\mu'|^2+|\xi'|^2)$, so their $L^2(I_k;L^\infty)$ norms are at most $CS_k^2$. Therefore, combining these estimates with \eqref{eq-acceleration-small3} and using that $R$ preserves the $L^{\infty}$ norm, we arrive at
\begin{equation}\label{eq-estimate-F-P}
     \|r^{2-\beta}F_P(r\,\cdot)\|_{L^2(I_k;L^\infty)}\leq C(g_k+\varepsilon_0S_k).
\end{equation}

We now fix $j \geq 2$, set $r_j=e^{-(T+j)}$, and write
\begin{equation*}
    W_j(x)=r_j^{-\beta}W(r_jx) \quad \text{and} \quad F_j(x)=r_j^{2-\beta}F_P(r_jx).
\end{equation*}
Since $t=T+j-\log|x|$ in the rescaled variables, the time interval $I_j$ corresponds to the annulus $A_0=\{e^{-1} <|x|<1\}$, and the five intervals $I_k$ with $|k-j| \leq 2$ correspond to the annulus $A_1=\{e^{-3} <|x|<e^2\}$.

Since $\Delta W_j(x)=r_j^{2-\beta}(f(u(r_jx))-f(P(r_jx)))-F_j(x)$ and $W(f(u)-f(P)) \geq 0$, Kato's inequality gives
\begin{equation*}
    \Delta |W_j| \geq \mathrm{sgn}(W_j) \Delta W_j \geq -|F_j| \quad \text{in $A_1$}.
\end{equation*}
Let $h$ solve 
\begin{equation*}
    \left\{
    \begin{aligned}
        -\Delta h(x)&=\|F_j(|x|, \cdot)\|_{L^{\infty}} &&\text{in $A_1$},\\
        h&=0  &&\text{on $\partial A_1$}.
    \end{aligned}
    \right.
\end{equation*}
Then it is immediate to check that $h$ is radial and nonnegative, and $|W_j|-h$ is subharmonic. Moreover, by integrating the radial equation $-(\rho^{d-1}h')'=\rho^{d-1}\|F_j(\rho, \cdot)\|_{L^{\infty}}$, we obtain
\begin{equation*}
    \|h\|_{L^{\infty}(A_1)} \leq C\left(\int_{e^{-3}}^{e^2}\|F_j(\rho, \cdot)\|_{L^{\infty}}^2\,d\rho \right)^{1/2}.
\end{equation*}
Therefore, the mean value inequality for $|W_j|-h$ allows us to obtain
\begin{equation}\label{eq-estimate-W-j1}
    \|W_j\|_{L^{\infty}(A_0)} \leq C\|W_j\|_{L^2(A_1)}+\|h\|_{L^{\infty}(A_1)} \leq C\|W_j\|_{L^2(A_1)}+C\left(\int_{e^{-3}}^{e^2}\|F_j(\rho, \cdot)\|_{L^{\infty}}^2\,d\rho \right)^{1/2}.
\end{equation}
For the $H^1$ estimate, we test against $\chi^2W_j$ as in the proof of Lemma~\ref{lem-Caccio}, where $\chi \in C_c^{\infty}(A_1)$ satisfies $0 \leq \chi \leq 1$ and $\chi=1$ on $A_0$. The additional term satisfies
\begin{equation*}
    \int_{A_1}\chi^2|F_jW_j| \leq C\|W_j\|_{L^2(A_1)} \left(\int_{e^{-3}}^{e^2}\|F_j(\rho, \cdot)\|_{L^{\infty}}^2\,d\rho \right)^{1/2}.
\end{equation*}
By applying Young's inequality, the Caccioppoli estimate implies
\begin{equation}\label{eq-estimate-W-j2}
    \|W_j\|_{H^1(A_0)} \leq C\|W_j\|_{L^2(A_1)}+C\left(\int_{e^{-3}}^{e^2}\|F_j(\rho, \cdot)\|_{L^{\infty}}^2\,d\rho \right)^{1/2}.
\end{equation}

We finally return to $\eta$. In fact, we have 
\begin{equation*}
    \eta=R^{-1}(\rho^{-\beta}W_j), \quad \nabla_\theta\eta=\rho^{-\beta}R^{-1}(\nabla_\theta W_j), \quad \eta_t=\beta\eta-\mathcal A\eta-\rho^{1-\beta}R^{-1}\partial_{\rho}W_j,
\end{equation*}
which implies
\begin{equation*}
    \|\eta\|_{L^{q}(I_j \times \mathbb S^{d-1})} \simeq \|W_j\|_{L^{q}(A_0)} \quad \text{and} \quad \|\eta\|_{H^1(I_j \times \mathbb S^{d-1})} \leq C\|W_j\|_{H^1(A_0)},
\end{equation*}
where $q=2$ or $q=\infty$. Changing variables on $A_1$ over the intervals $I_k$ with $|k-j| \leq 2$ and combining the estimates from \eqref{eq-estimate-F-P}, \eqref{eq-estimate-W-j1} and \eqref{eq-estimate-W-j2}, we obtain the desired estimate.
\end{proof}

We now combine the estimates for $\eta$, $\mu'$ and $\xi'$ to control $S_j$ in terms of $|\nabla G(\mu(t))|$ at any given time $t \in I_j$.

\begin{lemma}\label{lem-cyl-combined}
    For $T$ sufficiently large, there exist $\kappa, C>0$, independent of $T$, such that for every $j \geq 0$ and $t \in I_j$, we have
    \begin{equation*}
        \overline{S}_j \coloneqq \sup_{i \geq 0}e^{-\kappa|i-j|}S_i \leq C|\nabla G(\mu(t))|+Ce^{-\kappa j}.
    \end{equation*}
\end{lemma}

\begin{proof}
    We first estimate $\mu'$ and $\xi'$. We integrate $(e^{-mt}\mu')'$ and $(e^{-mt}\xi')'$ from $t$ to infinity to find
    \begin{equation*}
        \begin{aligned}
             \mu'(t)&=-\int_{t}^{\infty}e^{-m(\tau-t)}(\mu''-m\mu')(\tau)\,d\tau,\\
             \xi'(t)&=-\int_{t}^{\infty}e^{-m(\tau-t)}(\xi''-m\xi')(\tau)\,d\tau.
        \end{aligned}
    \end{equation*}
    For $t \in I_j$, we split the integrals over $I_k \cap [t,\infty)$ for $k \geq j$. By using the Cauchy--Schwarz inequality on each interval and applying Lemma~\ref{lem-cyl-accelarations}, we obtain
    \begin{equation*}
        \|\mu'\|_{L^{\infty}(I_j)}+\|\xi'\|_{L^{\infty}(I_j)} \leq C\sum_{k \geq j}e^{-m(k-j)}(g_k+\varepsilon_0S_k).
    \end{equation*}
    We next estimate the two terms involving $\eta$ in $S_j$. An application of Lemmas~\ref{lem-cyl-complement} and~\ref{lem-cyl-complement2} yields that 
    \begin{equation*}
        \begin{aligned}
                    \|\eta\|_{L^{\infty}(I_j \times \mathbb S^{d-1})}+\|\eta\|_{H^1(I_j \times \mathbb S^{d-1})} &\leq C\sum_{|h-j| \leq 2}(\|\eta\|_{L^{2}(I_h \times \mathbb S^{d-1})}+g_h+\varepsilon_0S_h)\\
        &\leq Ce^{-cj}+C\sum_{k \geq 0}e^{-c|j-k|}(g_k+\varepsilon_0S_k).
        \end{aligned}
    \end{equation*}
    Therefore, we arrive at
    \begin{equation}\label{eq-est-S-j}
        S_j \leq Ce^{-cj}+C\sum_{k \geq 0}e^{-c|j-k|}(g_k+\varepsilon_0S_k).
    \end{equation}

    We now fix $0<\kappa<\min\{c, m\}/4$ and $j \geq 0$. 
    Using \eqref{eq-est-S-j} with $i$ in place of $j$ and multiplying by $e^{-\kappa|i-j|}$, we have
    \begin{equation*}
        e^{-\kappa|i-j|}S_i \leq Ce^{-ci}e^{-\kappa|i-j|}+Ce^{-\kappa|i-j|}\sum_{k \geq 0}e^{-c|i-k|}(g_k+\varepsilon_0S_k).
    \end{equation*}
    It follows from the definition of $\overline S_j$ that
    \begin{equation*}
        e^{-\kappa|i-j|}\sum_{k \geq 0}e^{-c|i-k|}S_k \leq \overline S_j \sum_{k \geq 0} e^{-c|i-k|}e^{-\kappa(|i-j|-|k-j|)} \leq \overline S_j \sum_{k \geq 0}e^{-(c-\kappa)|i-k|} \leq C_{\kappa} \overline S_j.
    \end{equation*}
    By employing a similar argument for the other terms and taking the supremum over $i$, we obtain
    \begin{equation}\label{eq-est-S-j2}
        \overline S_j \leq Ce^{-\kappa j}+C_{\kappa}\sup_{k \geq 0}e^{-\kappa|k-j|}g_k+C_{\kappa}\varepsilon_0\overline S_j.
    \end{equation}

    Finally, fix $t \in I_j$. Since $\mu(\tau) \to 0$ and $D^2G(0)=0$, we have $\|D^2G(\mu(\tau))\| \leq \varepsilon_0$ for all $\tau \geq T$ once $T$ is large enough. Integrating $(\nabla G(\mu))'=D^2G(\mu)\mu'$ between $t \in I_j$ and $\tau \in I_k$, and using $\|\mu'\|_{L^{\infty}(I_h)} \leq S_h$ on each interval give
    \begin{equation*}
        |\nabla G(\mu(\tau))| \leq |\nabla G(\mu(t))|+\varepsilon_0\sum_{h=\min\{j, k\}}^{\max\{j, k\}}S_h.
    \end{equation*}
    Since $e^{-\kappa|k-j|}S_h \leq e^{-\kappa|k-h|}\overline S_j$ for $h$ between $j$ and $k$, we obtain
    \begin{equation*}
        e^{-\kappa|k-j|}g_k \leq |\nabla G(\mu(t))|+\varepsilon_0\overline S_j\sum_{h=\min\{j, k\}}^{\max\{j, k\}}e^{-\kappa|k-h|}\leq |\nabla G(\mu(t))|+\frac{\varepsilon_0}{1-e^{-\kappa}}\overline S_j.
    \end{equation*}
    Substituting this inequality in \eqref{eq-est-S-j2} and choosing $\varepsilon_0$ small enough, we finish the proof.
\end{proof}

\subsection{The slow regime} 
We first use rotation invariance to obtain a quadratic estimate for $\xi'$, which will allow us to recover the leading term of $v$ from the base parameter $\mu$.

\begin{lemma}\label{lem-cyl-axis-velocity}
    For every infinitesimal rotation $X$, we have $\langle q_t, Xq\rangle_{L^2}=0$. Moreover, for $T$ sufficiently large, we have
    \begin{equation*}
        |\xi'| \leq C(\|\eta\|_{L^2}|\mu'|+\|\eta_t\|_{L^2}\|\eta\|_{H^1})
    \end{equation*}
    and
    \begin{equation*}
        \int_{I_j}|\xi'|\,dt \leq CS_j^2 \quad \text{for every $j \geq 0$}.
    \end{equation*}
\end{lemma}

\begin{proof}
    Since $\mathcal F$ is invariant under rotations, its first variation in the direction $Xq$ vanishes, i.e.,
    \begin{equation*}
        0=D\mathcal F(q)[Xq]=-2\langle \mathcal M(q), Xq \rangle_{L^2}.
    \end{equation*}
    By applying the same argument to $\int|q_t|^2$, we have $\langle q_t, Xq_t \rangle_{L^2}=0$. Differentiating in $t$ and using \eqref{eq-q}, we find
    \begin{equation*}
        \frac{d}{dt}\langle q_t, Xq \rangle_{L^2}=\langle q_{tt}, Xq \rangle_{L^2}+\langle q_t, Xq_t \rangle_{L^2}=m\langle q_t, Xq \rangle_{L^2}.
    \end{equation*}
    Thus, $e^{-mt}\langle q_t, Xq \rangle_{L^2}$ is constant. Since $m>0$ and $\langle q_t, Xq \rangle_{L^2}$ is bounded, this constant must be zero.

    Fix $t$ and choose $X=RX_jR^{-1}$ at that time. Recalling that $\widetilde q=R^{-1}q=b_{\mu}+\eta$ and $R'=R\mathcal A$, we obtain
    \begin{equation*}
        0=\langle q_t, Xq \rangle_{L^2}=\langle R^{-1}q_t, R^{-1}Xq \rangle_{L^2}=\langle b_i\mu_i'+\eta_t+\mathcal A\widetilde q, X_j \widetilde q \rangle_{L^2}
    \end{equation*}
    and so
    \begin{equation*}
        \langle \mathcal A\widetilde q, X_j \widetilde q \rangle_{L^2}=-\mu_i'\langle b_i, X_j b_{\mu} \rangle_{L^2}-\mu_i'\langle b_i, X_j \eta \rangle_{L^2}-\langle \eta_t, X_j b_{\mu} \rangle_{L^2}-\langle \eta_t, X_j \eta \rangle_{L^2}.
    \end{equation*}
    Then we observe the following.
    \begin{itemize}
        \item By symmetry in $z$, we have $\langle b_i, X_j b_{\mu} \rangle_{L^2}=0$.

        \item Differentiating the orthogonality condition in \eqref{eq-modulation3} gives 
        \begin{equation*}
            0=\langle \eta_t, X_j b_{\mu} \rangle_{L^2}+\mu_i'\langle \eta, X_j b_i \rangle_{L^2}=\langle \eta_t, X_j b_{\mu} \rangle_{L^2}-\mu_i'\langle b_i, X_j\eta  \rangle_{L^2}.
        \end{equation*}
    \end{itemize}
    Thus, we have
    \begin{equation*}
        \sum_h \langle \mathcal A_h(\xi)\widetilde q, X_j \widetilde q \rangle _{L^2}\xi_h'=2\mu_i'\langle \eta, X_jb_i\rangle_{L^2}-\langle \eta_t, X_j\eta\rangle_{L^2}.
    \end{equation*}
    When $t\to \infty$, we have $\xi \to 0$, $\widetilde q\to b$ in $H^1$, and so the matrix on the left-hand side converges to the positive definite matrix $H_0=(\langle X_hb, X_jb\rangle)_{j, h}$ in Lemma~\ref{lem-modulation3}. In particular, the inverse of the coefficient matrix is uniformly bounded for large $t$. The desired estimates follow from $\|X_jb_i\|_{L^2} \leq C$ and $\|X_j\eta\|_{L^2}\leq C\|\eta\|_{H^1}$.
\end{proof}

Since $f'(b)$ is singular, we cannot apply the argument of Section~\ref{sec-case1} directly. However, the reduced energy $G$ in Lemma~\ref{lem-profiles3} is analytic. We use the following finite-dimensional result to determine the decay rate and the limiting direction of $\mu$.

Recall from Section~\ref{sec-prelim} that $g$ is analytic near the origin with $g(0)=Dg(0)=D^2g(0)=0$. By the \L{}ojasiewicz gradient inequality, there are $\theta_L\in(0,1)$ and $c>0$ such that $|\nabla g(y)|\ge c|g(y)|^{\theta_L}$ near zero. We set $\rho_L=\max\{\theta_L,3/4\}$.

\begin{theorem}[{\cite[Theorem 7.1 and Proposition 7.4]{CH24}}]\label{thm-CH24}
Suppose $g\not\equiv0$ near the origin. Let
$y\in C^1([T,\infty);\mathbb{R}^N)$, $T\ge1$, take values in the domain
of $g$. Suppose that there are $c_A,C_A>0$ and $a\in(0,1]$ such that
\begin{equation}\label{cond-A1}
    c_A t^{-1}\leq |y(t)|\leq C_A t^{-a}\quad \text{for }t\geq T,
\end{equation}
and that for every $M\in\mathbb{N}$ there is $C_M>0$ such that
\begin{equation}\label{cond-A2}
    |y'(t)+\nabla g(y(t))|
    \leq C_M(|y(t)|^{\rho_L}|\nabla g(y(t))|+|y(t)|^M)
    \quad \text{for }t\geq T.
\end{equation}
Then the following hold.
\begin{enumerate}[(i)]
    \item The secant $y(t)/|y(t)|$ converges to some $\theta_* \in \mathbb S^{N-1}$.

    \item There exists $(p_\ast,\alpha_0)\in\mathcal Z(g)$ such that
    \begin{equation*}
    \lim_{t\to\infty}\frac{g(y(t))}{|y(t)|^{p_\ast}}=\alpha_0
    \quad \text{and} \quad
    \lim_{t\to\infty}t^{-1}|y(t)|^{2-p_\ast}=\alpha_0p_\ast(p_\ast-2).
    \end{equation*}
    
    \item There is $C>0$ such that
    $|y'+\nabla g(y)|\leq C|y|^{\rho_L}|\nabla g(y)|$
    for all sufficiently large $t$.
\end{enumerate}
\end{theorem}

Proposition~\ref{prop-fast3} deals with the case of exponential decay. For the remaining case, we verify the hypotheses of Theorem~\ref{thm-CH24} for $y=\mu$ and $g=G/(2m)$.

\begin{proposition}\label{prop-slow3}
    Suppose that $\|v(t)\|_{L^{\infty}(\mathbb S^{d-1})}$ does not decay exponentially as $t \to \infty$. Then $G \not\equiv 0$ near zero and, with $y=\mu$ and $g=G/(2m)$, both \eqref{cond-A1} and \eqref{cond-A2} hold for all sufficiently large $t$.   
\end{proposition}

\begin{proof}
    \emph{(Step 1. Bounds for $|\mu|$)} By Lemma~\ref{lem-modulation3} and the convergence estimate at the beginning of this section, we have
    \begin{equation*}
        |\mu(t)| \leq C\|v(t)\|_{L^2} \leq Ct^{-\alpha}.
    \end{equation*}
    Decreasing $\alpha$, if necessary, gives the upper bound in \eqref{cond-A1}.

    For the lower bound, fix $T$ sufficiently large so that Lemma~\ref{lem-cyl-combined} is valid. Since $DG(0)=D^2G(0)=0$ from Lemma~\ref{lem-profiles3}, we have $|\nabla G(\mu)| \leq C|\mu|^2$. For $t \in I_j$, we have $e^{-\kappa j} \leq C_Te^{-\kappa t}$ and so Lemma~\ref{lem-cyl-combined} yields that
    \begin{equation}\label{eq-ode-mu}
        |\mu'(t)| \leq S_j \leq \overline S_j \leq C|\nabla G(\mu(t))|+Ce^{-\kappa j} \leq C|\mu(t)|^2+C_Te^{-\kappa t}.
    \end{equation}
    We compare $|\mu(t)|$ with $h(t)=e^{-\kappa t/2}$. At any sufficiently large time when $|\mu|=h$, we observe that
    \begin{equation*}
        (|\mu|-h)' \geq -|\mu'|+\frac{\kappa}{2}h \geq -Ch^2+\frac{\kappa}{2}h>0.
    \end{equation*}
    In particular, $|\mu|$ cannot cross $h$ from above. On the other hand, if $|\mu| \leq h$ for all sufficiently large $t$, then \eqref{eq-ode-mu} gives $S_j \leq Ce^{-\kappa t}$ for $t \in I_j$. Hence, $\|\eta(t)\|_{L^{\infty}}$ and $|\xi'(t)|$ decay exponentially when $t \to \infty$, and so does $|\xi(t)|$ by integration from $t$ to infinity. Recalling the decomposition $q=R_{\xi}(b_{\mu}+\eta)$, we have $v=R_{\xi}(b_{\mu}-b)+(R_{\xi}b-b)+R_{\xi}\eta$ and so
    \begin{equation*}
        \|v(t)\|_{L^{\infty}} \leq C(|\mu(t)|+|\xi(t)|)+\|\eta(t)\|_{L^{\infty}}.
    \end{equation*}
    This exponential decay contradicts the assumption on $v$.

    It follows from the two observations above that $|\mu(t)| \geq h(t)$ for all sufficiently large $t$. Then \eqref{eq-ode-mu} becomes $|\mu'(t)| \leq C|\mu(t)|^2$ and so $|\mu(t)|^{-1} \leq Ct$, which proves the lower bound. Finally, if $G \equiv 0$ near zero, then \eqref{eq-ode-mu} gives $S_j \leq Ce^{-\kappa j}$, which again contradicts our assumption. 

    \medskip

    \emph{(Step 2. The error in the equation for $\mu$)} 
    Fix $t \in I_j$. As in Lemma~\ref{lem-cyl-combined}, we integrate $(e^{-mt}\mu')'$ from $t$ to infinity to find
    \begin{equation*}
        \begin{aligned}
            \mu'(t)+\frac{1}{2m}\nabla G(\mu(t))&=-\int_{t}^{\infty}e^{-m(\tau-t)}\left(\mu''-m\mu'-\tfrac{1}{2}\nabla G(\mu)\right)(\tau)\,d\tau\\
            &\qquad-\frac{1}{2m}\int_t^{\infty}e^{-m(\tau-t)}D^2G(\mu(\tau))\mu'(\tau)\,d\tau.
        \end{aligned}
    \end{equation*}
    It follows from Lemma~\ref{lem-cyl-accelarations} that
    \begin{equation*}
        \left\|\mu''-m\mu'-\tfrac{1}{2}\nabla G(\mu)\right\|_{L^2(I_k)} \leq C(M_kS_k+S_k^{2-1/\beta}),
    \end{equation*}
    and from Lemma~\ref{lem-profiles3} that
    \begin{equation*}
        \left\|D^2G(\mu)\mu'\right\|_{L^2(I_k)} \leq CM_k\|\mu'\|_{L^2(I_k)} \leq CM_kS_k. 
    \end{equation*}
    By decomposing $[t, \infty)=\cup_k(I_k \cap [t, \infty))$ and applying the Cauchy--Schwarz inequality, we obtain
    \begin{equation*}
        \left|\mu'(t)+\frac{1}{2m}\nabla G(\mu(t)) \right| \leq C\sum_{k \geq j} e^{-m(k-j)}(M_kS_k+S_k^{2-1/\beta}).
    \end{equation*}
    For $k \geq j$, the definition of $\overline S_j$ and integration of $\mu'$ between $t$ and points of $I_k$ give
    \begin{equation*}
        S_k \leq e^{\kappa(k-j)}\overline S_j \quad \text{and} \quad M_k \leq |\mu(t)|+\sum_{i=j}^kS_i \leq |\mu(t)|+Ce^{\kappa(k-j)}\overline S_j.
    \end{equation*}
    Therefore, we arrive at
    \begin{equation*}   
        \begin{aligned}
             \left|\mu'(t)+\frac{1}{2m}\nabla G(\mu(t)) \right| &\leq C(|\mu(t)|\overline S_j+\overline S_j^{2-1/\beta})\\
             &\leq C|\mu(t)|\overline S_j\\
             &\leq C|\mu||\nabla G(\mu)|+Ce^{-\kappa t},
        \end{aligned}
    \end{equation*}
    where we recall that $\kappa<m/4$ from the choice in Lemma~\ref{lem-cyl-combined} and use \eqref{eq-ode-mu}. By Step 1, for every $M \geq 1$, we have $e^{-\kappa t} \leq C_M|\mu(t)|^M$ whenever $t$ is sufficiently large. Since $|\mu| \leq |\mu|^{\rho_L}$ for $|\mu| \leq 1$, this finishes the proof of \eqref{cond-A2} with $y=\mu$ and $g=G/(2m)$.
\end{proof}

We are now ready to prove Theorem~\ref{main-case3}.
\begin{proof}[Proof of Theorem~\ref{main-case3}]
    If $\|v(t)\|_{L^{\infty}}$ decays exponentially, then Proposition~\ref{prop-fast3} gives either (i) or (ii). Otherwise, Proposition~\ref{prop-slow3} allows us to apply Theorem~\ref{thm-CH24} with $y=\mu$ and $g=G/(2m)$. By parts (i) and (ii) of that theorem, there exist $\theta_{\ast} \in \mathbb S^{N-1}$ and $(p_{\ast}, \alpha_0) \in \mathcal Z(G/(2m))$ such that 
    \begin{equation}\label{eq-asymp-mu}
        \frac{\mu(t)}{|\mu(t)|} \to \theta_{\ast} \quad \text{and} \quad |\mu(t)|=[\alpha_0p_{\ast}(p_{\ast}-2)t]^{-1/(p_{\ast}-2)}(1+o(1)).
    \end{equation}
    It remains to transport the first-order expansion of $\mu$ to that of $v$ by showing that $\mu$ dominates the rotation parameter $\xi$. By Theorem~\ref{thm-CH24} (iii) and the convergence $\mu(t) \to 0$, we have for all sufficiently large $t$,
    \begin{equation*}
        \frac{d}{dt}G(\mu(t))=-\frac{1}{2m}|\nabla G(\mu(t))|^2+\left\langle \nabla G(\mu(t)), \mu'+\frac{1}{2m}\nabla G(\mu(t))\right\rangle \leq -\frac{1}{4m}|\nabla G(\mu(t))|^2.
    \end{equation*}
    By integrating this inequality from $\tau$ to $\infty$, we have
    \begin{equation*}
        \int_{\tau}^{\infty}|\nabla G(\mu(s))|^2\,ds \leq 4mG(\mu(\tau)).
    \end{equation*}
    Fix $t \in I_j$. By Lemma~\ref{lem-cyl-axis-velocity} and $\xi(t) \to 0$, we have $|\xi(t)| \leq C\sum_{k \geq j}S_k^2$. We then apply Lemma~\ref{lem-cyl-combined} on each $I_k$ and sum to obtain
    \begin{equation*}
        |\xi(t)| \leq  C\int_{T+j}^{\infty} |\nabla G(\mu(\tau))|^2\,d\tau+Ce^{-2\kappa j} \leq CG(\mu(T+j))+Ce^{-2\kappa j}.
    \end{equation*}
    By Theorem~\ref{thm-CH24} (ii) with $g=G/(2m)$ and $y=\mu$, we have
    \begin{equation*}
        \frac{G(\mu(\tau))}{2m|\mu(\tau)|^{p_{\ast}}} \to \alpha_0 \quad \text{when $\tau \to \infty$.}
    \end{equation*}
    From the asymptotic \eqref{eq-asymp-mu} and $t-(T+j) \in [0,1]$, we have $|\mu(T+j)|/|\mu(t)| \to 1$ and $e^{-2\kappa j}=o(|\mu(t)|^{p_{\ast}})$. In conclusion, we have
    \begin{equation*}
        |\xi(t)|=O(|\mu(t)|^{p_{\ast}})=o(|\mu(t)|).
    \end{equation*}

    We next recall from Lemmas~\ref{lem-profiles3} and~\ref{lem-modulation3} that 
    \begin{equation*}
        v-\Phi_{\mu}=(R_{\xi}-I)(b+\Phi_{\mu})+R_{\xi}Y(\Phi_{\mu})+R_{\xi}\eta.
    \end{equation*}
Integrating along $R_{a\xi}$ from $a=0$ to $a=1$ and recalling that $\partial_{\xi_h}R_{\xi}=R_{\xi}\mathcal A_{h}(\xi)$, we have
\begin{equation*}
    \|(R_{\xi}-I)(b+\Phi_{\mu})\|_{L^2} \leq C|\xi|\|\nabla_{\theta}(b+\Phi_{\mu})\|_{L^2}
    \leq C|\xi|(1+|\mu|).
\end{equation*}
    Moreover, $Y(0)=DY(0)=0$ gives $\|Y(\Phi_{\mu})\|_{L^2} \leq C|\mu|^2$, and \eqref{eq-ode-mu} gives
    \begin{equation*}
        \|\eta(t)\|_{L^{\infty}} \leq S_j \leq C|\mu(t)|^2+Ce^{-\kappa t}=O(|\mu(t)|^2).
    \end{equation*}
    Since $R_{\xi}$ preserves the $L^2$ norm, we conclude that
    \begin{equation*}
        \|v(t)-\Phi_{\mu(t)}\|_{L^2}=o(|\mu(t)|),
    \end{equation*}
    or equivalently,
    \begin{equation*}
        \frac{v(t)}{|\mu(t)|}=\Phi_{\mu(t)/|\mu(t)|}+o_{L^2}(1).
    \end{equation*}
    Then \eqref{eq-asymp-mu} yields the desired asymptotic expansion of $v$, while $\|\Phi_{\theta_{\ast}}\|_{L^2}=1$ since $\{\Phi_i\}$ is an $L^2$-orthonormal basis of $K_B$. It is standard to verify the uniqueness of $p_{\ast}$, $\alpha_0$ and $\Phi$.
\end{proof}

We finally return to the setting of Section~\ref{sec-introduction}. Theorem~\ref{thm-main} follows from Theorems~\ref{main-case1}, \ref{main-case2} and \ref{main-case3}. We now prove the two corollaries.

\begin{proof}[Proof of Corollary~\ref{cor-every-point}]
    By \cite[Corollary~1.2 and Proposition~7.7]{CT26}, every singular minimizing cone in the range \eqref{eq-range} satisfies Condition~\ref{condition}. Indeed, in the cylindrical case $1 \leq \ell \leq d-2$, the base dimension $n=d-\ell$ satisfies $2\le n\le d - 1$. If $n\le 3$, every such base cone is translational. If $n\ge 4$, then $d\ge 5$ and $\gamma < 3/2 + 1/(2(d - 1))\le 3/2 + 1/(2n)$, so \cite[Proposition~7.7]{CT26} in $\mathbb{R}^n$ shows that the base cone is translational. The conclusion immediately follows from Theorem~\ref{thm-main}.
\end{proof}

\begin{proof}[Proof of Corollary~\ref{cor-every-point2}]
    By the classification of singular minimizing cones, $b \in \mathcal B_{\ell}$ for some $0 \leq \ell \leq d-1$. If $\ell=0$ or $\ell=d-1$, the conclusion follows from Theorems~\ref{main-case1} and \ref{main-case2}, respectively, since power decay excludes the slow regime. If $1 \leq \ell \leq d-2$, Proposition~\ref{prop-fast3} gives the conclusion.
\end{proof}

\section{Regularity of the singular strata}\label{sec-application}
Throughout this section, let $u\in H^1(B_1)$ be a nonnegative local minimizer of $\mathcal J_\gamma$. For $x\in\Sigma_\ell(u)$, we write
\begin{equation*}
    u_{x,r}(X)\coloneqq r^{-\beta}u(x+rX),\qquad
    b_x\coloneqq\lim_{r\to0}u_{x,r},\qquad L_x\coloneqq\{b_x=0\}.
\end{equation*}
We first use the convergence rates in Theorem~\ref{thm-main} to control the distance of a nearby zero of $u$ from $x+L_x$. Then as in the proof of \cite[Corollary~1.2]{CT26}, we apply Whitney's extension theorem and the implicit function theorem to cover the strata. On the maximal stratum, we use a quadratic expansion of $\beta u^{1/\beta}$, and on the intermediate strata, we show that $\partial_\tau u_{x,r}$ decays at a power rate as $r\to0$ for every unit vector $\tau\in L_x$.

\begin{remark}\label{apps-zero-set}
    Fix $x \in \Sigma_{\ell}(u)$ and set $t=-\log r$. Since $u(x+\cdot)$ and $b_x$ solve the same equation and $f$ is increasing, $(u(x+\cdot)-b_x)^2$ is subharmonic. Applying the mean value inequality in $B_{r/4}(r\theta)$, $\theta \in \mathbb S^{d-1}$, as in the proof of Lemma~\ref{lem-Caccio}, we obtain
     \begin{equation}\label{apps-sup}
        \|u_{x,r}-b_x\|_{L^\infty(\mathbb S^{d-1})}^2
        \leq C\int_{t-1}^{t+1}\|u_{x,e^{-s}}-b_x\|_{L^2(\mathbb S^{d-1})}^2\,ds
    \end{equation}
    for all sufficiently small $r>0$. 

    Let $x+h$ be a zero of $u$ with $r=|h|>0$. After a rotation, we write $h=(y, z)$ and let $B_x$ be the base cone of $b_x$. Since $b_x(y, z)=B_x(y) \geq c_x|y|^{\beta}$ for $c_x \coloneqq \min_{\mathbb S^{d-\ell-1}}B_x>0$ and $\mathrm{dist}(h, L_x)=|y|$, we have 
     \begin{equation*}
        c_x\left(\frac{\mathrm{dist}(h,L_x)}r\right)^\beta
        \leq b_x(h/r)\leq\|u_{x,r}-b_x\|_{L^\infty(\mathbb S^{d-1})}.
    \end{equation*}
    Combining this bound with \eqref{apps-sup} and Theorem~\ref{thm-main}, we obtain 
    \begin{equation*}
        \mathrm{dist}(h, L_x) \leq 
        \begin{cases}
            C_x r^{1+\nu/\beta} &\text{in the fast regime},\\
            C_x r|\log r|^{-1/(\beta(p_{\ast}-2))} &\text{in the slow regime}.
        \end{cases}
    \end{equation*}
    In the exact case, $\{u=0\}$ agrees locally with $x+L_x$. Thus, in all three cases, we have $\mathrm{dist}(h, L_x)=o(|h|)$ as $h \to 0$ with $u(x+h)=0$. In particular, if $\ell=0$, then $x$ is an isolated zero of $u$, which proves Theorem~\ref{thm-strata} (iii).
\end{remark}

\subsection{The maximal stratum}\label{apps-maximal}
At each $x \in \Sigma_{d-1}(u)$, we use the expansion of $u_{x,r}$ from Section~\ref{sec-case2} to obtain a quadratic approximation of $\beta u^{1/\beta}$. To compare these expansions at nearby points and verify the Whitney conditions, we first establish an error estimate that is locally uniform in $x$.

\begin{proof}[Proof of Theorem~\ref{thm-strata} (i)]
    Fix $x_0 \in \Sigma_{d-1}(u)$ and let $U$ be a neighborhood of $x_0$ in $\Sigma_{d-1}(u)$. Throughout the proof, we may shrink $U$, if necessary, so that the estimates below are uniform in $x \in U$.

    \medskip

    \emph{(Step 1. A uniform rate of convergence)} 
    For nonnegative $\varphi \in H^1(B_1)$, we define the Weiss energy by
    \begin{equation*}
        W(\varphi) \coloneqq \int_{B_1}(|\nabla \varphi|^2+\varphi^{\gamma})-\beta\int_{\partial B_1}\varphi ^2
    \end{equation*}
    and set $E_x(r) \coloneqq W(u_{x,r})-W(b_{\rm one})$. Since $b_x$ is a rotation of $b_{\rm one}$, we have $E_x(0+)=0$ and so $E_x(r) \geq 0$ by the Weiss monotonicity formula~\cite[Theorem~3.1]{Wei98}. 

    We follow the proof of \cite[Proposition~9.1]{CT26}, using the same cone $b_{x_0}$ for all $x \in U$. Let $z_{x,r}$ be the $\beta$-homogeneous extension of $u_{x,r}|_{\mathbb S^{d-1}}$. As in the proof of \cite[Lemma~9.2]{CT26}, we may choose $\sigma>0$ so that whenever $\|u_{x,r}-b_{x_0}\|_{L^2} <\sigma$, the norm $\|z_{x,r}-b_{x_0}\|_{H^1(B_1)}$ is small enough to apply the epiperimetric inequality of \cite[Proposition~6.1]{CT26}. Thus, there exists a nonnegative competitor $h_{x,r} \in H^1(B_1)$ with $h_{x,r}=u_{x,r}$ on $\partial B_1$ such that
    \begin{equation*}
        W(h_{x,r})-W(b_{x_0}) \leq (1-\kappa)(W(z_{x,r})-W(b_{x_0})),
    \end{equation*}
    where $\kappa \in (0,1)$ is independent of $x$ and $r$. By the minimality of $u_{x,r}$ and the identity $W(b_{x_0})=W(b_{\rm one})$, we obtain
    % \begin{equation*}
    %     E_x(r) \leq (1-\kappa)(W(z_{x,r})-W(u_{x,r})+E_x(r))
    % \end{equation*}
    % and so
    \begin{equation*}
        W(z_{x,r})-W(u_{x,r}) \geq \frac{\kappa}{1-\kappa}E_x(r).
    \end{equation*}
    Combining this inequality with the monotonicity formula in \cite[(2.2)]{CT26}, we obtain for a.e. $r$ satisfying the above smallness condition
    \begin{equation*}
        \begin{aligned}
            E_x'(r)&=\frac{m}{r}( W(z_{x,r})-W(u_{x,r}) )+r\left\|\frac{d}{dr}u_{x,r}\right\|_{L^2}^2\\
            &\geq \frac{2\alpha_1}{r}E_x(r)+r\left\|\frac{d}{dr}u_{x,r}\right\|_{L^2}^2 \geq 2\sqrt{2\alpha_1 E_x(r)}\left\|\frac{d}{dr}u_{x,r}\right\|_{L^2},
        \end{aligned}
    \end{equation*}
    where $\alpha_1 \coloneqq m\kappa/(2(1-\kappa))$. Integrating on any interval $[r, R]$ on which the smallness condition holds, we obtain
    \begin{equation}\label{eq-EI-result}
        E_x(r) \leq E_x(R) (r/R)^{2\alpha_1} \quad \text{and} \quad \|u_{x,r}-u_{x,R}\|_{L^2} \leq (2\alpha_1)^{-1/2}(E_x(R)^{1/2}-E_x(r)^{1/2}).
    \end{equation}
    
    Taking $R$ sufficiently small at $x_0$ and then using continuity in $x$ at the fixed scale $R$, we may shrink $U$ so that
    \begin{equation*}
        \|u_{x,R}-b_{x_0}\|_{L^2}+(2\alpha_1)^{-1/2}E_x(R)^{1/2}<\frac{\sigma}{2} \quad\text{for all $x\in U$}.
    \end{equation*}
    As long as the smallness condition holds on $[r,R]$, the second estimate in \eqref{eq-EI-result} gives
    \begin{equation*}
    \|u_{x,r}-b_{x_0}\|_{L^2} \leq \|u_{x,R}-b_{x_0}\|_{L^2}    +(2\alpha_1)^{-1/2}E_x(R)^{1/2}<\frac{\sigma}{2}.
    \end{equation*}
    Thus, by continuity in $r$, both estimates in \eqref{eq-EI-result} hold for all $0<r \leq R$ and $x \in U$. We now apply the second estimate in \eqref{eq-EI-result} on $[r',r]$ and let $r' \to 0$ to find
    \begin{equation*}
        \|u_{x,r}-b_x\|_{L^2} \leq (2\alpha_1)^{-1/2}E_x(r)^{1/2} \leq Cr^{\alpha_1}.
    \end{equation*}
    By \eqref{apps-sup}, we deduce the uniform estimate
    \begin{equation}\label{eq-uniform-EI}
        \|u_{x,r}-b_x\|_{L^{\infty}}\leq Cr^{\alpha_1} \quad \text{for all $x \in U$ and $0<r<R/e$}. 
    \end{equation}
    In particular, $x\mapsto b_x$ is continuous in $L^\infty$ as the uniform limit of continuous maps $x \mapsto u_{x,r}$. Since $b_x(X)=\beta^{-\beta}|X\cdot\mathbf n_x|^\beta$, we may shrink $U$ and choose unit normals $\mathbf n_x$ to $L_x$ so that $\mathbf n_x\cdot\mathbf n_{x_0}>3/4$ for all $x\in U$.

    \medskip

    \emph{(Step 2. The first correction term)} We apply the argument in the proof of Proposition~\ref{prop-alternative} after rotating the coordinates so that $b_x=b_{\rm one}$. Fix $s=s(\beta)$ satisfying \eqref{eq-cond-s}, set $\varepsilon=(s-3/2)/\beta$ and take $\delta=\varepsilon/2$. By the uniform estimate \eqref{eq-uniform-EI} from Step 1, we may use the same cut-off function $\chi$ for all $x \in U$. In the notation of that proof, write $v(t)=u_{x, e^{-t}}-b_x$, $w=\chi v$ and $\mathcal Pw=F_{\rm c}+F_{\rm r} \eqqcolon F$. The terms $F_{\rm c}$ are supported in a fixed compact interval and, by Lemma~\ref{lem-Caccio}, are uniformly bounded in $L^2(\mathbb R; L^2)$.

    Choose finitely many weights $\{\rho_j\}_{j=0}^{k}$ such that
    \begin{equation*}
        0<\rho_0<\cdots<\rho_{k-1}<1<\rho_k=1+\delta, \quad \rho_0<\alpha_1, \quad \rho_{j+1}<(1+\varepsilon)\rho_j.
    \end{equation*}
    Since $\rho_0<\alpha_1$, Step 1 implies that $\|w\|_{X_{\rho_0}} \leq C$. If $\|w\|_{X_{\rho_j}}\leq C$, then \eqref{apps-sup} and Lemma~\ref{lem-remainder} yield
    \begin{equation*}
        \|v(t)\|_{L^{\infty}} \leq Ce^{-\rho_j t} \quad \text{and} \quad \|F_{\rm r}(t)\|_{\mathcal H^{-s}} \leq Ce^{-(1+\varepsilon)\rho_j t}
    \end{equation*}
    for all sufficiently large $t$. Since $\rho_{j+1}<(1+\varepsilon)\rho_j$, it follows that $\|F\|_{Y_{\rho_{j+1}}}$ is uniformly bounded. As long as $\rho_{j+1}<1$, the sum in \eqref{eq-weighted-decomposition} is empty, so $w=\mathcal S_{\rho_{j+1}}F$ and Lemma~\ref{lem-kernel-representation} (ii) gives $\|w\|_{X_{\rho_{j+1}}} \leq C$.

    At the last step, the only index in \eqref{eq-weighted-decomposition} is $N=2$ and so we have for all sufficiently large $t$,
    \begin{equation*}
        v(t)=e^{-t}\Psi+(\mathcal S_{1+\delta}F)(t) \quad \text{for some $\Psi \in E_{b_{\rm one}}^{\beta+1}$},
    \end{equation*}
    where $\| (\mathcal S_{1+\delta}F)(t) \|_{L^2}\leq Ce^{-(1+\delta)t}$ with a uniform constant $C>0$ by Lemma~\ref{lem-decomp-F}. Rotating and scaling back, we obtain
    \begin{equation}\label{eq-first-correction}
        \|u_{x, r}-b_x-r\Psi_x\|_{L^2} \leq Cr^{1+\delta}, \quad \Psi_x \in E_{b_x}^{\beta+1},  \quad \|\Psi_x\|_{L^2}\leq C
    \end{equation}
    for $x \in U$ and $0<r<r_{\ast}$ with $r_{\ast}>0$ independent of $x$. Here the bound on $\Psi_x$ follows by evaluating the expansion at $r=r_{\ast}/2$.

    \medskip

    \emph{(Step 3. Quadratic approximation of $\beta u^{1/\beta}$)} Let $H_x$ be the $(\beta+1)$-homogeneous extension of $\Psi_x$. By Lemma~\ref{lem-spectrum}, there is a homogeneous quadratic polynomial $P_x$ such that
    \begin{equation*}
        H_x(X)=(X \cdot \mathbf n_x)^{\beta-1}P_x(X) \quad \text{for $X \cdot \mathbf n_x>0$}.
    \end{equation*}
    For simplicity, set $A=B_2 \setminus \overline B_{1/2}$ and $w_{x,r}=u_{x,r}-b_x-rH_x$. Applying \eqref{eq-first-correction} at radii comparable to $r$ and using \eqref{apps-sup}, we obtain
    \begin{equation*}
        \|w_{x,r}\|_{L^2(A)} \leq Cr^{1+\delta} \quad \text{and} \quad \|u_{x,r}-b_x\|_{L^{\infty}(A)} \leq Cr.
    \end{equation*}
    Thus, on $D_x \coloneqq A \cap \{X \cdot \mathbf n_x>1/4\}$, both $b_x$ and $u_{x,r}$ are bounded away from zero, provided that $r$ is small. Since $\Delta H_x=f'(b_x)H_x$, Taylor's theorem gives
    \begin{equation*}
        (\Delta-f'(b_x))w_{x,r}=f(u_{x,r})-f(b_x)-f'(b_x)(u_{x,r}-b_x)=O(r^2) \quad \text{in $D_x$.}
    \end{equation*}
    By standard interior elliptic estimates, we obtain 
    \begin{equation*}
    |w_{x,r}(\theta)| \leq C(\|w_{x,r}\|_{L^2(D_x)}+\|(\Delta-f'(b_x))w_{x,r}\|_{L^{\infty}(D_x)}) \leq  C(r^{1+\delta}+r^2) \leq Cr^{1+\delta}
    \end{equation*}
    for $\theta \in \mathbb S^{d-1}$ with $\theta \cdot \mathbf n_x \geq 1/3$. Since $b_x(\theta)=\beta^{-\beta}(\theta \cdot \mathbf n_x)^{\beta}$, Taylor expansion allows us to write
    \begin{equation*}
        \begin{aligned}
             \beta u_{x,r}(\theta)^{1/\beta}&=\beta b_x(\theta)^{1/\beta}+b_x(\theta)^{1/\beta-1}(u_{x,r}-b_x)+O(|u_{x,r}-b_x|^2)\\
             &=\beta b_x(\theta)^{1/\beta}+rb_x(\theta)^{1/\beta-1}H_x(\theta)+O(r^{1+\delta})\\
             &=\mathbf n_x \cdot \theta+r \beta^{\beta-1}P_x(\theta)+O(r^{1+\delta}).
        \end{aligned}
    \end{equation*}
    Therefore, we conclude that
    \begin{equation}\label{eq-Taylor}
        \beta u(x+h)^{1/\beta}=\mathbf n_x \cdot h+Q_x(h)+O(|h|^{2+\delta}) \quad \text{for $Q_x \coloneqq \beta^{\beta-1}P_x$},
    \end{equation}
    uniformly for $x \in U$ and all sufficiently small $h$ with $h \cdot \mathbf n_x \geq |h|/3$.

    \medskip

    \emph{(Step 4. Whitney conditions)} We adapt the argument in the proof of \cite[Lemma~3.11]{FS19} to verify the Whitney conditions for the polynomials
    \begin{equation*}
        T_x(X) \coloneqq \mathbf n_x \cdot (X-x)+Q_x(X-x) \quad \text{for $x \in U$.}
    \end{equation*}
    For distinct $x, y \in U$, let $r=|x-y|$, $a=x+4r\mathbf n_{x_0}$ and $D=B_{r/4}(a)$. For $X \in D$ and $z \in \{x, y\}$, we observe that $|X-z| \leq 21r/4$ and, since $\mathbf n_z \cdot \mathbf n_{x_0} >3/4$ from Step 1, 
    \begin{equation*}
        (X-z) \cdot \mathbf n_z \geq 3r-5r/4=7r/4 \geq |X-z|/3.
    \end{equation*}
    Thus, after shrinking $U$ if necessary, we may apply \eqref{eq-Taylor} at both $x$ and $y$ to obtain
    \begin{equation*}
        \|T_x-T_y\|_{L^{\infty}(D)} \leq Cr^{2+\delta}.
    \end{equation*}
    The change of variables $Z=4(X-a)/r$ maps $D$ onto $B_1$ and $y$ to a point in $\overline B_{20}$, since $|y-a| \leq 5r$. By the equivalence of the $L^{\infty}(B_1)$ and $C^2(\overline B_{20})$ norms on the space of polynomials of degree at most two, we deduce that
    \begin{equation*}
        |D^j(T_x-T_y)(y)| \leq Cr^{2+\delta-j} \quad \text{for $j=0, 1, 2$.}
    \end{equation*}
    Thus, the family $\{T_x\}_{x \in U}$ extends by continuity to $\overline U$ with the same estimates. By Whitney's extension theorem~\cite{Whi34} in the form of \cite[Lemma~3.10]{FS19}, there exists a function $\phi \in C^{2,\delta}(\mathbb R^d)$ whose second-order Taylor polynomial at each $x \in \overline U$ is $T_x$. In particular, $\phi(x)=0$ and $\nabla \phi(x)=\mathbf n_x$ on $U$. By the implicit function theorem, $\{\phi=0\}$ is a $C^{2, \delta}$ hypersurface near $x_0$. After shrinking $U$ once more, this hypersurface contains $U$ and has tangent space $L_x$ at each $x \in U$. 
\end{proof}

\subsection{The intermediate strata}\label{apps-intermediate}
For $1\le \ell \le d - 2$, fix $x\in \Sigma_{\ell}(u)$ and set $b = b_x$. Since $b$ is constant along $L_x$, we have $\partial_\tau u_{x,r} \to 0$ as $r\to 0$ for each $\tau \in L_x$. In Lemma~\ref{apps-axial-derivatives}, we show that this convergence holds at a power rate, even in the slow regime. Using this power rate of convergence, we will prove Theorem~\ref{thm-strata} (ii).

For $e \in \mathbb{S}^{d - 1}$, set $t = -\log r$ and define $g_e(t, \theta) = (\partial_e u_{x, r})(\theta)$. Then we obtain $\mathcal{P}_V g_e = 0$ in $\{u_{x, r} > 0\}$, where
\begin{equation*}
 	\mathcal{P}_V \coloneqq \partial_{tt} - (m - 2) \partial_t + \Delta_\theta + \lambda_d(\beta - 1) - V
\end{equation*}
and $V(t, \theta) = f'(u_{x, r}(\theta))$. Away from $L_x$, $V(t, \cdot)$ converges locally uniformly to $f'(b)$ as $t\to\infty$. Hence, the limiting equation is
\begin{equation}\label{eq-apps-limiting-derivative}
	\psi_{tt} - (m - 2)\psi_t - (H_b - \lambda_d(\beta - 1))\psi = 0.
\end{equation}

We first note a Green-type identity for the derivatives of $u$:
\begin{equation}\label{eq-apps-derivative-flux}
	\langle (g_e)_t, g_{e'}\rangle = \langle g_e, (g_{e'})_t\rangle
\end{equation}
for any $e, e' \in \mathbb{S}^{d - 1}$ and all sufficiently large $t$. To show this identity, let $u_e \coloneqq \partial_e u$ and $F = u_e \nabla u_{e'} - u_{e'}\nabla u_e$. Since $\Delta u = f(u)$ and $f(u)u_e = \partial_e(u^\gamma/2)$, we have $\mathrm{div}\,F = 0$ in the sense of distributions. Applying the divergence theorem to a smooth approximation of $F$ and using the continuity of $F$, we obtain
\begin{equation*}
	\int_{\partial B_r(x)} F\cdot \mathbf{n}\,dS = 0
\end{equation*}
for all sufficiently small $r>0$. Substituting $u_e(x + r\theta) = r^{\beta - 1}g_e(t, \theta)$ and the corresponding formula for $u_{e'}$ into this integral yields \eqref{eq-apps-derivative-flux}.

In the next lemma, we prove an estimate on three annuli for solutions of \eqref{eq-apps-limiting-derivative} orthogonal to $E_b^{\beta-1}$. For a related three-annulus estimate for Jacobi fields on a cylindrical minimal cone, see Sz\'ekelyhidi~\cite[Lemma~2.3]{Sze26}.

\begin{lemma}\label{apps-limiting-three-interval}
    Let $1 \leq \ell \leq d - 2$ and $b \in \mathcal{B}_\ell$. For all sufficiently large $T>0$, if $\psi \in L^2((-3T, 3T); L^2)$ satisfies \eqref{eq-apps-limiting-derivative} in the sense of distributions in $t$ with values in $\mathcal{H}^{-2}$, and if $\psi(t) \perp E_b^{\beta - 1}$ for almost every $t\in (-3T, 3T)$, then
    \begin{equation*}
        \int_{-T}^{T} \|\psi(t)\|_{L^2}^2 \, dt \leq \frac{1}{16} \int_{-3T}^{3T} \|\psi(t)\|_{L^2}^2 \, dt.
    \end{equation*}
\end{lemma}

\begin{proof}
We decompose $\psi$ in an orthonormal basis of eigenfunctions $\{\phi_k\}$ of $H_b$, and show the desired estimate for each coefficient uniformly in $k$.

By Lemma~\ref{lem-spectrum3}, the eigenvalues of $H_b$ have the form $\lambda_d(\sigma_j + a)$ with nonnegative integers $j$ and $a$. Let $\phi_k$ be a normalized eigenfunction corresponding to the eigenvalue $\lambda_d(\sigma)$ with $\sigma = \sigma_j + a$, and set $w(t) = \langle \psi(t), \phi_k \rangle$. Testing \eqref{eq-apps-limiting-derivative} with $\phi_k$, we obtain
\begin{equation*}
    w'' - (m - 2) w' - (\lambda_d(\sigma) - \lambda_d(\beta - 1))w = 0.
\end{equation*}

From the orthogonality of $\psi$ to $E_b^{\beta - 1}$, we need not consider the mode $\sigma = \beta - 1$. Thus, the two roots $s_- = \beta - 1 - \sigma$ and $s_+ = \beta + d - 3 + \sigma$ of the characteristic equation are nonzero. Since the spectrum of $H_b$ is discrete, there exists $c_b > 0$ such that $|s_\pm| \geq c_b$ for all $k$. Moreover, the coefficient $w$ is given by $w(t) = A_+ e^{s_+ t} + A_- e^{s_- t}$ for some constants $A_+, A_- \in \mathbb{R}$.

Set $h_\pm = T\,\mathrm{sgn}(s_\pm)$ and $q_\pm = e^{-T|s_\pm|}$. Since $q_\pm e^{s_\pm h_\pm} = 1$, we have
\begin{equation*}
    W(t) = q_+ W(t + h_+) + q_- W(t + h_-) - q_+ q_- W(t + h_+ + h_-)
\end{equation*}
for $W(t) = e^{s_+ t}$ and $W(t) = e^{s_- t}$, which implies that $w$ satisfies the same identity. For $|t| < T$, all three points on the right-hand side lie in $(-3T, 3T)$. Hence, taking the $L^2(-T, T)$ norm yields
\begin{equation*}
    \|w\|_{L^2(-T, T)} \leq (q_+ + q_- + q_+ q_-)\|w\|_{L^2(-3T, 3T)} \leq (2e^{-c_b T} + e^{-2c_b T})\|w\|_{L^2(-3T, 3T)}.
\end{equation*}
Choosing $T$ large enough so that $2e^{-c_b T} + e^{-2c_b T} \leq 1/4$, we obtain the desired inequality.
\end{proof}

\begin{lemma}\label{apps-axial-derivatives}
    Let $1\leq\ell\leq d-2$ and $x\in\Sigma_\ell(u)$. There exist $C_x,\zeta_x>0$ such that
    \begin{equation}\label{apps-axial-power}
        |\partial_\tau u(x+X)|\leq C_x|X|^{\beta-1+\zeta_x}
    \end{equation}
for all sufficiently small $X\in\mathbb R^d$ and every unit vector $\tau\in L_x$.
\end{lemma}
\begin{proof}
	Set $x = 0$, $L = L_0$, $b = b_0$, and $u_r= u_{0, r}$. Fix a unit vector $\tau \in L$. We will show that $g_\tau$ decays exponentially as $t\to\infty$.

\emph{(Step 1. Decomposition of $g_\tau$)}
Let $\{\mathbf n_i\}_{i=1}^{d-\ell}$ be an orthonormal basis of $L^\perp$. By Lemma~\ref{lem-spectrum3}, the eigenvalue $\lambda_d(\beta-1)$ occurs only when $\sigma_j=\beta-1$ and $a=0$, since $\sigma_j>\beta-2$. In the eigenfunction construction from its proof, $a=q+2p=0$ implies $q=p=0$, and hence the corresponding $(\beta-1)$-homogeneous extensions depend only on $y$. By Condition~\ref{condition}(iii), we obtain
\begin{equation*}
    E_b^{\beta-1}=\mathrm{span}\{\partial_{\mathbf{n}_i}b:1\leq i\leq d-\ell\}.
\end{equation*}
Moreover, the derivatives $\partial_{\mathbf{n}_i}b$ are linearly independent since $\partial_e b(e) = \beta b(e)>0$ for every unit vector $e\in L^\perp$.

By the $C^2_{\mathrm{loc}}$ convergence $u_r \to b$ in Section~\ref{sec-prelim} and the $(\beta - 1)$-homogeneity of $\partial_e b$, we have
\begin{equation*}
	g_e \to \partial_e b ,\quad (g_e)_t = (\beta - 1)g_e - \theta \cdot \nabla(\partial_e u_r) \to 0
\end{equation*}
uniformly on $\mathbb{S}^{d - 1}$. Since the functions $g_{\mathbf{n}_i}$ converge to a basis of $E_b^{\beta -1}$ and satisfy the same equation as $g_\tau$, we take the $L^2$ projection of $g_\tau$ onto their span. The Gram matrix $G_{ij}(t) = \langle g_{\mathbf{n}_i}, g_{\mathbf{n}_j}\rangle$ has a uniformly bounded inverse for all sufficiently large $t$. Thus, we can write
\begin{equation*}
    g_\tau=\sum_i a_i(t)g_{\mathbf{n}_i}+v,
\end{equation*}
where $\langle v, g_{\mathbf{n}_j}\rangle = 0$ for every $j$. The coefficients $a_i = \sum_j (G^{-1})_{ij}\langle g_\tau, g_{\mathbf{n}_j}\rangle$ are $C^1$, and $a(t) \to 0$ as $t\to \infty$ since $g_\tau \to \partial_\tau b = 0$. Applying \eqref{eq-apps-derivative-flux} to $(g_\tau, g_{\mathbf{n}_j})$ and $(g_{\mathbf{n}_i}, g_{\mathbf{n}_j})$ and differentiating $\langle v, g_{\mathbf{n}_j}\rangle = 0$, we obtain
\begin{equation*}
    \sum_{i}G_{ij}a'_i = \langle v, (g_{\mathbf{n}_j})_t\rangle  - \langle v_t, g_{\mathbf{n}_j}\rangle = 2\langle v, (g_{\mathbf{n}_j})_t\rangle .
\end{equation*}
Since $(g_{\mathbf{n}_j})_t \to 0$ uniformly and $G^{-1}$ is uniformly bounded, we have $|a'_i(t)|\le o(1) \|v(t)\|_{L^2}$ as $t\to\infty$.

\medskip

\emph{(Step 2. A three-annulus estimate for $v$)}
Choose $T$ as in Lemma~\ref{apps-limiting-three-interval} and set $I = (-3T, 3T)$. We will show that for all sufficiently large $t$,
\begin{equation*}
    \int_{-T}^T \|v(t + s)\|_{L^2}^2\, ds \leq \frac{1}{8}\int_I \|v(t + s)\|_{L^2}^2\, ds.
\end{equation*}
Suppose it fails along a sequence $t_k \to \infty$ and set $d_k = \|v(t_k + \cdot)\|_{L^2(I; L^2)}>0$. We fix the coefficients $a_i$ at $t_k$ and define
\begin{equation*}
	\psi_k(s) = \dfrac{g_\tau(t_k + s) - \sum_{i}a_i(t_k)g_{\mathbf{n}_i}(t_k + s)}{d_k}.
\end{equation*}
By H\"older's inequality and Step~1, we have
\begin{equation*}
	\sup_{s\in I}|a_i(t_k + s) - a_i(t_k)| \le |I|^{1/2}\|a'_i(t_k + \cdot)\|_{L^2(I)} = o(d_k).
\end{equation*}
Then, we have
\begin{equation*}
	\left\|\psi_k - \dfrac{v(t_k + \cdot)}{d_k}\right\|_{L^2(I; L^2)} = o(1).
\end{equation*}
In particular, by our assumption, we have
\begin{equation*}
	\lim_{k\to \infty}\|\psi_k\|_{L^2(I; L^2)} =1 \quad\text{and}\quad \liminf_{k\to\infty} \int^T_{-T}\|\psi_k(s)\|_{L^2}^2\, ds \ge \frac{1}{8}.
\end{equation*}

Let $r_k(s) = e^{-(t_k + s)}$ and $V_k(s, \theta) = V(t_k +s, \theta)$. Since we fix $a_i$ at $t_k$ in the definition of $\psi_k$, the function $\psi_k$ satisfies the same equation as $g_e(t_k + \cdot)$, that is, $\mathcal{P}_{V_k}\psi_k = 0$ in $\{u_{r_k(s)} >0\}$. 

Write $D = (\partial_s, \nabla_\theta)$. For each interval $I' \Subset I$, we claim that
\begin{equation*}
    \int_{I' \times \mathbb{S}^{d - 1}} (|D\psi_k|^2 + V_k\psi_k^2) \le C_{I', I} \int_{I \times \mathbb{S}^{d - 1}} \psi_k^2,
\end{equation*}
where we extend $V_k\psi_k^2$ by zero on $\{u_{r_k(s)}=0\}$. Here, the constant $C_{I', I} > 0$ depends only on $d$, $\gamma$, and the distance between $I'$ and $\partial I$. 

Choose a cut-off function $\chi \in C_c^\infty(I)$ such that $\chi = 1$ on $I'$. Testing the equation for $\psi_k$ with $\chi^2 \mathrm{sgn}(\psi_k)(|\psi_k| - \varepsilon)_+$ for each $\varepsilon>0$, we obtain
\begin{equation*}
    \int_{\{|\psi_k|>\varepsilon\}} \chi^2 \left(|D\psi_k|^2 + V_k|\psi_k|(|\psi_k| - \varepsilon)\right) \le C\int (\chi^2 + |\chi'|^2)\psi_k^2.
\end{equation*}
Since $V_k \ge0$ and $D \psi_k =0$ a.e. on $\{\psi_k =0\}$, we obtain the claim by letting $\varepsilon \to 0$. 

By compactness, passing to a subsequence, we obtain $\psi\in L^2(I\times\mathbb{S}^{d-1})\cap H^1_{\mathrm{loc}}(I\times\mathbb{S}^{d-1})$ such that $\psi_k\to\psi$ strongly in $L^2_{\mathrm{loc}}$ and almost everywhere. The strong convergence and Fatou's lemma imply 
\begin{equation*}
    \int_{-T}^T \|\psi\|_{L^2}^2\, ds\ge\frac{1}{8} \quad \text{and}\quad \int_I \|\psi\|^2_{L^2}\, ds \le 1.
\end{equation*}
Since $V_k \to f'(b)$ locally uniformly away from $L$, passing to the limit in the equation for $\psi_k$ implies \eqref{eq-apps-limiting-derivative} away from $L$. By the energy estimate and Fatou's lemma, we have $\int_{I'\times\mathbb{S}^{d-1}} f'(b)|\psi|^2<\infty$ for each $I'\Subset I$. Since $f'(b)\asymp\mathrm{dist}(\theta,L)^{-2}$, the same cut-off argument as in the proof of Lemma~\ref{lem-spectrum3} gives $\psi\in L^2_{\mathrm{loc}}(I;D(Q_b))$. We can now test \eqref{eq-apps-limiting-derivative} with any $\phi\in D(Q_b)$ by approximating $\phi$ with smooth functions supported away from $L$. Since $\mathcal{H}^2 \subset D(Q_b)$, the equation holds in the sense of distributions in $s$ with values in $\mathcal{H}^{-2}$. 

Moreover, since $\langle v(t_k+s),g_{\mathbf n_i}(t_k+s)\rangle=0$ and $\psi_k-v(t_k+\cdot)/d_k\to0$ in $L^2(I;L^2)$, the uniform convergence $g_{\mathbf n_i}(t_k+\cdot)\to\partial_{\mathbf n_i}b$ implies that $\psi(s)\perp E_b^{\beta-1}$ for almost every $s\in I$. Applying Lemma~\ref{apps-limiting-three-interval} to $\psi$, we obtain the contradiction
\begin{equation*}
    \frac{1}{8} \le \int_{-T}^T \|\psi\|_{L^2}^2\, ds \le \frac{1}{16} \int_I \|\psi\|^2_{L^2}\, ds \le \frac{1}{16}.
\end{equation*}

\medskip

\emph{(Step 3. Pointwise estimate)}
Fix $t_*$ sufficiently large and set, for $j\ge 0$,
\begin{equation*}
    I_j = [t_* + 2jT, t_* + 2(j + 1)T] \quad\text{and}\quad A_j = \int_{I_j}\|v\|_{L^2}^2\, dt.
\end{equation*}
By the orthogonality in Step~1 and the uniform convergence $g_\tau \to 0$, we have
\begin{equation*}
	A_j\le \int_{I_j} \|g_\tau\|^2_{L^2} \, dt \to 0\quad \text{as }j\to \infty.
\end{equation*}
Choose $q\in (0, 1)$ such that $q+q^{-1} = 7$. By Step~2, we have $7A_j\le A_{j - 1} + A_{j + 1}$ for $j\ge 1$, or equivalently,
\begin{equation*}
	A_{j + 1} - qA_j \ge q^{-1}(A_j - qA_{j - 1}).
\end{equation*}
If $A_{j_0} - qA_{j_0 -1}$ were positive for some $j_0$, then
\begin{equation*}
	(A_j - qA_{j - 1}) \ge q^{-(j - j_0)}(A_{j_0} - qA_{j_0 - 1})  \to \infty
\end{equation*}
as $j\to\infty$ due to $q^{-1}>1$. Therefore, we obtain $A_j \le q A_{j - 1}$ for every $j\ge 1$, and thus $A_j\le A_0q^{j}$.

Since $a(t) \to 0$, integrating the estimate for $a'$ from Step~1 gives 
\begin{equation*}
    |a(t)| \leq \int_t^\infty |a'(s)|\, ds \le C\sum_{k\ge j} \sqrt{A_k} \le C q^{j/2}
\end{equation*}
for $t \in I_j$. From the decomposition of $g_\tau$, we obtain
\begin{equation*}
    \int_{t-1}^{t+1}\|g_\tau(s)\|_{L^2}^2\,ds
    \leq Cq^j\leq Ce^{-2\zeta t}
\end{equation*}
for $t\in I_j$ with $j\ge 1$, where $\zeta=-\frac{\log q}{4T}>0$.

Since $f'\ge 0$, $(\partial_\tau u)^2$ is subharmonic in $\{u > 0\}$, and its continuous extension by zero is subharmonic across the zero set. Setting $r = |X|$ and $t = -\log r$ and applying the mean value estimate used in \eqref{apps-sup}, we obtain
\begin{equation*}
    |\partial_\tau u(X)|^2 \le C r^{2(\beta - 1)} \int_{t - 1}^{t + 1}\|g_\tau(s)\|^2_{L^2}\, ds \le Cr^{2(\beta - 1 + \zeta)}.
\end{equation*}
Choosing the smallest exponent obtained for an orthonormal basis of $L$, we conclude by linearity that \eqref{apps-axial-power} holds for every unit vector $\tau\in L$.
\end{proof}

To compare $L_x$ and $L_y$ at nearby points of $\Sigma_{\ell}(u)$, we combine Lemma~\ref{apps-axial-derivatives} with a lower bound for $u$ in directions normal to $L_x$. For $x \in \Sigma_{\ell}(u)$ with $1 \leq \ell \leq d-1$, set $N_x \coloneqq \pi_{L_x^{\perp}}$, where $\pi_L$ denotes the orthogonal projection onto $L$. As in Remark~\ref{apps-zero-set}, let $c_x \coloneqq \min_{\mathbb S^{d-1} \cap L_x^{\perp}}b_x>0$. Since $u_{x,r} \to b_x$ uniformly on $\mathbb S^{d-1}$, we have
\begin{equation}\label{eq-normal-lower-bound}
    u(x+re)=r^{\beta}u_{x,r}(e) \geq \frac{c_x}{2}r^{\beta} \quad \text{for every $e \in \mathbb S^{d-1} \cap L_x^{\perp}$}
\end{equation}
for all sufficiently small $r>0$.

\begin{proof}[Proof of Theorem~\ref{thm-strata} (ii)]
    Fix $x \in \Sigma_{\ell}(u)$ with $1\leq \ell \leq d-2$, and let $y$ be a zero of $u$ with $r=|y-x|>0$ sufficiently small. We then write $y-x=h_N+h_T$ with $h_N \in L_x^{\perp}$ and $h_T \in L_x$. Since $u(y)=0$, applying \eqref{eq-normal-lower-bound} at $x$ and integrating \eqref{apps-axial-power} along the segment from $x+h_N$ to $y$, we have
    \begin{equation*}
        \frac{c_x}{2}|h_N|^{\beta} \leq u(x+h_N) \leq C_x |h_T| r^{\beta-1+\zeta_x} \leq C_x r^{\beta+\zeta_x},
    \end{equation*}
    and so
    \begin{equation}\label{eq-Nx-estimate}
        \mathrm{dist}(y, x+L_x)=|N_x(y-x)|=|h_N| \leq C_x r^{1+\zeta_x/\beta}.
    \end{equation}
    In the slow regime, this improves the logarithmic rate in Remark~\ref{apps-zero-set} to a power rate.

    We next compare $L_x$ and $L_y$ for nearby points $x, y \in \Sigma_{\ell}(u)$. For each $x \in \Sigma_{\ell}(u)$, choose $r_x \in (0,1)$ so that \eqref{apps-axial-power}--\eqref{eq-Nx-estimate} hold at $x$ for all $r \in (0, r_x)$. We may cover $\Sigma_{\ell}(u)$ by countably many sets $E$ such that on each $E$, we have
     \begin{equation*}
        C_x \leq C, \quad c_x \geq 2c, \quad \zeta_x \geq \zeta \quad \text{and} \quad r_x \geq r_0 \quad \text{for all $x \in E$}
    \end{equation*}
    for some $C, c>0$ and $\zeta, r_0 \in (0,1)$.
    By subdividing $E$ if necessary, we may assume that $\mathrm{diam}(E)<r_0/2$.

    Fix distinct $x, y \in E$, set $r=|x-y|$, let $\tau \in L_x$ be a unit vector, and write $\tau=\tau_N+\tau_T$, where $\tau_N \in L_y^{\perp}$ and $\tau_T \in L_y$. Then we claim that $|N_y\tau|=|\tau_N| \leq Cr^{\zeta}$. Suppose that $\tau_N \neq 0$ and set $e=\tau_N/|\tau_N|$. Since $\tau \in L_x$ and $\tau_T \in L_y$, we apply \eqref{apps-axial-power} at both $x$ and $y$ to find
    \begin{equation*}
        |\partial_{\tau_N}u(y+se)| \leq |\partial_{\tau}u(y+se)|+|\partial_{\tau_T}u(y+se)| \leq Cr^{\beta-1+\zeta} \quad \text{for $s \in [0,r]$.}
    \end{equation*}
    Since $u(y)=0$ and $\partial_{\tau_N}=|\tau_N|\partial_e$, we deduce from \eqref{eq-normal-lower-bound} at $y$ that
    \begin{equation*}
        cr^{\beta}|\tau_N| \leq |\tau_N| u(y+re)=\int_0^r \partial_{\tau_N}u(y+se)\,ds \leq Cr^{\beta+\zeta},
    \end{equation*}
    which proves the claim. Interchanging $x$ and $y$ and using the identity
    \begin{equation*}
        N_x-N_y=N_x\pi_{L_y}-\pi_{L_x}N_y,
    \end{equation*}
    we obtain
    \begin{equation*}
        \|N_x-N_y\| \leq \|N_y\pi_{L_x}\|+\|N_x\pi_{L_y}\| \leq Cr^\zeta,
    \end{equation*}
    where $\|\cdot\|$ denotes the operator norm.

    Combining this estimate with \eqref{eq-Nx-estimate}, we observe that the affine maps $T_x(X) \coloneqq N_x(X-x)$ satisfy the $C^{1,\alpha}$ Whitney conditions with $\alpha=\zeta/\beta$. As in Step 4 of the proof of Theorem~\ref{thm-strata} (i), we extend this family by continuity to $\overline E$ and apply Whitney's extension theorem componentwise to obtain $\phi \in C^{1, \alpha}(\mathbb R^d; \mathbb R^d)$ such that
    \begin{equation*}
        \phi(x)=0 \quad \text{and} \quad D\phi(x)=N_x \quad \text{for every $x \in E$.}
    \end{equation*}
    Fix $x_0 \in E$. Since $N_{x_0}$ has rank $d-\ell$, we may choose $d-\ell$ components of $\phi$ whose gradients are linearly independent in a neighborhood $U$ of $x_0$. By the implicit function theorem, their common zero set in $U$ is an $\ell$-dimensional $C^{1,\alpha}$ manifold containing $E \cap U$. At each $x \in E \cap U$, these gradients span $L_x^{\perp}$, so the tangent space is $L_x$. Taking a countable subcover for each $E$, we finish the proof of (ii).
\end{proof}

\subsection{Higher regularity in the fast regime}
Suppose that alternative~(ii) of Theorem~\ref{thm-main} holds at $x\in\Sigma_\ell(u)$ with $\nu\geq\kappa>0$. By Remark~\ref{apps-zero-set}, every nearby zero $y$ of $u$ satisfies $\mathrm{dist}(y,x+L_x)\leq C_x|x-y|^{1+\kappa/\beta}$. If $y\in\Sigma_\ell(u)$ satisfies the same assumption, we compare the two blow-ups at the scale $|x-y|$ to improve the exponent to $1+\kappa$ on sets where the estimates are uniform.

\begin{proof}[Proof of Corollary~\ref{cor-strata}]
Fix $1\leq\ell\leq d-1$ and $\kappa>0$. For each $x$ in the set considered in the corollary, it follows from Theorem~\ref{thm-main} (ii) and \eqref{apps-sup} that
    \begin{equation*}
        \|u_{x,r}-b_x\|_{L^{\infty}(\mathbb S^{d-1})} \leq C_xr^{\kappa}
    \end{equation*}
    for all sufficiently small $r>0$. By scaling and the homogeneity of $b_x$, the same estimate holds on $\overline B_3$ after enlarging $C_x$ and reducing the range of $r$ if necessary. Recall that $N_x=\pi_{L_x^{\perp}}$ and $c_x=\min_{\mathbb S^{d-1} \cap L_x^{\perp}}b_x$. As in the proof of Theorem~\ref{thm-strata} (ii), we cover these points by countably many sets $E$ such that on each $E$, we have
    \begin{equation*}
        c_x \geq c \quad \text{and} \quad \sup_{|X| \leq 3}|u_{x,r}(X)-b_x(X)| \leq Cr^{\kappa} \quad \text{for all $x \in E$ and $r \in (0, r_0)$}
    \end{equation*}
    for some $c, C>0$ and $r_0 \in (0,1)$. By subdividing $E$ if necessary, we may assume that $\mathrm{diam}E<r_0$. 

    Fix distinct $x, y \in E$, set $r=|x-y|$, $h=(y-x)/r$ and write
    \begin{equation*}
        w(X) \coloneqq b_y(X)-b_x(X+h).
    \end{equation*}
    It follows from $u_{y, r}(X)=u_{x,r}(X+h)$ that 
    \begin{equation*}
        |w(X)| \leq |b_y(X)-u_{y, r}(X)|+|u_{x,r}(X+h)-b_x(X+h)| \leq Cr^{\kappa} \quad \text{for $|X| \leq 2$}.
    \end{equation*}
    Moreover, for every unit vector $\tau \in L_x$ and every $X \in \mathbb S^{d-1}$, we observe that
    \begin{equation*}
        \begin{aligned}
            b_y(X+\tau)-b_y(X)&=w(X+\tau)-w(X),\\
            b_y(X+h)-b_y(X)&=w(X+h)-2^{\beta}w(X/2).
        \end{aligned}
    \end{equation*}
    The first identity follows from the invariance of $b_x$ along $L_x$, while the second one follows from the homogeneity of both cones. Thus, for $Z \in \{\tau, h\}$, we obtain
    \begin{equation*}
        |b_y(X+Z)-b_y(X)| \leq Cr^{\kappa} \quad \text{for all $X \in \mathbb S^{d-1}$}.
    \end{equation*}
    If $N_yZ \neq 0$, set $X=N_yZ/|N_yZ|$. Since $b_y$ is constant along $L_y$ and $b_y(X) \geq c$, we arrive at
    \begin{equation*}
        \beta c|N_yZ| \leq ((1+|N_yZ|)^{\beta}-1)b_y(X)=b_y(X+Z)-b_y(X) \leq Cr^{\kappa},
    \end{equation*}
    which implies $|N_y\tau|+|N_yh| \leq Cr^{\kappa}$. We conclude as in the proof of Theorem~\ref{thm-strata} (ii), observing that the affine maps $T_x(X)\coloneqq N_x(X-x)$ now satisfy the $C^{k,\alpha}$ Whitney conditions.
\end{proof}

\subsection*{AI statement}
The authors used ChatGPT to improve the proofs, check intermediate calculations, and refine the exposition.

\bibliographystyle{abbrv}
\bibliography{literature}

@article {AP86,
    AUTHOR = {Alt, H. W. and Phillips, D.},
     TITLE = {A free boundary problem for semilinear elliptic equations},
   JOURNAL = {J. Reine Angew. Math.},
  FJOURNAL = {Journal f\"ur die Reine und Angewandte Mathematik. [Crelle's
              Journal]},
    VOLUME = {368},
      YEAR = {1986},
     PAGES = {63--107},
      ISSN = {0075-4102,1435-5345},
   MRCLASS = {35R35 (35J65)},
  MRNUMBER = {850615},
MRREVIEWER = {Ioannis\ Athanasopoulos},
       DOI = {10.1515/crll.1986.368.63},
       URL = {https://doi.org/10.1515/crll.1986.368.63},
}

@article {AS88,
    AUTHOR = {Adams, David and Simon, Leon},
     TITLE = {Rates of asymptotic convergence near isolated singularities of
              geometric extrema},
   JOURNAL = {Indiana Univ. Math. J.},
  FJOURNAL = {Indiana University Mathematics Journal},
    VOLUME = {37},
      YEAR = {1988},
    NUMBER = {2},
     PAGES = {225--254},
      ISSN = {0022-2518,1943-5258},
   MRCLASS = {58E15 (58E12 58E20)},
  MRNUMBER = {963501},
MRREVIEWER = {Gong\ Qing\ Zhang},
       DOI = {10.1512/iumj.1988.37.37012},
       URL = {https://doi.org/10.1512/iumj.1988.37.37012},
}

@article {BBLT05,
    AUTHOR = {Bonorino, Leonardo P. and Brietzke, Eduardo H. M. and
              Lukaszczyk, Jo{\~a}o Paulo and Taschetto, Carlos A.},
     TITLE = {Properties of the period function for some {H}amiltonian
              systems and homogeneous solutions of a semilinear elliptic
              equation},
   JOURNAL = {J. Differential Equations},
  FJOURNAL = {Journal of Differential Equations},
    VOLUME = {214},
      YEAR = {2005},
    NUMBER = {1},
     PAGES = {156--175},
      ISSN = {0022-0396,1090-2732},
   MRCLASS = {34C25 (37J45)},
  MRNUMBER = {2143515},
MRREVIEWER = {Sandro\ Vaienti},
       DOI = {10.1016/j.jde.2004.08.007},
       URL = {https://doi.org/10.1016/j.jde.2004.08.007},
}

@article {BM26,
    AUTHOR = {Bui, The Anh and Merz, Konstantin},
     TITLE = {Equivalence of {S}obolev norms in {L}ebesgue spaces for
              {H}ardy operators in a half-space},
   JOURNAL = {Math. Ann.},
  FJOURNAL = {Mathematische Annalen},
    VOLUME = {395},
      YEAR = {2026},
    NUMBER = {2},
     PAGES = {Paper No.~28},
  NUMPAGES = {52},
      ISSN = {0025-5831,1432-1807},
   MRCLASS = {46E35 (47D06)},
  MRNUMBER = {5061063},
       DOI = {10.1007/s00208-026-03439-z},
       URL = {https://doi.org/10.1007/s00208-026-03439-z},
}

@article {Bon01,
    AUTHOR = {Bonorino, Leonardo Prange},
     TITLE = {Regularity of the free boundary for some elliptic and
              parabolic problems. {II}},
   JOURNAL = {Comm. Partial Differential Equations},
  FJOURNAL = {Communications in Partial Differential Equations},
    VOLUME = {26},
      YEAR = {2001},
    NUMBER = {3-4},
     PAGES = {355--380},
      ISSN = {0360-5302,1532-4133},
   MRCLASS = {35R35 (35J25 35J60)},
  MRNUMBER = {1842037},
MRREVIEWER = {Claudia\ B.\ Lederman},
       DOI = {10.1081/PDE-100002572},
       URL = {https://doi.org/10.1081/PDE-100002572},
}

@article {Caf77,
    AUTHOR = {Caffarelli, Luis A.},
     TITLE = {The regularity of free boundaries in higher dimensions},
   JOURNAL = {Acta Math.},
  FJOURNAL = {Acta Mathematica},
    VOLUME = {139},
      YEAR = {1977},
    NUMBER = {3-4},
     PAGES = {155--184},
      ISSN = {0001-5962,1871-2509},
   MRCLASS = {35K20 (49F10)},
  MRNUMBER = {454350},
MRREVIEWER = {F.\ J.\ Almgren, Jr.},
       DOI = {10.1007/BF02392236},
       URL = {https://doi.org/10.1007/BF02392236},
}

@article {Caf98,
    AUTHOR = {Caffarelli, L. A.},
     TITLE = {The obstacle problem revisited},
   JOURNAL = {J. Fourier Anal. Appl.},
  FJOURNAL = {The Journal of Fourier Analysis and Applications},
    VOLUME = {4},
      YEAR = {1998},
    NUMBER = {4-5},
     PAGES = {383--402},
      ISSN = {1069-5869,1531-5851},
   MRCLASS = {49J10 (35J85 49N60)},
  MRNUMBER = {1658612},
MRREVIEWER = {Bernhard\ Kawohl},
       DOI = {10.1007/BF02498216},
       URL = {https://doi.org/10.1007/BF02498216},
}

@book {CS05,
    AUTHOR = {Caffarelli, Luis and Salsa, Sandro},
     TITLE = {A geometric approach to free boundary problems},
    SERIES = {Graduate Studies in Mathematics},
    VOLUME = {68},
 PUBLISHER = {American Mathematical Society, Providence, RI},
      YEAR = {2005},
     PAGES = {x+270},
      ISBN = {0-8218-3784-2},
   MRCLASS = {35R35 (35-01 35J25 35K20)},
  MRNUMBER = {2145284},
MRREVIEWER = {Luca\ Lorenzi},
       DOI = {10.1090/gsm/068},
       URL = {https://doi.org/10.1090/gsm/068},
}

@article {CSV18,
    AUTHOR = {Colombo, Maria and Spolaor, Luca and Velichkov, Bozhidar},
     TITLE = {A logarithmic epiperimetric inequality for the obstacle
              problem},
   JOURNAL = {Geom. Funct. Anal.},
  FJOURNAL = {Geometric and Functional Analysis},
    VOLUME = {28},
      YEAR = {2018},
    NUMBER = {4},
     PAGES = {1029--1061},
      ISSN = {1016-443X,1420-8970},
   MRCLASS = {49N60 (35J20 35R35 49J40)},
  MRNUMBER = {3820438},
MRREVIEWER = {Matteo\ Focardi},
       DOI = {10.1007/s00039-018-0451-1},
       URL = {https://doi.org/10.1007/s00039-018-0451-1},
}

@article {CSV20,
    AUTHOR = {Colombo, Maria and Spolaor, Luca and Velichkov, Bozhidar},
     TITLE = {Direct epiperimetric inequalities for the thin obstacle
              problem and applications},
   JOURNAL = {Comm. Pure Appl. Math.},
  FJOURNAL = {Communications on Pure and Applied Mathematics},
    VOLUME = {73},
      YEAR = {2020},
    NUMBER = {2},
     PAGES = {384--420},
      ISSN = {0010-3640,1097-0312},
   MRCLASS = {49N60 (35J20 35R35 49Q10)},
  MRNUMBER = {4054360},
MRREVIEWER = {Mark\ Allen},
       DOI = {10.1002/cpa.21859},
       URL = {https://doi.org/10.1002/cpa.21859},
}

@article {CT25,
    AUTHOR = {Carducci, Matteo and Tortone, Giorgio},
     TITLE = {Smoothness and stability in the {A}lt-{P}hillips problem},
   JOURNAL = {Math. Ann.},
  FJOURNAL = {Mathematische Annalen},
    VOLUME = {394},
      YEAR = {2026},
    NUMBER = {3},
     PAGES = {Paper No.~75},
  NUMPAGES = {43},
      ISSN = {0025-5831,1432-1807},
   MRCLASS = {35R35 (35B07 35B65 35J61 49Q05)},
  MRNUMBER = {5037191},
MRREVIEWER = {Mariana\ Smit Vega Garcia},
       DOI = {10.1007/s00208-026-03332-9},
       URL = {https://doi.org/10.1007/s00208-026-03332-9},
}

@article {DSS21,
    AUTHOR = {De Silva, Daniela and Savin, Ovidiu},
     TITLE = {On certain degenerate one-phase free boundary problems},
   JOURNAL = {SIAM J. Math. Anal.},
  FJOURNAL = {SIAM Journal on Mathematical Analysis},
    VOLUME = {53},
      YEAR = {2021},
    NUMBER = {1},
     PAGES = {649--680},
      ISSN = {0036-1410,1095-7154},
   MRCLASS = {35J70},
  MRNUMBER = {4205089},
MRREVIEWER = {Youjun\ Wang},
       DOI = {10.1137/19M1308128},
       URL = {https://doi.org/10.1137/19M1308128},
}

@article {ESV20,
    AUTHOR = {Engelstein, Max and Spolaor, Luca and Velichkov, Bozhidar},
     TITLE = {Uniqueness of the blowup at isolated singularities for the
              {A}lt-{C}affarelli functional},
   JOURNAL = {Duke Math. J.},
  FJOURNAL = {Duke Mathematical Journal},
    VOLUME = {169},
      YEAR = {2020},
    NUMBER = {8},
     PAGES = {1541--1601},
      ISSN = {0012-7094,1547-7398},
   MRCLASS = {35R35 (35B44 35J20)},
  MRNUMBER = {4101738},
       DOI = {10.1215/00127094-2019-0077},
       URL = {https://doi.org/10.1215/00127094-2019-0077},
}

@article {FRJ21,
    AUTHOR = {Fern\'andez-Real, Xavier and Jhaveri, Yash},
     TITLE = {On the singular set in the thin obstacle problem: higher-order
              blow-ups and the very thin obstacle problem},
   JOURNAL = {Anal. PDE},
  FJOURNAL = {Analysis \& PDE},
    VOLUME = {14},
      YEAR = {2021},
    NUMBER = {5},
     PAGES = {1599--1669},
      ISSN = {2157-5045,1948-206X},
   MRCLASS = {35R35 (47G20)},
  MRNUMBER = {4307217},
       DOI = {10.2140/apde.2021.14.1599},
       URL = {https://doi.org/10.2140/apde.2021.14.1599},
}

@article {FROS20,
    AUTHOR = {Figalli, Alessio and Ros-Oton, Xavier and Serra, Joaquim},
     TITLE = {Generic regularity of free boundaries for the obstacle problem},
   JOURNAL = {Publ. Math. Inst. Hautes \'Etudes Sci.},
  FJOURNAL = {Publications Math\'ematiques. Institut de Hautes \'Etudes
              Scientifiques},
    VOLUME = {132},
      YEAR = {2020},
     PAGES = {181--292},
      ISSN = {0073-8301,1618-1913},
   MRCLASS = {35R35},
  MRNUMBER = {4179834},
       DOI = {10.1007/s10240-020-00119-9},
       URL = {https://doi.org/10.1007/s10240-020-00119-9},
}

@article {FROS24,
    AUTHOR = {Figalli, Alessio and Ros-Oton, Xavier and Serra, Joaquim},
     TITLE = {The singular set in the {S}tefan problem},
   JOURNAL = {J. Amer. Math. Soc.},
  FJOURNAL = {Journal of the American Mathematical Society},
    VOLUME = {37},
      YEAR = {2024},
    NUMBER = {2},
     PAGES = {305--389},
      ISSN = {0894-0347,1088-6834},
   MRCLASS = {35R35 (35B65 35K05 80A22)},
  MRNUMBER = {4695505},
MRREVIEWER = {Toyohiko\ Aiki},
       DOI = {10.1090/jams/1026},
       URL = {https://doi.org/10.1090/jams/1026},
}

@article {FS16,
    AUTHOR = {Focardi, Matteo and Spadaro, Emanuele},
     TITLE = {An epiperimetric inequality for the thin obstacle problem},
   JOURNAL = {Adv. Differential Equations},
  FJOURNAL = {Advances in Differential Equations},
    VOLUME = {21},
      YEAR = {2016},
    NUMBER = {1-2},
     PAGES = {153--200},
      ISSN = {1079-9389},
   MRCLASS = {35R35 (35J20)},
  MRNUMBER = {3449333},
       URL = {http://projecteuclid.org/euclid.ade/1448323167},
}

@article {FS19,
    AUTHOR = {Figalli, Alessio and Serra, Joaquim},
     TITLE = {On the fine structure of the free boundary for the classical
              obstacle problem},
   JOURNAL = {Invent. Math.},
  FJOURNAL = {Inventiones Mathematicae},
    VOLUME = {215},
      YEAR = {2019},
    NUMBER = {1},
     PAGES = {311--366},
      ISSN = {0020-9910,1432-1297},
   MRCLASS = {35R35 (35J87 49J40)},
  MRNUMBER = {3904453},
       DOI = {10.1007/s00222-018-0827-8},
       URL = {https://doi.org/10.1007/s00222-018-0827-8},
}

@article {FSW21,
    AUTHOR = {Fotouhi, Morteza and Shahgholian, Henrik and Weiss, Georg S.},
     TITLE = {A free boundary problem for an elliptic system},
   JOURNAL = {J. Differential Equations},
  FJOURNAL = {Journal of Differential Equations},
    VOLUME = {284},
      YEAR = {2021},
     PAGES = {126--155},
      ISSN = {0022-0396,1090-2732},
   MRCLASS = {35J56},
  MRNUMBER = {4225724},
MRREVIEWER = {Yongqiang\ Fu},
       DOI = {10.1016/j.jde.2021.02.050},
       URL = {https://doi.org/10.1016/j.jde.2021.02.050},
}

@article {FZ25,
    AUTHOR = {Franceschini, Federico and Zato\'n, Wiktoria},
     TITLE = {{$C^\infty$} partial regularity of the singular set in the
              obstacle problem},
   JOURNAL = {Anal. PDE},
  FJOURNAL = {Analysis \& PDE},
    VOLUME = {18},
      YEAR = {2025},
    NUMBER = {1},
     PAGES = {199--264},
      ISSN = {2157-5045,1948-206X},
   MRCLASS = {35R35 (35B65 35J25)},
  MRNUMBER = {4840399},
MRREVIEWER = {Dami\~ao\ Ara\'ujo},
       DOI = {10.2140/apde.2025.18.199},
       URL = {https://doi.org/10.2140/apde.2025.18.199},
}

@article {GPS16,
    AUTHOR = {Garofalo, Nicola and Petrosyan, Arshak and Smit Vega Garcia,
              Mariana},
     TITLE = {An epiperimetric inequality approach to the regularity of the
              free boundary in the {S}ignorini problem with variable
              coefficients},
   JOURNAL = {J. Math. Pures Appl. (9)},
  FJOURNAL = {Journal de Math\'ematiques Pures et Appliqu\'ees. Neuvi\`eme
              S\'erie},
    VOLUME = {105},
      YEAR = {2016},
    NUMBER = {6},
     PAGES = {745--787},
      ISSN = {0021-7824,1776-3371},
   MRCLASS = {35J86 (35B65 35J20 35R35)},
  MRNUMBER = {3491531},
MRREVIEWER = {Vicen\c tiu\ D.\ R\u adulescu},
       DOI = {10.1016/j.matpur.2015.11.013},
       URL = {https://doi.org/10.1016/j.matpur.2015.11.013},
}

@article {KMP00,
    AUTHOR = {Kurdyka, Krzysztof and Mostowski, Tadeusz and Parusi\'nski,
              Adam},
     TITLE = {Proof of the gradient conjecture of {R}. {T}hom},
   JOURNAL = {Ann. of Math. (2)},
  FJOURNAL = {Annals of Mathematics. Second Series},
    VOLUME = {152},
      YEAR = {2000},
    NUMBER = {3},
     PAGES = {763--792},
      ISSN = {0003-486X,1939-8980},
   MRCLASS = {37C10 (32B20 37B35)},
  MRNUMBER = {1815701},
MRREVIEWER = {Jean-Marie\ Lion},
       DOI = {10.2307/2661354},
       URL = {https://doi.org/10.2307/2661354},
}

@article {KSP26,
    AUTHOR = {Karakhanyan, Aram and Sanz-Perela, Tom\'as},
     TITLE = {Stable cones in the {A}lt-{P}hillips free boundary problem},
   JOURNAL = {Calc. Var. Partial Differential Equations},
  FJOURNAL = {Calculus of Variations and Partial Differential Equations},
    VOLUME = {65},
      YEAR = {2026},
    NUMBER = {3},
     PAGES = {Paper No.~83},
  NUMPAGES = {29},
      ISSN = {0944-2669,1432-0835},
   MRCLASS = {35R35 (35B35)},
  MRNUMBER = {5033049},
MRREVIEWER = {Mahdi\ Boukrouche},
       DOI = {10.1007/s00526-026-03251-2},
       URL = {https://doi.org/10.1007/s00526-026-03251-2},
}

@article {Phi83,
    AUTHOR = {Phillips, Daniel},
     TITLE = {A minimization problem and the regularity of solutions in the
              presence of a free boundary},
   JOURNAL = {Indiana Univ. Math. J.},
  FJOURNAL = {Indiana University Mathematics Journal},
    VOLUME = {32},
      YEAR = {1983},
    NUMBER = {1},
     PAGES = {1--17},
      ISSN = {0022-2518,1943-5258},
   MRCLASS = {49A29 (35R35)},
  MRNUMBER = {684751},
MRREVIEWER = {Graham\ H.\ Williams},
       DOI = {10.1512/iumj.1983.32.32001},
       URL = {https://doi.org/10.1512/iumj.1983.32.32001},
}

@book {PSU12,
    AUTHOR = {Petrosyan, Arshak and Shahgholian, Henrik and Uraltseva, Nina},
     TITLE = {Regularity of free boundaries in obstacle-type problems},
    SERIES = {Graduate Studies in Mathematics},
    VOLUME = {136},
 PUBLISHER = {American Mathematical Society, Providence, RI},
      YEAR = {2012},
     PAGES = {x+221},
      ISBN = {978-0-8218-8794-3},
   MRCLASS = {35R35 (35B65 35Q91)},
  MRNUMBER = {2962060},
MRREVIEWER = {Michele\ Miranda},
       DOI = {10.1090/gsm/136},
       URL = {https://doi.org/10.1090/gsm/136},
}

@article {RRO25,
    AUTHOR = {Restrepo, Daniel and Ros-Oton, Xavier},
     TITLE = {{$C^\infty$} regularity in semilinear free boundary problems},
   JOURNAL = {Math. Ann.},
  FJOURNAL = {Mathematische Annalen},
    VOLUME = {392},
      YEAR = {2025},
    NUMBER = {3},
     PAGES = {3397--3446},
      ISSN = {0025-5831,1432-1807},
   MRCLASS = {35R35 (35B65 35J25 35J61)},
  MRNUMBER = {4939667},
       DOI = {10.1007/s00208-025-03135-4},
       URL = {https://doi.org/10.1007/s00208-025-03135-4},
}

@article {Sim83,
    AUTHOR = {Simon, Leon},
     TITLE = {Asymptotics for a class of nonlinear evolution equations, with
              applications to geometric problems},
   JOURNAL = {Ann. of Math. (2)},
  FJOURNAL = {Annals of Mathematics. Second Series},
    VOLUME = {118},
      YEAR = {1983},
    NUMBER = {3},
     PAGES = {525--571},
      ISSN = {0003-486X,1939-8980},
   MRCLASS = {58G11 (35B40 49F99 58E20)},
  MRNUMBER = {727703},
MRREVIEWER = {Helmut\ Kaul},
       DOI = {10.2307/2006981},
       URL = {https://doi.org/10.2307/2006981},
}

@article {SV19,
    AUTHOR = {Spolaor, Luca and Velichkov, Bozhidar},
     TITLE = {An epiperimetric inequality for the regularity of some free
              boundary problems: the 2-dimensional case},
   JOURNAL = {Comm. Pure Appl. Math.},
  FJOURNAL = {Communications on Pure and Applied Mathematics},
    VOLUME = {72},
      YEAR = {2019},
    NUMBER = {2},
     PAGES = {375--421},
      ISSN = {0010-3640,1097-0312},
   MRCLASS = {35R35 (35B65 49Q05)},
  MRNUMBER = {3896024},
MRREVIEWER = {Nataliya\ Volodymyrivna\ Vasylyeva},
       DOI = {10.1002/cpa.21785},
       URL = {https://doi.org/10.1002/cpa.21785},
}

@article {SY26,
    AUTHOR = {Savin, Ovidiu and Yu, Hui},
     TITLE = {Concentration of cones in the {A}lt-{P}hillips problem},
   JOURNAL = {Arch. Ration. Mech. Anal.},
  FJOURNAL = {Archive for Rational Mechanics and Analysis},
    VOLUME = {250},
      YEAR = {2026},
    NUMBER = {3},
     PAGES = {Paper No.~35},
  NUMPAGES = {13},
      ISSN = {0003-9527,1432-0673},
   MRCLASS = {35R35 (35J60)},
  MRNUMBER = {5069654},
       DOI = {10.1007/s00205-026-02204-5},
       URL = {https://doi.org/10.1007/s00205-026-02204-5},
}

@book {Vel23,
    AUTHOR = {Velichkov, Bozhidar},
     TITLE = {Regularity of the one-phase free boundaries},
    SERIES = {Lecture Notes of the Unione Matematica Italiana},
    VOLUME = {28},
 PUBLISHER = {Springer, Cham},
      YEAR = {2023},
     PAGES = {xiii+246},
      ISBN = {978-3-031-13237-7; 978-3-031-13238-4},
   MRCLASS = {35R35 (35-02 35B65)},
  MRNUMBER = {4807210},
MRREVIEWER = {Michael\ Eden},
       DOI = {10.1007/978-3-031-13238-4},
       URL = {https://doi.org/10.1007/978-3-031-13238-4},
}

@article {Wei98,
    AUTHOR = {Weiss, Georg S.},
     TITLE = {Partial regularity for weak solutions of an elliptic free
              boundary problem},
   JOURNAL = {Comm. Partial Differential Equations},
  FJOURNAL = {Communications in Partial Differential Equations},
    VOLUME = {23},
      YEAR = {1998},
    NUMBER = {3-4},
     PAGES = {439--455},
      ISSN = {0360-5302,1532-4133},
   MRCLASS = {35R35 (35D10 35J15 49N60)},
  MRNUMBER = {1620644},
MRREVIEWER = {Mahdi\ Boukrouche},
       DOI = {10.1080/03605309808821352},
       URL = {https://doi.org/10.1080/03605309808821352},
}

@article {Wei99,
    AUTHOR = {Weiss, Georg S.},
     TITLE = {A homogeneity improvement approach to the obstacle problem},
   JOURNAL = {Invent. Math.},
  FJOURNAL = {Inventiones Mathematicae},
    VOLUME = {138},
      YEAR = {1999},
    NUMBER = {1},
     PAGES = {23--50},
      ISSN = {0020-9910,1432-1297},
   MRCLASS = {35J85 (35B65 49J40)},
  MRNUMBER = {1714335},
MRREVIEWER = {Mircea\ Sofonea},
       DOI = {10.1007/s002220050340},
       URL = {https://doi.org/10.1007/s002220050340},
}

@article {Whi34,
    AUTHOR = {Whitney, Hassler},
     TITLE = {Analytic extensions of differentiable functions defined in
              closed sets},
   JOURNAL = {Trans. Amer. Math. Soc.},
  FJOURNAL = {Transactions of the American Mathematical Society},
    VOLUME = {36},
      YEAR = {1934},
    NUMBER = {1},
     PAGES = {63--89},
      ISSN = {0002-9947,1088-6850},
   MRCLASS = {26B05},
  MRNUMBER = {1501735},
       DOI = {10.2307/1989708},
       URL = {https://doi.org/10.2307/1989708},
}

@misc {CH24,
    AUTHOR = {Choi, Beomjun and Hung, Pei-Ken},
     TITLE = {{T}hom's gradient conjecture for nonlinear evolution equations},
HOWPUBLISHED = {\href{https://arxiv.org/abs/2405.17510v2}{arXiv:2405.17510v2}},
      YEAR = {2024},
    EPRINT = {2405.17510v2},
ARCHIVEPREFIX = {arXiv},
PRIMARYCLASS = {math.AP},
       URL = {https://arxiv.org/abs/2405.17510v2},
      NOTE = {To appear in \emph{Duke Math. J.}},
}

@misc {CT26,
    AUTHOR = {Carducci, Matteo and Tortone, Giorgio},
     TITLE = {Uniqueness of the blow-up for some {Alt--Phillips} cones},
HOWPUBLISHED = {\href{https://arxiv.org/abs/2606.17015v1}{arXiv:2606.17015v1}},
      YEAR = {2026},
    EPRINT = {2606.17015v1},
ARCHIVEPREFIX = {arXiv},
PRIMARYCLASS = {math.AP},
       URL = {https://arxiv.org/abs/2606.17015v1},
}

@misc {FR26,
    AUTHOR = {Fern{\'a}ndez-Real, Xavier},
     TITLE = {Classification of blow-ups for the {A}lt--{P}hillips problem
              in three dimensions},
HOWPUBLISHED = {\href{https://arxiv.org/abs/2606.00538}{arXiv:2606.00538}},
      YEAR = {2026},
    EPRINT = {2606.00538},
ARCHIVEPREFIX = {arXiv},
PRIMARYCLASS = {math.AP},
       URL = {https://arxiv.org/abs/2606.00538},
}

@misc {SY25,
    AUTHOR = {Savin, Ovidiu and Yu, Hui},
     TITLE = {Stable and minimizing cones in the {A}lt--{P}hillips problem},
HOWPUBLISHED = {\href{https://arxiv.org/abs/2502.18192}{arXiv:2502.18192}},
      YEAR = {2025},
    EPRINT = {2502.18192},
ARCHIVEPREFIX = {arXiv},
PRIMARYCLASS = {math.AP},
       URL = {https://arxiv.org/abs/2502.18192},
}

@article {CHH22,
    AUTHOR = {Choi, Kyeongsu and Haslhofer, Robert and Hershkovits, Or},
     TITLE = {Ancient low-entropy flows, mean-convex neighborhoods, and
              uniqueness},
   JOURNAL = {Acta Math.},
  FJOURNAL = {Acta Mathematica},
    VOLUME = {228},
      YEAR = {2022},
    NUMBER = {2},
     PAGES = {217--301},
      ISSN = {0001-5962,1871-2509},
   MRCLASS = {53E10},
  MRNUMBER = {4448681},
MRREVIEWER = {Shu-Yu\ Hsu},
       DOI = {10.4310/acta.2022.v228.n2.a1},
       URL = {https://doi.org/10.4310/acta.2022.v228.n2.a1},
}

@article {FK92,
    AUTHOR = {Filippas, Stathis and Kohn, Robert V.},
     TITLE = {Refined asymptotics for the blowup of {$u_t-\Delta u=u^p$}},
   JOURNAL = {Comm. Pure Appl. Math.},
  FJOURNAL = {Communications on Pure and Applied Mathematics},
    VOLUME = {45},
      YEAR = {1992},
    NUMBER = {7},
     PAGES = {821--869},
      ISSN = {0010-3640,1097-0312},
   MRCLASS = {35K55 (35B40 35K65)},
  MRNUMBER = {1164066},
MRREVIEWER = {Victor\ A.\ Galaktionov},
       DOI = {10.1002/cpa.3160450703},
       URL = {https://doi.org/10.1002/cpa.3160450703},
}

@article {MZ98,
    AUTHOR = {Merle, Frank and Zaag, Hatem},
     TITLE = {Optimal estimates for blowup rate and behavior for nonlinear
              heat equations},
   JOURNAL = {Comm. Pure Appl. Math.},
  FJOURNAL = {Communications on Pure and Applied Mathematics},
    VOLUME = {51},
      YEAR = {1998},
    NUMBER = {2},
     PAGES = {139--196},
      ISSN = {0010-3640,1097-0312},
   MRCLASS = {35K60 (35B05 35K05)},
  MRNUMBER = {1488298},
MRREVIEWER = {Dian\ K.\ Palagachev},
       DOI = {10.1002/(SICI)1097-0312(199802)51:2<139::AID-CPA2>3.0.CO;2-C},
       URL =
              {https://doi.org/10.1002/(SICI)1097-0312(199802)51:2<139::AID-CPA2>3.0.CO;2-C},
}

@article {Sze26,
    AUTHOR = {Sz\'{e}kelyhidi, G\'{a}bor},
     TITLE = {Uniqueness of certain cylindrical tangent cones},
   JOURNAL = {Invent. Math.},
  FJOURNAL = {Inventiones Mathematicae},
    VOLUME = {246},
      YEAR = {2026},
    NUMBER = {3},
     PAGES = {951--1021},
      ISSN = {0020-9910,1432-1297},
   MRCLASS = {53A10},
  MRNUMBER = {5118874},
       DOI = {10.1007/s00222-026-01445-1},
       URL = {https://doi.org/10.1007/s00222-026-01445-1},
}

@article {Vel93,
    AUTHOR = {Vel\'{a}zquez, J. J. L.},
     TITLE = {Classification of singularities for blowing up solutions in
              higher dimensions},
   JOURNAL = {Trans. Amer. Math. Soc.},
  FJOURNAL = {Transactions of the American Mathematical Society},
    VOLUME = {338},
      YEAR = {1993},
    NUMBER = {1},
     PAGES = {441--464},
      ISSN = {0002-9947,1088-6850},
   MRCLASS = {35K60 (35A20 35B05)},
  MRNUMBER = {1134760},
MRREVIEWER = {Song\ Mu\ Zheng},
       DOI = {10.2307/2154464},
       URL = {https://doi.org/10.2307/2154464},
}

@misc {CH26,
    AUTHOR = {Choi, Kyeongsu and Haslhofer, Robert},
     TITLE = {Ancient cylindrical flows with fast or slow convergence},
HOWPUBLISHED = {\href{https://arxiv.org/abs/2608.30787}{arXiv:2608.30787}},
      YEAR = {2026},
    EPRINT = {2608.30787},
ARCHIVEPREFIX = {arXiv},
       URL = {https://arxiv.org/abs/2608.30787},
}

@article {Sim94,
    AUTHOR = {Simon, Leon},
     TITLE = {Uniqueness of some cylindrical tangent cones},
   JOURNAL = {Comm. Anal. Geom.},
  FJOURNAL = {Communications in Analysis and Geometry},
    VOLUME = {2},
      YEAR = {1994},
    NUMBER = {1},
     PAGES = {1--33},
      ISSN = {1019-8385,1944-9992},
   MRCLASS = {49Q05 (49J52)},
  MRNUMBER = {1312675},
MRREVIEWER = {Sisto\ Baldo},
       DOI = {10.4310/CAG.1994.v2.n1.a1},
       URL = {https://doi.org/10.4310/CAG.1994.v2.n1.a1},
}

@article {CM15,
    AUTHOR = {Colding, Tobias Holck and Minicozzi, II, William P.},
     TITLE = {Uniqueness of blowups and {{\L}ojasiewicz} inequalities},
   JOURNAL = {Ann. of Math. (2)},
  FJOURNAL = {Annals of Mathematics. Second Series},
    VOLUME = {182},
      YEAR = {2015},
    NUMBER = {1},
     PAGES = {221--285},
      ISSN = {0003-486X,1939-8980},
   MRCLASS = {53C44 (35K55)},
  MRNUMBER = {3374960},
MRREVIEWER = {James\ Alexander\ McCoy},
       DOI = {10.4007/annals.2015.182.1.5},
       URL = {https://doi.org/10.4007/annals.2015.182.1.5},
}

@article {ESV19,
    AUTHOR = {Engelstein, Max and Spolaor, Luca and Velichkov, Bozhidar},
     TITLE = {({L}og-)epiperimetric inequality and regularity over smooth
              cones for almost area-minimizing currents},
   JOURNAL = {Geom. Topol.},
  FJOURNAL = {Geometry \& Topology},
    VOLUME = {23},
      YEAR = {2019},
    NUMBER = {1},
     PAGES = {513--540},
      ISSN = {1465-3060,1364-0380},
   MRCLASS = {53A10},
  MRNUMBER = {3921325},
MRREVIEWER = {Qi\ Ding},
       DOI = {10.2140/gt.2019.23.513},
       URL = {https://doi.org/10.2140/gt.2019.23.513},
}

@article {FK24,
    AUTHOR = {Fotouhi, Morteza and Koch, Herbert},
     TITLE = {Higher regularity of the free boundary in a semilinear system},
   JOURNAL = {Math. Ann.},
  FJOURNAL = {Mathematische Annalen},
    VOLUME = {388},
      YEAR = {2024},
    NUMBER = {4},
     PAGES = {3897--3939},
      ISSN = {0025-5831,1432-1807},
   MRCLASS = {35J47 (35B65 35J62 35R35)},
  MRNUMBER = {4721782},
MRREVIEWER = {Mar\'{\i}a\ Soria-Carro},
       DOI = {10.1007/s00208-023-02620-y},
       URL = {https://doi.org/10.1007/s00208-023-02620-y},
}

@article {DHL22,
    AUTHOR = {Daniilidis, Aris and Haddou, Mounir and Ley, Olivier},
     TITLE = {A convex function satisfying the {{\L}ojasiewicz} inequality but
              failing the gradient conjecture both at zero and infinity},
   JOURNAL = {Bull. Lond. Math. Soc.},
  FJOURNAL = {Bulletin of the London Mathematical Society},
    VOLUME = {54},
      YEAR = {2022},
    NUMBER = {2},
     PAGES = {590--608},
      ISSN = {0024-6093,1469-2120},
   MRCLASS = {26B25 (26E05 34A26 34C08 52A41)},
  MRNUMBER = {4453693},
MRREVIEWER = {N.\ Lombardi},
       DOI = {10.1112/blms.12586},
       URL = {https://doi.org/10.1112/blms.12586},
}
\end{document}